\documentclass[a4paper]{amsart}
\usepackage{amssymb}
\usepackage{amsmath}
\usepackage{comment}
\usepackage{amsthm}
\usepackage[dvipsnames]{xcolor}
\usepackage[shortlabels]{enumitem}
\usepackage{braket,comment,soul,cancel}
\usepackage{pdfpages,faktor}
\usepackage{graphicx,mathabx,bbm}
\usepackage{caption}
\usepackage{subcaption}
\usepackage{mathrsfs} 
\usepackage{tikz-cd} 
\usepackage{bm}
\usepackage{mathtools}
\usepackage{pgfplots}
\usepackage{import}
\usepackage{xifthen}
\usepackage{transparent}
\usepackage{xargs}   
\usepackage{microtype}
\usepackage[pdfencoding=auto, psdextra]{hyperref}

\usepackage[colorinlistoftodos,prependcaption,textsize=tiny]{todonotes}
\newcommandx{\sabya}[2][1=]{\todo[linecolor=RubineRed,backgroundcolor=RubineRed!25,bordercolor=RubineRed,#1]{#2\\ \hfill --- Sabya}}
\newcommandx{\change}[2][1=]{\todo[linecolor=blue,backgroundcolor=blue!25,bordercolor=blue,#1]{#2}}
\newcommandx{\info}[2][1=]{\todo[linecolor=OliveGreen,backgroundcolor=OliveGreen!25,bordercolor=OliveGreen,#1]{#2}}
\newcommandx{\improvement}[2][1=]{\todo[linecolor=Plum,backgroundcolor=Plum!25,bordercolor=Plum,#1]{#2}}
\newcommandx{\nils}[2][1=]{\todo[linecolor=Blue,backgroundcolor=Blue!25,bordercolor=Blue,#1]{#2\\ \hfill --- Nils}}
\newcommandx{\Nils}[1]{\todo[size=\tiny,inline,color=blue!30]{#1 \\ \hfill --- Nils} }
\newcommandx{\Vanessa}[2][1=]{\todo[linecolor=ForestGreen,backgroundcolor=ForestGreen!25,bordercolor=ForestGreen,#1]{#2\\ \hfill --- Vanessa}}
\newcommandx{\Misha}[2][1=]{\todo[linecolor=Green,backgroundcolor=Green!25,bordercolor=Green,#1]{#2\\ \hfill --- Misha}}

\numberwithin{equation}{section}
\theoremstyle{plain}
\newtheorem{theorem}{Theorem}[section]

\newtheorem{prop}[theorem]{Proposition}
\newtheorem{lem}[theorem]{Lemma}
\newtheorem{cor}[theorem]{Corollary}

\newtheorem*{question*}{Question}

\theoremstyle{definition}
\newtheorem{definition}[theorem]{Definition}
\newtheorem{remark}[theorem]{Remark}

\theoremstyle{definition}
\newtheorem{thmx}{Theorem}
 
\theoremstyle{definition}
\newtheorem{example}{Example}

\newcommand{\R}{\mathbb{R}}

\newcommand{\C}{\mathbb{C}}

\newcommand{\Z}{\mathbb{Z}}

\newcommand{\N}{\mathbb{N}}

\newcommand{\cK}{\mathcal{K}}

\newcommand{\cO}{\mathcal{O}}

\newcommand{\supp}{\operatorname{supp}}

\newcommand{\Log}{\operatorname{Log}}
\newcommand{\muplus}{\mu_{\mathcal{O}_+}}

\DeclareMathOperator{\Int}{Int}

\DeclareMathOperator{\diam}{diam}

\pgfplotsset{compat=1.18} 

\numberwithin{figure}{section}

\theoremstyle{definition}

\makeatletter
\DeclareFontFamily{U}{tipa}{}
\DeclareFontShape{U}{tipa}{m}{n}{<->tipa10}{}
\newcommand{\arc@char}{{\usefont{U}{tipa}{m}{n}\symbol{62}}}

\newcommand{\arc}[1]{\mathpalette\arc@arc{#1}}

\newcommand{\arc@arc}[2]{
  \sbox0{$\m@th#1#2$}
  \vbox{
    \hbox{\resizebox{\wd0}{\height}{\arc@char}}
    \nointerlineskip
    \box0
  }
}
\makeatother

\begin{document}

\title[Dynamics of algebraic correspondences]{Dynamics of algebraic correspondences:\\ harmonic measure and its characteristic exponent}

\begin{author}[N. Hemmingsson]{Nils Hemmingsson}
\address{Institute for Mathematical Sciences, Stony Brook University, 100 Nicolls Rd, Stony Brook, NY 11794-3660, USA}
\email{nils.hemmingsson@stonybrook.edu}
\end{author}
\thanks{}

\begin{author}[M. Lyubich]{Mikhail Lyubich}
\address{Institute for Mathematical Sciences, Stony Brook University, 100 Nicolls Rd, Stony Brook, NY 11794-3660, USA}
\email{mlyubich@math.stonybrook.edu}
\end{author}
\thanks{M.L. was partially supported by NSF grants DMS-2247613 and 2555166.}

\begin{author}[V. Matus de la Parra]{Vanessa Matus de la Parra}
\address{Institute for Mathematical Sciences, Stony Brook University, 100 Nicolls Rd, Stony Brook, NY 11794-3660, USA}
\email{vanessal.matusdelaparra@stonybrook.edu}
\end{author}
\thanks{}

\begin{author}[S.~Mukherjee]{Sabyasachi Mukherjee}
\address{School of Mathematics, Tata Institute of Fundamental Research, 1 Homi Bhabha Road, Mumbai 400005, India}
\email{sabya@math.tifr.res.in}
\end{author}
\thanks{S.M. was partially supported by the Department of Atomic Energy, Government of India, under Project Identification No. RTI 4014, an endowment of the Infosys Foundation, and ANRF research project grant ANRF/ARGM/2025/000089/MTR}

\date{\today}

\begin{abstract}
We develop elements of the dynamical potential theory for certain algebraic correspondences of unequal bi-degree on $\C$, paralleling classical polynomial dynamics. To account for the multivalued nature of these dynamical systems, we work on the space of bi-infinite orbits. By viewing this orbit space $\cO$ as an inverse limit of algebraic curves parametrizing finite-length orbit spaces, we obtain a natural framework for defining subharmonic functions and their Laplacians as positive measures on the orbit space. We show that Ingram's escape rate function is subharmonic in this sense, so it can be viewed as the dynamical Green function on $\mathcal{O}$. We prove that its Laplacian is a probability measure whose pushforward to the correspondence plane coincides with Dinh's equidistribution measure. We show that on the orbit space, this measure has maximal entropy for the shift map, is supported in the boundary of the basin of infinity, and that its projection to the one-sided orbit space describes the distribution of iterated pre-images of non-exceptional points. Finally, we define the characteristic exponent of the shift map with respect to this measure on the orbit space, and derive an explicit formula for it in terms of the Green function evaluated at critical orbits.
\end{abstract}

\maketitle

\setcounter{tocdepth}{1}
\tableofcontents

\section{Introduction}\label{sec:intro}
The iteration of algebraic correspondences provides a broad unifying framework for two classical branches of holomorphic dynamics: 
the iteration theory of rational maps and 
the actions of Kleinian groups on the Riemann sphere,
as well as their generalizations to conformal  semigroup and random actions.
Remarkably, Pierre Fatou had already recognized this unifying perspective almost a hundred years ago, envisioning a general theory of  multivalued dynamical systems that could bring these different strands of conformal dynamics together \cite{Fat29}.

\subsection*{Two regimes in iterated algebraic correspondences} A holomorphic correspondence on the Riemann sphere is a finite-to-finite multivalued map with holomorphic local branches. By Chow's theorem, these multivalued maps admit an algebraic description:
$$
z\mapsto w\ \iff\ P(z,w)=0
$$
for some polynomial $P\in \C[z,w]$ (without any factor of the form $(z-a)$ and $(w-b)$).
The iteration of algebraic correspondences provide a large class of holomorphic dynamical systems. While rational maps and Kleinian groups can be regarded as special classes of correspondences, the dynamics of a general correspondence can be considerably more intricate. Over the past few decades, substantial progress has been made in understanding the dynamics and parameter spaces of certain correspondences. Nevertheless, relatively little is known about the general topological and analytic structure of their dynamical and parameter spaces.

Broadly speaking, the dynamics of algebraic correspondences on the Riemann sphere fall into two distinct regimes.
\begin{enumerate}[leftmargin=8mm]
    \item A correspondence is called \emph{unbalanced} if the forward degree $d_2$ (the degree of $w$ in $P$) is strictly smaller the backward degree $d_1$ (the degree of $z$ in $P$). (We refer to the pair $(d_1,d_2)$ as the \emph{bi-degree} of the correspondence.) In the unbalanced situation, expansion near $\infty$ allow for the application of potential-theoretic and ergodic-theoretic methods, which have led to various equidistribution results for correspondences (by the work of Dinh and his collaborators, and others; see e.g. \cite{Din05,DinhSibony2006,DinKauWu20,BhaSri16,Lon22}). Certain aspects of unicritical polynomial dynamics were investigated in the context of unbalanced correspondences (once again, facilitated by strong expansion near $\infty$) by Ingram, Siqueira, and Smania (see e.g. \cite{Ing17,SiqSma17,Siq23,Siq25a}).

    \item A correspondence is said to be \emph{balanced} if $d_1=d_2$. Such correspondences lack the strong expansion near $\infty$ available in the unbalanced setting, making the study of their dynamical properties more delicate. 
   Nonetheless, significant progress has been made in the understanding of certain special classes of balanced correspondences, such as 
   \begin{enumerate}[leftmargin=8mm]
       \item Hecke correspondences arising from arithmetic considerations (see \cite{CloOhUll01,CU03}), and
       \item correspondences realizing matings/combinations of rational maps and Kleinian groups in the framework of Sullivan's dictionary (see \cite{BP94,LLMM21,BL24,LLM24,BLLM26}, or the survey articles \cite{LM26a,LM26b}).
   \end{enumerate}
\end{enumerate}

\subsection*{Unbalanced planar correspondences}
In this paper, we focus on a class of unbalanced correspondences which act on the complex plane; i.e., they leave the point at $\infty$ fully invariant. We call these \emph{planar correspondences}. The dynamics of a planar, unbalanced correspondence resembles the action of complex polynomials on the plane and their natural extensions (and also share some features with the iteration of H{\'e}non maps). In particular, points outside a large disk escape to $\infty$ under the forward dynamics, a fact that begs for a systematic study of their \emph{basin of infinity/escaping set} and \emph{filled Julia set}. However, the multivalued nature of the dynamics presents a problem to the development of such a theory. Indeed, a point typically has infinitely many forward orbits under the iteration of a correspondence, some of which may escape to $\infty$ while the others remain bounded. Thus, an invariant partition into escaping and non-escaping sets is ill-defined in the dynamical plane of the correspondence. A natural way to overcome this difficulty is to pass to the \emph{orbit space}, the space of all bi-infinite (or forward) orbits of a correspondence, which naturally distinguishes all the  distinct choices of past and future (or just future) for a given point. The action of a correspondence lifts to the action of the shift map on the orbit space.

With the invariant partition of the orbit space into the basin of infinity and the non-escaping set at our disposal, it is natural to ask to what extent the classical theory of polynomial dynamics can be adapted for the orbit space of an unbalanced, planar correspondence (cf. \cite{Bro65,Przytycki1985}).

The main goal of this paper is to develop a framework for studying the correspondence version of the classical theory for complex polynomials.

\subsection*{Statements of the main results and proof ingredients}

For simplicity, let us explicate the main theorems of this paper in the context of unbalanced variable-separated correspondences; i.e., correspondences given by equations of the form 
$$
\Gamma:=\{(z,w)\in\C^2:\ \mathtt{P}(w)=\mathtt{Q}(z)\},
$$
where $\mathtt{P},\mathtt{Q}$ are polynomials in one complex variable with $\deg{\mathtt{Q}}>\deg{\mathtt{P}}$ (see \S \ref{planar_family_sec} for a more general setup). We remark that several planar, unbalanced correspondences appearing in the literature are variable-separated (for instance, see \cite{Ing17,SiqSma17,Siq25a}).

\subsubsection*{Orbit space as an inverse limit}
We define the (two-sided) orbit space
\begin{equation}\label{eq:shiftO}
    \mathcal{O}\coloneqq \lbrace(z_k)_{k\in\mathbb{Z}}:(z_k,z_{k+1})\in\Gamma,\, \forall\, k\in\mathbb{Z}\rbrace.
\end{equation}
As mentioned earlier, the forward (respectively, backward) branches of a correspondence lift to the left-shift map $\sigma$ (respectively, its inverse) on $\mathcal{O}$.
As in the case of natural extensions of rational maps \cite{LyuMin97} (cf. \cite{Ing19}), the orbit space $\cO$ can be regarded as an inverse limit of algebraic curves parametrizing finite-length orbit spaces
$$
\mathcal{O}_{N,M}\coloneqq\lbrace(z_N,\dots,z_M):(z_n,z_{n+1})\in\Gamma,\ N\leq n\leq M-1\rbrace,\ M>N,
$$
with the convention that if $N=M$, then $\cO_{N,N}=\C$.
 The interpretation of $\cO$ as an inverse limit space requires the natural projection maps from $\cO_{N,M}$ to $\cO_{n,m}$ when $N\leq n$ and $M\geq m$ (see \S \ref{orbit_space_sec} for the precise definitions). For simplicity of exposition, let us assume that the algebraic curves $\cO_{N,M}$ are smooth. (Note, however, that this may not always be the case, and we are thus forced to work with normalizations.) We define as well the space of forward orbits
\begin{equation}\label{eq:shiftOplus}
\mathcal{O}_+\coloneqq\lbrace(z_n)_{n\in\mathbb{Z}}:(z_n,z_{n+1})\in\Gamma,\forall n\geq 0\rbrace,    
\end{equation}
with the left-shift $\sigma_+.$

\subsubsection*{Fiberwise measures: projecting functions from the orbit space to the algebraic curves} The orbit space $\cO$ also admits natural projection maps to each $\cO_{N,M}$, $N\leq M$. Our definitions of subharmonicity and Laplacians on $\cO$ require the notion of the projection of a complex-valued function on $\mathcal{O}$ to $\cO_{N,M}$. Roughly speaking, the \emph{projection} of $\phi:\cO\to\mathbb{C}$ to $\cO_{N,M}$ is the function $\phi_{N,M}:\cO_{N,M}\to\mathbb{C}$ defined as the fiberwise average of $\phi$ above each tuple $(z_N,\dots,z_M)\in\cO_{N,M}$.(see \S \ref{fibered_meas_proj_subsec} for details).

\subsubsection*{Subharmonic functions and Laplacian on $\cO$} We exploit the structure of $\cO$ as an inverse limit of algebraic curves, and declare a function $f$ on the orbit space to be \emph{subharmonic} if it is upper semi-continuous and its projections to the finite-length orbit spaces are subharmonic (see Definition~\ref{orbit_space_subharmonic_def} for a precise formulation). Each subharmonic projection $f_{-N,N}$ has a well-defined Laplacian realized as a positive Radon measure on $\cO_{-N,N}$, and we show that these measures are compatible; i.e., they are appropriately related under the projection maps $\cO_{-M,M}\to\cO_{-N,N}$, for $M>N$. This compatibility property enables us to define a measure on the inverse limit $\cO$ which has a natural interpretation as the Laplacian of the subharmonic function $f$. The following theorem is the main content of \S \ref{laplacian_sec}.

\begin{thmx}\label{ddc-gives-measure} 
Let $\mathcal{O}$ be the orbit space of a planar algebraic correspondence, and let $f:\cO\to\R\cup\{-\infty\}$ be a subharmonic function. Then there exists a unique positive Radon measure on $\cO$, denoted by $dd^cf$, satisfying the identity
\begin{equation*}
\int \phi\ dd^c f =\ \lim_{N\to +\infty}\frac{1}{(d_1d_2)^N} \int \phi_{-N,N}\ dd^c\big(f_{-N,N}\big).
\end{equation*}
for all compactly supported continuous functions $\phi:\cO\to\C$.
\end{thmx}

\subsubsection*{The Green function and the harmonic measure}
We now turn to the existence of a subharmonic escape rate function on the orbit space of an unbalanced variable-separated correspondence. The first construction of such a function in this setting was carried out by Ingram \cite{Ing17}:
\begin{align*}
   &\ G:\cO\to\R\\
    G((z_k)_{k\in\mathbb{Z}})\coloneqq&\ \lim\limits_{n\to+\infty}\left(\dfrac{\deg(\mathtt{P})}{\deg(\mathtt{Q})}\right)^n\log^+|z_n|.
\end{align*} 
Then Ingram showed that the projection $G_0$ of the Green function $G$ to the $0$-th coordinate (i.e., to $\cO_{0,0}=\C$) yields the logarithmic potential of Dinh's equidistribution measure $\mu$ in $\mathbb{C}$. In particular, the Laplacian of $G_0$ is the Dinh measure $\mu$. He then asked if one could construct a measure on $\mathcal{O}$ for which the Green function $G$ is a potential, in some reasonable sense
(see \cite[Remark 3.4]{Ing17}).

In this paper we answer Ingram's question affirmatively. Indeed, we show that $G$ is subharmonic in the above sense, and that the support of its Laplacian (which is guaranteed to exist by Theorem~\ref{ddc-gives-measure}) is contained in the boundary of the basin of infinity. The Laplacian of $G$, a probability measure on $\cO$, is denoted by $\mu_{\cO}$ and called the \emph{harmonic measure}. We further show that the pushforward of $\mu_\cO$ to the dynamical plane of the correspondence coincides with the Dinh measure $\mu$, making the following diagram commute. Here, $p_0:\cO\to\C$ denotes the projection map from $\cO$ to the $0$-th coordinate. 
\[
\begin{tikzcd}[row sep=4em,column sep=8em]
\text{The Green function $G$ on}\ \cO \arrow{d}[swap]{{\begin{array}{c} \text{Averaging} \\ \text{under}\ p_0 \end{array}}} \arrow{r}{{\begin{array}{c} \text{Orbit space} \\ \text{Laplacian} \end{array}}} & \text{Harmonic measure $\mu_\cO$} \arrow{d} {{\begin{array}{c} \text{Pushforward} \\ \text{under}\ p_0 \end{array}}}\\
\text{Potential}\ G_0\ \text{of Dinh measure} \arrow{r}[swap]{dd^c}  &  \text{Dinh measure $\mu$}
\end{tikzcd}
\]

To justify that the harmonic measure $\mu_\cO$ is indeed the correct analog of the harmonic measure of the Julia set of a complex polynomial, we establish a number of additional results regarding the equidistribution of iterated pre-images and density of repelling cycles. We also prove that $\mu_{\cO}$ is a measure of maximal entropy for the shift map on the orbit space by showing that its topological entropy and its metric entropy with respect to $\mu_{\cO}$ both equal $\log d_1$. We remark that the equidistribution statement for the measure $\mu_\cO$ is essentially a reformulation of the corresponding equidistribution statement for the Dinh measure $\mu$ \cite{Din05} (for which we give a somewhat different proof supported on the orbit space). 
We record all the important properties of the harmonic measure $\mu_\cO$ in the theorem below. 

We denote the basin of infinity in $\mathcal{O}$ of an unbalanced, planar correspondence by  
$$
\mathcal{A}_{\infty}\coloneqq\lbrace (z_k)_{k\in\mathbb{Z}}\in\mathcal{O}:z_k\to\infty,\ \mathrm{as}\ k\to+\infty\rbrace.
$$

\begin{thmx}\label{ddc-of-green} 
Let $\Gamma$ be an unbalanced, variable-separated, planar correspondence. Let $G:\mathcal{O}\to\mathbb{R}$ be its orbit space Green function as above. Then the following statements hold.
\begin{itemize}[leftmargin=8mm]
\item[(i)] $G$ is subharmonic and $\mu_\mathcal{O}\coloneqq dd^cG$ is a shift-invariant, ergodic measure.
\item[(ii)] The pushforward of $\mu_{\mathcal{O}}$ under projection to each coordinate yields Dinh's equidistribution measure.
\item[(iii)] $\mu_\cO$ is a measure of maximal entropy for the shift map on $\cO$, and $\supp(\mu_{\mathcal{O}})\subset\partial\mathcal{A}_{\infty}$.
\item[(iv)] Let $\mu_{\cO_+}$ be the pushforward of $\mu_{\mathcal{O}}$ under the projection map 
$p_+: \cO\to\cO_+$. Then, the iterated pre-images of non-exceptional points under the shift map 
are equidistributed with respect to~$\mu_{\cO_+}$.
\item[(v)] \emph{Repelling} periodic orbits of the shift map are equidistributed with respect to~$\mu_{\mathcal{O}}$.
\end{itemize}
\end{thmx}

\subsubsection*{An explicit formula for the characteristic exponent}

For a complex polynomial $f$ of degree $d\geq 2$, the characteristic exponent with respect to its measure of maximal entropy $\mu_f$ (which is supported on the Julia set) is an important quantity which measures the average exponential rate of expansion along a $\mu_f$-typical orbit. Let $G_f$ be the Green function for $f$. The following classical formula due to Przytycki \cite{Przytycki1985} (also see \cite{Manning1984}) connects the characteristic exponent to the Green function evaluated at the critical points, and plays an important role in polynomial dynamics:
$$
\int \log\left| f'\right| d\mu_f=\log d+\sum\limits_{f'(c)=0}G_f(c).
$$
This was generalized to polynomial automorphisms of $\mathbb{C}^2$ by Bedford-Smillie \cite{BedfordSmillie1998}, Jonsson \cite{Jon98} and Bedford-Jonsson \cite{BedfordJonsson2000}, to rational maps on $\widehat{\C}$ by DeMarco \cite{DeMarco2003}, and to endomorphisms of $\mathbb{\C}\mathbb{P}^k$ by Bassanelli--Berteloot \cite{BassanelliBerteloot2007}. 

In the context of unbalanced, variable-separated correspondences, defining the characteristic exponent with respect to the harmonic measure $\mu_\cO$ requires a suitable notion of the derivative of the shift map on the orbit space. We provide two equivalent formulations for this derivative, and establish a formula for the characteristic exponent analogous to the known result for polynomials.

For a variable-separated correspondence $\lbrace\mathtt{P}(w)=\mathtt{Q}(z)\rbrace$, let $B=\{z:\mathtt{P}'(z)=0\}$ and $C=\{z:\mathtt{Q}'(z)=0\}$. We have the following theorem.

\begin{thmx}\label{lyapunov-formula}
Let $\mu_\mathcal{O}$ be the harmonic measure above for the variable-separated correspondence $\lbrace \mathtt{P}(w)=\mathtt{Q}(z)\rbrace$. Then its characteristic exponent satisfies 
 $$
 \lambda(\mu_{\mathcal{O}})\coloneqq \int \log\left|\frac{\mathtt{Q}'(z_0)}{\mathtt{P}'(z_1)}\right|d\mu_{\mathcal{O}}=\log(d_1/d_2)+\sum_{z_c\in C}m_{z_c}G_0(z_c)-\sum_{z_b\in B}m_{z_b}G_0(z_b),
 $$
 and is always positive, where $m_{z_c}$ (respectively, $m_{z_b}$) denotes the multiplicity of $z_c$ as a zero of $\mathtt{Q}'(z)$ (respectively, of $\mathtt{P}'(z)$).
\end{thmx}

\subsection*{Structure of the paper}

The paper is structured as follows. In \S \ref{orbit_space_sec}, we define the orbit space of an algebraic correspondence and prove some of its basic topological properties. We then define and study projections of functions from the orbit space to the truncated algebraic curves using appropriate fiberwise measures. In \S \ref{laplacian_sec}, we define subharmonic functions on $\mathcal{O}$, introduce the notion of Laplacians of such functions, and prove Theorem \ref{ddc-gives-measure}. \S \ref{planar_family_sec} is devoted to the study of Ingram's escape rate function $G$, its Laplacian $\mu_\cO$, and various properties of this measure. Specifically, we prove subharmonicity of $G$ and the relation between $\mu_\cO$ and Dinh's equidistribution measure in \S \ref{section:dynamicalgreens}, identify $\mu_\cO$ as a maximal entropy measure for the shift map in \S \ref{mme_subsec}, and study the support of $\mu_\cO$ in \S \ref{mme_supp_subsec}. In \S \ref{equidistibute_sec}, we characterize $\mu_{\cO_+}$ (the pushforward of $\mu_\cO$ to the one-sided orbit space) as the equidistribution measure for iterated pre-images. We also obtain ergodicity of the measure $\mu_\cO$ as an application of this equidistribution result. Finally, in \S \ref{char_exp_sec}, we introduce the notion of characteristic exponent of the shift map with respect to the measure $\mu_\cO$, and prove Theorem~\ref{lyapunov-formula}. Appendix~\ref{bottcher_sec} develops a basic theory of holomorphic functions on orbit spaces, and proves the existence of B{\"o}ttcher coordinates for the correspondences under consideration. In Appendix~\ref{pesin_sec}, we prove the existence of Pesin unstable manifolds and we sketch a proof of equidistribution of repelling cycles to $\mu_\cO$, completing the proof of Theorem \ref{ddc-of-green}.

\subsection*{Historical remarks}
In the 1960s, Brolin \cite{Bro65} proved that for any complex polynomial, 
the iterated preimages of all but at most one point in $\mathbb{C}$ are equidistributed 
with respect to  the harmonic measure on the Julia set. 
Moreover, the corresponding Green function 
can be dynamically recognized in the basin of infinity as the escape rate to $\infty$. 
This foundational work (which was a PhD thesis under advice of Lennart Carleson)
established a connection between the Fatou-Julia theory and the Potential Theory. 

For general rational endomorphisms of the Riemann sphere, 
Brolin's argument does not work as it requires the presence of a fully ramified fixed point.
In the early 1980s, the second author \cite{Lyu82,Lyubich1983}
and Freire-Lopes-Man{\'e} \cite{FreLopMan83} approached the equidistribution problem using ergodic theory
and Thermodynamical Formalism, and they proved that the equidistribution measure is the unique measure of maximal entropy.

However, this measure cannot be interpreted anymore as the harmonic measure on the 
Julia set on the Riemann sphere. It turns out, though, that it can be lifted  to a
harmonic measure in the sense of the Pluripotential Theory in $\mathbb{C}^2$ \cite{HubPap}.

\subsection*{Acknowledgments}
The fourth author gratefully acknowledges the Institute for Mathematical Sciences at Stony Brook for its hospitality and support during his visits in the fall of 2025 and summer of 2026, where part of this work was carried~out.

\section{The orbit space of a correspondence}\label{orbit_space_sec}

\subsection{Algebraic correspondences and orbit spaces}\label{holo_cor_subsec}

\subsubsection{The basic objects}\label{basic_sec}

\begin{definition}\label{alg_corr_def}
An \emph{algebraic correspondence} on the Riemann $\widehat{\C}$ is the closure 
$$
\overline\Gamma=\ \overline{\lbrace (z,w)\in\mathbb{C}\times\mathbb{C}\, |\, P(z,w)=0\rbrace}\subset \widehat{\C}\times \widehat{\C}
$$
of the zero set of a non-constant polynomial $P\in\C[z,w]$. Throughout this paper, we shall assume that $\Gamma$ does not contain any vertical or horizontal irreducible components, and that the polynomial $P$ defining $\Gamma$ is square-free.

Let $\pmb{\pi}_j:\widehat{\C}\times \widehat{\C}\to \widehat{\C}$, $j\in\{1,2\}$, be the projection to the $j$-th coordinate. The set $\overline\Gamma$ gives rise to a multivalued map on $\widehat{\C}$ as
    $$
    F(z)=\pmb{\pi}_2(\pmb{\pi}_1^{-1}(z)\cap\overline\Gamma).
    $$

We say that a correspondence $F$ (defined on $\widehat{\C}$) acts on the complex plane $\C$ if it satisfies the property $F(\infty)=F^{-1}(\infty)=\{\infty\}$. In this case, $\C$ is fully invariant under the action of the multivalued map $F$. In this situation, we say that $F$ is a \emph{planar} (algebraic) correspondence.  
\end{definition}

\begin{remark}\label{planar_action_rem}
  A correspondence $F$ defined on $\widehat{\C}$ acts on the complex plane $\C$ precisely when the leading coefficients of $z$ and $w$ in the polynomial $P(z,w)$ are constants. In this case, the graph of $F\vert_{\C}$ is given by $\Gamma= \overline\Gamma\, \setminus\, \{(\infty,\infty)\}$. 
\end{remark}
\smallskip
\noindent\textbf{Convention.} Unless otherwise stated, we will assume that the correspondences in this paper are planar correspondences. In this situation, we shall regard $\pmb{\pi}_j$ as maps from $\C\times \C$ to $\C$, and consider $F$ as a multivalued map from $\C$ to $\C$. That is, for $z\in \C$, $$
    F(z)=\pmb{\pi}_2(\pmb{\pi}_1^{-1}(z)\cap \Gamma).
    $$\smallskip

Note that a point $w\in \C$ has $\deg_z(P)=d_1$ pre-images under $F$, counted with multiplicity. Similarly, a point $z\in \C$ has $\deg_w P=d_2$ (forward) images under $F$, counted with multiplicity. In this case, the correspondence $F$ is said to have bi-degree $(d_1,d_2)$. The natural number $d_1$ (respectively, $d_2$) is the degree of $(\pmb{\pi}_2\vert_\Gamma)$ (respectively, $(\pmb{\pi}_1\vert_\Gamma)$). We call a correspondence $F$ balanced (respectively, unbalanced) if $d_1=d_2$ (respectively, if $d_2< d_1$).

Throughout this paper, we will use the notation $\mathcal{C}(X)$ to denote the space of continuous functions on a topological space $X$, and $\mathcal{C}_c(X)$ to denote the subspace of compactly supported continuous functions.

Let $\chi:U\to V$ be a holomorphic map that is nonconstant on each irreducible component, with $U$ either a Riemann surface or algebraic curve, $V$ a Riemann surface and $\phi\in \mathcal{C}_c(U)$. The \emph{pushforward of }$\phi$\emph{ under $\chi$} is 
$$
\chi_{\ast}\phi(v)\coloneqq\sum\limits_{u\in\chi^{-1}(v)}m_u\phi(u),
$$
where $m_u$ is the multiplicity of $u\in \chi^{-1}(v)$.  We have that $\chi_*\phi\in \mathcal{C}_c(V)$. In the case that $U$ is a Riemann surface, the \emph{multiplicity} $m_u$ is the local degree of $\chi$ at $u$. If $U$ is a singular algebraic curve, then the multiplicity $m_u$ is the sum of the local degrees of $\chi\circ \nu:\widetilde U\to V$ at all points lying above $u$ under the normalization $\nu: \widetilde U\to U$.  Intuitively, it is the number of points in $\chi^{-1}(x)$ close to $u$, for $x$ close to $\chi(u)$. For a Radon measure $\mu$ on $V$, we define the \emph{pullback of $\mu$ under $\chi$}, denoted by $\chi^*\mu$, by duality: 
$$
\langle\chi^{\ast}\mu,\phi\rangle\coloneqq\langle\mu,\chi_{\ast}\phi\rangle,
$$
for all $\phi\in \mathcal{C}_c(U)$. It follows from Riesz Representation Theorem that $\chi^*\mu$ is a Radon measure on $U$. This measure can also be seen to be obtained by integrating the counting measure on the fibers of $\chi$, with multiplicities, against $\mu$. (See \cite[Chapter~2]{Shafarevich2013} for background on normalizations of algebraic curves.)

If $\mu$ is a probability measure on $\C$, one can define its \emph{pullback under the correspondence $F$} as
$$
F^{\ast}\mu\coloneqq (\pmb{\pi}_1)_*((\pmb{\pi}_2\vert_\Gamma)^{\ast}\mu).
$$
Equivalently, for $\phi\in \mathcal{C}_c(\C)$, define the \emph{pushforward of $\phi$ under $F$}, denoted by $F_*\phi$, as 
$$
F_*\phi(z)=\sum_{y\in F^{-1}(z)}m_y\phi(y).
$$ 
Here, $m_y$ is the multiplicity of $y\in F^{-1}(z)$, and it is defined as the sum of the local degrees of $\pmb{\pi}_2\circ \nu_{\Gamma}:\widetilde\Gamma\to \C$ at all points lying above $(y,z)$ in $\widetilde \Gamma$, and where $\nu_{\Gamma}:\widetilde \Gamma\to \Gamma$ is the normalization. The multiplicity of $w\in F(z)$ is defined analogously using the projection to the first coordinate. Then one defines the pullback of $\mu$ under $F$ by $$\langle F^*\mu,\phi\rangle=\langle \mu,F_*\phi\rangle.$$ The measure $F^{*}(\mu)$ has mass $d_1$. For a more general setup, and a more detailed treatment of pullbacks of currents by holomorphic maps or correspondences, see \cite{DinhSibony2007}.

We remind the reader of the notations $\mathcal{O}$ and $\mathcal{O}_+$ from \eqref{eq:shiftO} and \eqref{eq:shiftOplus}.
We let $\sigma$ (respectively, $\sigma_+)$ denote the left-shift map on $\mathcal{O}$ (respectively, $\mathcal{O}_+$). These maps are defined by
$$
\left(\sigma\left(\widehat{z}\right)\right)_{n}=z_{n+1},\quad \forall n\in \Z,
$$ 
and
$$
\left(\sigma_+\left(\widehat{z}_+\right)\right)_{n}=z_{n+1},\quad  \forall n\geq 0,$$
where $\widehat z=(\dots,z_{-1},z_0,z_1,\dots)$ and $\widehat{z}_+=(z_0,z_1,\dots)$.

\subsubsection{Topological properties of $\cO$}\label{proj_map_subsubsec}
We equip $\C^\Z$ with the product topology, and the space $\cO$ with the subspace topology from $\C^\Z$. The resulting topological space $\cO$ is called the \emph{orbit space} of a correspondence. Let $d_\C$ denote Euclidean metric on $\C$. Then, the metric
\begin{equation}
d(\widehat{z},\widehat{w})=\sum_{k\in \mathbb{Z}}\frac{d_{\C}(z_k,w_k)}{2^{|k|}(1+d_{\C}(z_k,w_k))},
\label{non_compact_metric_eq}
\end{equation}
induces the above subspace topology on $\cO$.

\begin{remark}
    We observe that the orbit space for correspondences on the sphere can be constructed in a similar way. Using the spherical metric $d_{\widehat{\C}}$ on $\widehat{\C}$ we equip the orbit space with the metric
$$    d(\widehat{z},\widehat{w})=\sum_{k\in \mathbb{Z}}\frac{d_{\widehat{\C}}(z_k,w_k)}{2^{|k|}},
    \label{compact_metric_eq}
$$
and we observe that the results in this section hold in the spherical situation as well. However, the current work focuses on the planar setting.
\end{remark}

The space $\cO$ does not have a natural complex structure. However, one can view the orbit space $\cO$ as an inverse limit of algebraic curves (see \cite{LyuMin97} for inverse limits for rational maps). This structure will play a crucial role (for instance, in defining the notion of Laplacian on $\cO$) in the rest of the paper. 

To formalize this perspective, we now introduce a family of algebraic curves and associated projection maps. For $k\in\Z$, we define the projections 
$$
p_k:\mathcal{O}\to \C,\quad p_k(\widehat{z})=z_k.
$$ 

For each $n,m\in\mathbb{Z}$, $n\leq m$, let 
$$
P_{n,m}:\mathcal{O}\to \C^{m-n+1}
$$ 
denote the projection given by $P_{n,m}\coloneqq p_{n}\times\cdots\times p_{m}$. We define the length $m-n+1$ orbit spaces as their images:
\begin{eqnarray*}
\mathcal{O}_{n,m}&=&P_{n,m}(\mathcal{O})\\
&=&\left\lbrace (z_n,z_{n+1},\cdots ,z_{m-1},z_m)\in \C^{m-n+1}: z_{k+1}\in F(z_k), n\leq k\leq m-1\right\rbrace,
\end{eqnarray*}
with the convention that if $n=m$, then $\cO_{n,n}=\C$. Observe that the shift map $\sigma:\cO\to\cO$ 
lifts the action of $F$ in the sense that $p_0\circ\sigma\circ p_0^{-1}=F$, and it is a self-homeomorphism of $\mathcal{O}$. On $\mathcal{O}_{+}$, we have the shift $\sigma_+:\mathcal{O}_+\to \mathcal{O}_+$ defined by forgetting the first coordinate. This is a degree $d_1$ endomorphism. 
\\

We say that $\widehat{A}\subset\mathcal{O}$ is a \emph{cylinder set}  if there exist $N,M\in\mathbb{Z}$, $N\leq M$, and $A_j\subset \C$ open, $j\in\{N,\cdots, M\}$, such that $\widehat{A}=P^{-1}_{N,M}(A_{N}\times A_{N-1}\times\dots \times A_M)$. We observe that cylinder sets generate the topology on $\mathcal{O}$.

\begin{lem}\label{le:locallycompact}
    $\mathcal{O}$ is locally compact.
\end{lem}
\begin{proof}
Let us first show that the set $\mathcal{O}$ is closed in $\C^\Z$. To this end, define
$$
\pi_{k,k+1}:\C^\Z\to \C^2,\quad \pi_{k,k+1}(\widehat z)=(z_k,z_{k+1}),
$$
and denote the graph of our correspondence $F$ by 
$$
\Gamma_F\coloneqq \{(z,w):w\in F(z)\}.
$$
    Then $\Gamma_F$ is a closed set and by continuity of $\pi_{k,k+1}$, so is $\pi_{k,k+1}^{-1}(\Gamma_F)$ for each $k$. Thus  $$\mathcal{O}=\bigcap_{k\in \mathbb{Z}}\pi_{k,k+1}^{-1}(\Gamma_F)$$
    is closed. 

We proceed to establish local compactness of $\cO$. As $\mathcal{O}$ is Hausdorff (as it is a metric space), it suffices to prove that for any $\widehat z\in \mathcal {O}$, there is an open neighborhood $\widehat{U}\ni\widehat z$ in $\cO$ and a compact set $\widehat{K}\subset\cO$ such that $\widehat{U}\subset\widehat{K}$.
    Let $\widehat z\in \mathcal {O}$. Take an open neighborhood $U$ of $z_0$ in $\C$ with compact closure $K$. The set $\widehat{U}\coloneqq p_0^{-1}(U)$ is open in $\mathcal{O}$ by definition. Next, since $F^k$ is continuous for each $k$, in the sense that $F^k(z)$ moves continuously in the Hausdorff topology with respect to $z$, it follows that $F^k(K)$ is compact for all $k$. Consequently, the product of compact sets $\prod_{k\in \mathbb{Z}}F^k(K)$ is compact in $\C^\Z$. Since $\cO$ is closed, we conclude that 
    $$
    \widehat K\coloneqq \mathcal O\bigcap \left(\prod_{k\in \mathbb{Z}}F^k(K)\right)
    $$ 
    is compact. By definition of $\mathcal{O},$ we have $\widehat K=p_{0}^{-1}(K)$ implying that $\widehat U\subset \widehat K$. This concludes the proof.
\end{proof}
\begin{remark}
    Note that a similar proof as above gives that $\cO$ is in fact $\sigma$-compact, and that the projection maps $P_{N,M}$ are proper. We shall utilize this going forward. 
\end{remark}
\begin{lem}\label{le:projopen}
    The projection maps $P_{N,M}$ are open.
\end{lem}
\begin{proof}
     It suffices to show that $P_{N,M}(\widehat{U})$ is open for any cylinder set $\widehat{U}=P^{-1}_{n,m}(V)$, where $V=V_n\times V_{n+1}\times \dots \times V_m$, with each $V_j\subset \C$ open. Observe that for all $k,l\geq 0$, we can write $\widehat{U}=P_{n-k,m+l}^{-1}(\C^k\times V\times \C^l)$. Consequently, we can without loss of generality assume that $n\leq N\leq M\leq m$. 
     
     Now, first, define $A_n\coloneqq V_n$ and $ B_m\coloneqq V_m$. Then, for $j\in\{n+1,\dots N\}$, define $A_{j}=F(A_{j-1})\cap V_j$, and for $j\in\{m-1,m-2,\cdots,M\}$, define $B_{j}=F^{-1}(B_{j+1})\cap V_j$. The correspondences $F$ and $F^{-1}$ have no vertical or horizontal components, and therefore send open sets to open sets. This implies that $A_N$ and $B_M$ are open. If $N<M$, we find that $$P_{N,M}(\widehat{U})=\mathcal{O}_{N,M}\cap \left(A_N\times V_{N+1}\times V_{N+2}\times \dots \times V_{M-1}\times B_M\right),$$
     and if $N=M$, 
     $$P_{N,M}(\widehat{U})=P_{N,N}(\widehat{U})=\mathcal{O}_{N,N}\cap \left(A_N\cap B_N\right).$$
     The equalities hold since the right hand sides consist precisely of the finite orbit segments that can be extended in both directions to an orbit in $\widehat{U}$.
     In particular, $P_{N,M}(U)$ is open.
\end{proof}
\newpage
\subsection{Fibered measures, projections of functions, and cylinder functions}\label{fibered_meas_proj_subsec}
\subsubsection{Fibered measures}
For each $(z_N,\cdots, z_M)\in\mathcal{O}_{N,M}$ we shall define a probability measure on its fiber under $P_{N,M}$ by prescribing the measure on the cylinder sets above $(z_N,\cdots, z_M)$. Let
$$
\pi^{n,m}_{N,M}:=P_{N,M}\circ P_{n,m}^{-1}:\cO_{n,m}\to\cO_{N,M}
$$
be the projection mapping $(z_{n},\dots,z_N,\dots,z_M,\dots,z_m)\mapsto(z_N,\dots,z_M)$.

A cylinder set $\widehat{A}$ in $P^{-1}_{N,M}(z_N,\dots z_M)$ is a set of the form 
$$P^{-1}_{n,m}(A_n\times\dots \times A_{N-1}\times \{z_N\}\times \dots \times \{z_M\}\times A_{M+1}\times \dots \times A_m)$$
for some $n\leq N$, $m\geq M$.

Write $(A_n\times\dots \times A_{N-1}\times \{z_N\}\times \dots \times \{z_M\}\times A_{M+1}\times \dots \times A_m)=B$ and define 
\begin{equation}\label{eq:numeasures}
    \mu_{n,m}^{(z_N,\cdots, z_M)}(B)\coloneqq\frac{1}{d_1^{N-n}d_2^{m-M}}\sum_{\xi}m_\xi\, \delta_{\xi}(B),
\end{equation}
where $\delta_{\xi}$ is the Dirac measure supported at the point $\xi=(z_n,\dots ,z_N,\dots,z_M, \dots, z_m)$, the sum runs over all $\xi =(z_n,\dots ,z_N,\dots,z_M, \dots, z_m)\in (\pi^{n,m}_{N,M})^{-1}(z_N,\cdots,z_M)$, and $m_\xi$ is the multiplicity of $\xi\in (\pi^{n,m}_{N,M})^{-1}(z_N,\cdots,z_M)$. Equivalently, $\mu_{n,m}^{(z_N,\dots,z_M)}$ is the normalized pullback of $\delta_{(Z_N,\dots,Z_M)}$ to $\cO_{n,m}$. 

To precisely define the multiplicity $m_\xi$ in this setting, let $z_{j}\in F^{-1}(z_{j+1})$ with multiplicity $e_j$ for $j=n,n+1,\dots N-1$ and $z_{j+1}\in F(z_j)$ with multiplicity $e_j$ for $j=M,\dots m-1$.  Then
$$m_\xi= \prod_{j=n}^{N-1}(e_j) \prod_{j=M}^{m-1}(e_j).$$

Since the total multiplicity of the points in $F^{-1}(z)$ is $d_1$ and the total multiplicities of the points in $F(z)$ is $d_2$, the family of measures 
$$(\mu_{n,m}^{(z_N,\dots, z_M)})_{n\leq N, m\geq M}$$ is consistent under the natural projection functions, and they are probability measures. 
Consequently, using the Kolmogorov extension theorem  (see e.g., \cite[Theorem~2.4.3]{Tao11}), we obtain a Borel probability measure $\nu^{(z_N,\cdots, z_M)}$ on $\C^{\N}\times \lbrace z_N\rbrace\times\dots\times\lbrace z_M\rbrace\times \C^{\N}$, whose support is contained in  $P_{N,M}^{-1}(z_N,\dots,z_M)$, and whose finite dimensional distributions are the $\mu_{n,m}$; i.e., for an $\widehat{A}$ as above, $\nu^{(z_N,\cdots, z_M)}(\widehat{A})=\mu_{n,m}(B)$.

\begin{remark}
For $(z_N,\cdots, z_M)\in\mathcal{O}_{N,M}$, there are $d_1^\ell d_2^\ell$ elements (counted with multiplicities) in $\cO_{N-\ell,M+\ell}$ that extend $(z_N,\cdots, z_M)$. The number $ \nu^{(z_N,\cdots, z_M)}(\widehat{A})$ can be regarded as the asymptotic proportion of such `extended orbit segments' participating in the set $\widehat{A}$.
\end{remark}

\subsubsection{Averaging projections of functions}\label{proj_via_average_subsubsec}
In \S \ref{alg_corr_def} we defined the push-forward of a function $\phi$ by a holomorphic map $\chi$ 
of finite degree by summing $\phi$  over the fibers of $\chi$. Instead, we can consider the 
{\em averaging push-forward} of $\phi$ by averaging it over the fibers.
This notion can be promoted to some more general settings.

First, we can lift a function $\psi:\mathcal{O}_{N,M}\to\C$ to $\mathcal{O}$ as 
$$
\widehat{\psi}:\cO\to\C,\quad \widehat{\psi}\coloneqq \psi\circ P_{N,M}.
$$

We now describe an operation on functions that is opposite to lifting. Let $\phi:\mathcal{O}\to \mathbb{C}$ be continuous. For each $N\leq M$, define  $\phi_{N,M}:\mathcal{O}_{N,M}\to \mathbb{C}$ as
\begin{equation}\label{eq:phiNM}
\phi_{N,M}(z_N,\cdots,z_M)
  \coloneqq
  \int\limits_{P_{N,M}^{-1}(z_N,\cdots,z_M)}
    \phi(\widehat{w}) \, d\nu^{(z_N,\cdots,z_M)}(\widehat{w}),
\end{equation}
when the integral converges. The function $\phi_{N,M}$ is called the 
\emph{(averaging) projection of $\phi$ to $\mathcal{O}_{N,M}$}. In the special case when $N=M$, we shall denote the projection by $\phi_N$. This projection can also be defined when $\phi:\mathcal{O}\to\mathbb{R}\cup\lbrace -\infty\rbrace$ is upper semi-continuous if the integral either converges or equals $-\infty$. We shall address the question of existence of projections of continuous (respectively, upper semi-continuous) functions in \S \ref{proj_exist_subsubsec}. This will require the notion of \emph{cylinder functions} defined below.

\begin{definition}\label{cyl_def}
   A \emph{cylinder function} $\phi$ on $\mathcal{O}$ (resp. $\mathcal{O}_+$) is a function that only depends on a finite number of coordinates. That is, there is finite subset $J\subset \Z$ (resp $\N)$ and a function $\psi: \C^J \to Y$ such that for $\widehat{z}\in\cO$, we have
    $$
    \phi(\widehat{z})=\psi((z_j)_{j\in J}),
    $$
    where $Y=\mathbb{C}$ or $\mathbb{R}\cup\lbrace -\infty\rbrace$.   
\end{definition}
   
   \begin{lem}\label{cyl_func_char_lem}
    A function $\phi$ is a cylinder function if and only if there exist $N,M$ with  $N\leq M$ such that $\phi_{N,M}$ exists and $\phi=\widehat{\phi_{N,M}}$.    
    \end{lem}
    \begin{proof}
    Let $\phi$ be a cylinder function that depends only on the coordinates $N,\cdots,M$. Then $\phi$ is constant on the fiber $P_{N,M}^{-1}(z_N,\cdots,z_M)$, for each $(z_N,\cdots,z_M)\in\cO_{N,M}$. By Formula~\eqref{eq:phiNM}, this means that $\phi(\widehat{z})=(\phi_{N,M}\circ P_{N,M})(\widehat{z})$, for $\widehat{z}\in\cO$.

    Conversely, let $\phi=\phi_{N,M}\circ P_{N,M}$ for some $N,M$ with $N\leq M$. As $\phi_{N,M}$ is a function of the coordinates $z_N,\cdots,z_M$ of a point $\widehat{z}\in\cO$, it follows that the value $\phi(\widehat{z})$ also depends on the coordinates $z_N,\cdots,z_M$ only. Thus, $\phi$ is a cylinder function.
    \end{proof}

We shall denote by $\mathrm{Cyl}_c(\mathcal{O})$ (respectively, $\mathrm{Cyl}_c(\mathcal{O}_+)$) the space of compactly supported continuous cylinder functions on $\cO$ (respectively, $\cO_+$).

\begin{lem}\label{le:compactcylinderaredense}
    The space $\mathrm{Cyl}_c(\mathcal{O})$ and $\mathrm{Cyl}_c(\mathcal{O}_+)$ are dense in $\mathcal{C}_c(\mathcal{O})$ and $\mathcal{C}_c(\mathcal{O}_+)$ respectively.
\end{lem}
\begin{proof}
Density of $\mathrm{Cyl}_c(\mathcal{O}_+)$ in $\mathcal{C}_c(\mathcal{O}_+)$ follows from density of $\mathcal{C}_c(\mathcal{O})$ in $\mathrm{Cyl}_c(\mathcal{O})$, so we prove the latter statement.
Take $f\in \mathcal{C}_c(\mathcal{O})$ with compact support $K\subset\cO$, and fix $\varepsilon>0$. 

Let $\phi\in \mathcal{C}_c(\C)$ be such that $0\leq \phi\leq 1$ everywhere and $\phi\equiv 1$ on $p_0(K)$. Define $\eta\coloneqq\phi \circ p_0:\cO\to\C$. Then $\eta$ has compact support $K'$ by properness of $p_0$, and $K\subset K'$ (as $\eta\equiv 1$ on $K$). Further, $\eta$ is a cylinder function depending only on the $0$-th coordinate. 

We can restrict continuous cylinder functions in $\mathcal{C}(\cO)$ to the compact set $K'$ producing cylinder functions in $\mathcal{C}(K')$. By the Stone--Weierstrass theorem, these restricted cylinder functions are dense in $\mathcal{C}(K')$ with respect to the supremum norm. 
As $f\in\mathcal{C}(K')$, the above discussion gives a continuous cylinder function $g:\cO\to\C$ such that 
$$
\|f-g\|_{K'}<\varepsilon.
$$
Now, $h\coloneqq g\cdot \eta$ is an element of $\mathrm{Cyl}_c(\cO)$ supported on the compact set $K'$. We claim that 
$$
\sup\lbrace|f(\widehat{z})-h(\widehat{z})|: \widehat{z}\in\cO\rbrace<\varepsilon.
$$
Indeed, on $K$, we have $\eta(\widehat{z})=1$, and hence
$$
|f-h|=\vert f-g\vert<\varepsilon.
$$ 
On $K'\setminus K$, as $f\equiv 0$ and $\vert\eta(\widehat{z})\vert\leq 1$, we have that 
$$
|f-h|=|h|\leq |g|=|g-f|<\varepsilon.
$$
Finally on $\mathcal{O}\setminus K'$, both $f$ and $h$ vanish, implying
$$
|f-h|\equiv 0.
$$\end{proof}
\subsubsection{Properties of projections of functions}\label{proj_exist_subsubsec}
\begin{lem}\label{le:contNM}
    If $\phi:\mathcal{O}\to\mathbb{C}$ continuous, then $\phi_{N,M}:\mathcal{O}_{N,M}\to\mathbb{C}$ exists and is continuous.
\end{lem}
\begin{proof}
Observe that $\phi$ is measurable because it is continuous. Since the projection $P_{N,M}$ is proper, the set $\widehat{K}\coloneqq P_{N,M}^{-1}(z_N,\cdots,z_M)$ is compact, $\phi$ has a maximum $M$ and minimum $m$ on $\widehat{K}$. In addition, $\nu^{(z_N,\cdots,z_M)}$ is a probability measure supported on $\widehat{K}$. Thus,
    $$
    \phi_{N,M}(z_N,\cdots,z_M)=\int_{\widehat{K}}\phi\ d\nu^{(z_N,\cdots,z_M)}\leq\max\lbrace \phi(\widehat{w}):\widehat{w}\in \widehat{K}\rbrace\leq M
    $$ and $$
    \phi_{N,M}(z_N,\cdots,z_M)=\int_{\widehat{K}}\phi\ d\nu^{(z_N,\cdots,z_M)}\leq\min\lbrace \phi(\widehat{w}):\widehat{w}\in \widehat{K}\rbrace\geq m$$
    Therefore, $\phi_{N,M}(z_N,\cdots,z_M)\in\mathbb{R}$ is well-defined.

To prove continuity of $\phi_{N,M}$, we argue that it is a uniform limit of continuous functions on  every compact set $K\subset\cO_{N,M}\subset \C^{M-N+1}$. For a compact set $K\subset\mathcal{O}_{N,M}$, the preimage $\widehat{K}=P_{N,M}^{-1}(K)\subset\mathcal{O}$ is also compact by properness of $P_{N,M}$. Thus, as explained in the proof of Lemma~\ref{le:compactcylinderaredense}, there exists a continuous cylinder function $\psi:\mathcal{O}\to\mathbb{C}$ with $\sup\{|\psi(\widehat{z})-\phi(\widehat{z})|: \widehat{z}\in \widehat{K}\}<\varepsilon$. It follows that
$$
\sup_{(z_N,\cdots,z_M)\in K}|\psi_{N,M}(z_N,\cdots,z_M)-\phi_{N,M}(z_N,\cdots,z_M)|<\varepsilon.
$$
To complete the proof, it now suffices to show that $\psi_{N,M}$ is continuous.
Let $N_0,M_0\in\mathbb{Z}$ be such that $N_0<M_0$ and $\psi$ depends only on coordinates with index in $\lbrace N_0,\cdots,M_0\rbrace$. Choose $n\leq \min\lbrace N_0,N\rbrace$ and $m\geq\max\lbrace M_0,M\rbrace$. Then $\psi=\psi_{n,m}\circ P_{n,m}$ is continuous. We can write
$$
\psi_{N,M}(z_N,\cdots,z_M)=\frac{1}{d_1^{N-n}d_2^{m-M}}\sum\psi_{n,m}(z_n,\cdots,z_m),
$$
where the sum runs over points $(z_n,\cdots,z_m)$ in the finite set $\left(\pi^{n,m}_{N,M}\right)^{-1}(z_N,\cdots,z_M)$, counted with multiplicity. Here $\pi^{n,m}_{N,M}$ is the projection from $\mathcal{O}_{n,m}$ to $\mathcal{O}_{N,M}$. This finite set depends continuously in the Hausdorff topology on $(z_N,\cdots,z_M)\in \mathcal{O}_{N,M}$, and since we count its points with multiplicity, we obtain continuity of $\psi_{N,M}$.
\end{proof}

\begin{lem}
If $\phi:\mathcal{O}\rightarrow\mathbb{R}\cup\lbrace -\infty\rbrace$ is upper semi-continuous, then for all $N,M\in\Z$ with $N\leq M$, the projection $\phi_{N,M}:\mathcal{O}_{N,M}\rightarrow\mathbb{R}\cup\lbrace -\infty\rbrace$ is well-defined and upper semi-continuous.
\end{lem}
\begin{proof}
    The proof of $\phi_{N,M}$ being well-defined is very similar to the first part of the proof of Lemma~\ref{le:contNM}. The function $\phi$ is measurable because it is upper semi-continuous and since $P_{N,M}$ is proper, the set $\widehat{K}\coloneqq P_{N,M}^{-1}(z_N,\cdots,z_M)$ is compact, and so the upper semi-continuous function $\phi$ has a maximum on $\widehat{K}$. Thus,
    $$
    \phi_{N,M}(z_N,\cdots,z_M)=\int_{\widehat{K}}\phi\ d\nu^{(z_N,\cdots,z_M)}\leq\max\lbrace \phi(\widehat{w}):\widehat{w}\in \widehat{K}\rbrace<\infty.
    $$
    Therefore, $\phi_{N,M}(z_N,\cdots,z_M)\in\mathbb{R}\cup\lbrace -\infty\rbrace$ is well-defined. 

    To prove upper-semi continuity, let $\tau_n\to \tau$, where $\tau_n, \tau \in \mathcal{O}_{N,M}$. For each continuous $\psi:\mathcal{O}\to \C$, Lemma~\ref{le:contNM} gives precisely that $$\int \psi\, \nu^{\tau_n}\to \int \psi\, \nu^{\tau},$$ which implies that $\nu^{\tau_n}\to \nu^{\tau}$ weakly. The set $K\coloneqq \{\tau\}\cup \{\tau_n:n\geq 0\}$ is compact and $P_{N,M}$ is proper so $\phi$ attains its maximum on $P_{N,M}^{-1}(K)$, and all measures $\nu^{\tau_n}, n\geq 0$ and $\nu^{\tau}$ are supported in $P_{N,M}^{-1}(K)$. It follows by the Portmanteau theorem that 
    \begin{align*}
        \limsup_{n\to \infty}\phi_{N,M}(\tau_n)&= \limsup_{n\to \infty}\int \phi d\nu^{\tau_n}\\&\leq \int \phi d\nu^{\tau}=\phi_{N,M}(\tau).
    \end{align*}
    That is, $\phi_{N,M}$ is upper semi-continuous.
\end{proof}

\begin{lem}\label{truncations_converge_lem}
If $\phi$ is continuous, then $\lim\limits_{\substack{N\to -\infty\\ M\to+\infty}}\widehat{\phi_{N,M}}=\phi$ locally uniformly.
\end{lem}

\begin{proof}
   Let $\widehat{z}\in\mathcal{O}$ and $\varepsilon>0$ be given. We want to find $\delta$, $N_0$, and  $M_0$ such that if $d(\widehat z,\widehat w)<\delta$, then $$|\widehat{\phi_{N,M}}(\widehat{w})-\phi(\widehat{w})|<\varepsilon$$ for all $N\leq N_0$ and $M \geq M_0$.

As $\phi$ is continuous, there exists $\delta_0>0$ such that if $\widehat{w}\in\mathcal{O}$ satisfies $d(\widehat{z},\widehat{w})<\delta_0$, then $$|\phi(\widehat{z})-\phi(\widehat{w})|<\varepsilon/2.$$  Find $M_0$ and $N_0$ such that $P_{N_0,M_0}^{-1}(w_{N_0},\cdots,w_{M_0})$ is contained in $B(\widehat w,\delta_0/2)$ for all $\widehat w\in \mathcal O$ (this is possible as fixing sufficiently many coordinates $(w_{N_0},\cdots,w_{M_0})$ forces the diameter of the fiber $P_{N_0,M_0}^{-1}(w_{N_0},\cdots,w_{M_0})$ to be arbitrarily small). Then, for all $\widehat w$ with $d(\widehat w, \widehat z)<\delta_0/2$, we have that if $\widehat y\in P_{N,M}^{-1}(w_N,\cdots,w_M)$, then $d(\widehat y,\widehat z)<\delta_0$ and so 
$$|\phi(\widehat w)-\phi(\widehat y)|\leq |\phi(\widehat w)-\phi(\widehat z)|+|\phi(\widehat z)-\phi(\widehat y)|<\varepsilon.$$ Thus,

\begin{align*}
    |\phi(\widehat w)-\widehat{\phi_{N,M}}(\widehat{w})|\leq\int\limits_{P_{N,M}^{-1}(w_N,\cdots,w_M)}|\phi(\widehat{w})-\phi(\widehat{y})|d\nu^{(w_N,\cdots, w_M)}(\widehat{y})
       \leq\varepsilon,
\end{align*}
       for all $N\leq N_0$ and $M\geq M_0$. 
       Thus, choosing $\delta=\delta_0/2$ and $N_0$ and $M_0$ as above works. 
\end{proof}

\section{The Laplacian \texorpdfstring{$dd^c$}{ddc} on the orbit space}\label{laplacian_sec} 
The goal of this section is to introduce an appropriate notion of Laplacian 
on the orbit spaces $\cO$ and $\cO^+$  of planar algebraic correspondence. 
The guiding principle is that
we want to regard these spaces as complex spaces in a suitable sense.
In the places where $\cO$ and $\cO^+$   have a structure of Riemann surface lamination, 
it can be naturally done in the leafwise sense (compare \cite{Sul93,LyuMin97}). 
However, the orbit spaces may have wild singularities that make this viewpoint
problematic.
Instead of dealing directly with these singularities,  
we treat the orbit spaces as projective limits of algebraic curves 
(finite-length orbit spaces, cf. \S \ref{proj_map_subsubsec})
\footnote{Technically, we have to deal with the normalizations of these curves.}
defining all relevant objects via this structure.
A particular goal of this section is to introduce in this way the Laplacian on the orbit spaces.

\subsection{Background on subharmonic functions}\label{subharmonic_subsec}
The following is a standard fact, see e.g. \cite[Lemme 1.3]{Varouchas1984} for the case when $h$ is assumed to be continuous. 

\begin{lem}\label{le:pushissub}
    Let $Y$ and $Z$ be Riemann surfaces, $f:Y\to Z$ be a finite (i.e., proper and non-constant) holomorphic map, and $h:Y\to [-\infty,\infty)$ be subharmonic (respectively, harmonic). Then the function
    $$
    f_* h:Z\to[-\infty,\infty),\quad f_* h(z)=\sum_{x\in f^{-1}(z)} h(x),
    $$
    is subharmonic (respectively, harmonic), 
    where the summation is taken with multiplicity.
\end{lem}

We set up some terminology, which will be used extensively in what follows. Let $\nu_N:\widetilde{\mathcal{O}}_{-N,N}\to\mathcal{O}_{-N,N} $ be the normalization of $\mathcal{O}_{-N,N}$, $N\geq 1$ (which is the identity map when $\widetilde{\mathcal{O}}_{-N,N}=\mathcal{O}_{-N,N}$ is non-singular) \cite{Gun90}.
Now let $M\geq N\geq 1$. Recall 
$\pi^{-M,M}_{-N,N}$ denotes the natural projection from $\cO_{-M,M}$ to $\cO_{-N,N}$. By \cite[Chap 8, §4.3]{GraRem84}, there exists a unique holomorphic map 
$$
\Pi^{-M,M}_{-N,N}:\widetilde{\mathcal{O}}_{-M,M}\to \widetilde{\mathcal{O}}_{-N,N}
$$ 
that lifts $\pi^{-M,M}_{-N,N}$ to the normalizations; i.e.,
$$
\nu_N\circ\Pi^{-M,M}_{-N,N}=\pi^{-M,M}_{-N,N}\circ \nu_M.
$$
(Here we have used the fact that none of the components $\Gamma_k$ defining $F$ are horizontal or vertical.)

\begin{definition}\label{orbit_space_subharmonic_def}
    We say that a function $f:\mathcal O\to \mathbb{R}\cup\{-\infty\}$, is \emph{subharmonic} if it is upper semi-continuous and for any $N\in \mathbb{N}$, $f_{-N,N}\circ \nu_N$ is subharmonic and is not identically zero on any component of $\widetilde{\mathcal{O}}_{-N,N}$.
\end{definition}

\begin{lem}\label{lem:maximumprinciple}
    If $f:\mathcal{O}\to\mathbb{R}\cup\lbrace -\infty\rbrace$ is subharmonic and continuous, then it satisfies the Maximum Principle. That is, for any precompact $U$, 
    $$
    \sup \{f(\widehat{z}):\widehat{z}\in U\}=\max \{f(\widehat{z}):\widehat{z}\in \partial U\}.
    $$
\end{lem}
\begin{proof}
     For each $n\in\mathbb{N}$, we have that $f_{-n,n}\circ\nu_n$ is subharmonic on $\widetilde{\mathcal{O}}_{-n,n}$, by definition. Let $U_n=\nu_n^{-1}(P_{-n,n}(U))$. By Lemma~\ref{le:projopen} and continuity of $\nu_n$, we have that $U_n$ is an open subset of $\widetilde{O}_{-n,n}$, and by continuity of $P_{-n,n}$ and properness of $\nu_n$, $U_n$ is precompact. By subharmonicity of $f_{-n,n}\circ\nu_n$, we have that there exists $\widetilde{\zeta}^{(n)}\in\partial U_n$ such that
    $$
    \max\left\lbrace f_{-n,n}\circ\nu_n(\widetilde{z})\,|\,\widetilde{z}\in\overline{U_n}\right\rbrace=f_{-n,n}(\nu_n(\widetilde{\zeta}^{(n)})).
    $$

    By continuity of $\nu_n$ and definition of $U_n$, we have that $\nu_n(\partial U_n)\subset \partial P_{-n,n}\left(U\right).$ Thus, the point $\zeta^{(n)}=\nu_n(\widetilde{\zeta}^{(n)})$ belongs to $\partial P_{-n,n}\left(U\right).$
    
    Since $P_{-n,n}$ is open and continuous and $U$ is precompact, $\partial P_{-n,n}\left(U\right)\subseteq P_{-n,n}\left(\partial U\right)$.
Therefore, there exists $\widehat{\zeta^{(n)}}\in\partial U$ such that

    $$f_{-n,n}\left(P_{-n,n}\left(\widehat{\zeta^{(n)}}\right)\right)=f_{-n,n}(\nu_n(\widetilde{\zeta}^{(n)})).$$
    Now, for any $\widehat z\in U$, any $\widetilde z\in \nu_n^{-1}(P_{-n,n}(\widehat z))$ belongs to $U_n$ so $$f_{-n,n}\left(P_{-n,n}\left(\widehat{\zeta^{(n)}}\right)\right)\geq f_{-n,n}\circ \nu_n (\widetilde z)= f_{-n,n}\circ P_{-n,n}(\widehat z).$$ By continuity of $f_{-n,n}\circ P_{-n,n}$, we obtain
    $$f_{-n,n}\left(P_{-n,n}\left(\widehat{\zeta^{(n)}}\right)\right)=\max\left\lbrace f_{-n,n}(P_{-n,n}(\widehat{z}))|\widehat{z}\in\overline{U}\right\rbrace.$$
    In particular, for each $n\geq 1$, we have that $f_{-n,n}\left(P_{-n,n}\left(\widehat{\zeta^{(n)}}\right)\right)\geq f_{-n,n}(P_{-n,n}(\widehat{z}))$, for all $\widehat{z}\in \overline{U}$.
      
    By compactness, the sequence $\left(\widehat{\zeta^{(n)}}\right)_{n\geq 1}\subseteq\partial U$ has a limit point, say $\widehat{\zeta}=\lim\limits_{k\to\infty}\widehat{\zeta^{(n_k)}}\in\partial U$. By continuity of $f$ and since $f_{-n,n}\left(P_{-n,n}\left(\widehat{z}\right)\right)\to f(\widehat{z})$ locally uniformly by Lemma~\ref{truncations_converge_lem}, it follows that $f_{-n_{k},n_{k}}\left(P_{-n_{k},n_{k}}\left(\widehat{\zeta^{(n_k)}}\right)\right)\to f(\widehat{\zeta})$. Consequently, for every $\widehat{z}\in\overline{U}$,
    $$
    f\left(\widehat{\zeta}\right)=\lim_{k\to \infty}f_{-n_{k},n_{k}}\left(P_{-n_{k},n_{k}}\left(\widehat{\zeta^{(n_k)}}\right)\right)\geq \lim_{k\to \infty}f_{-n_{k},n_{k}}\left(P_{-n_{k},n_{k}}\left(\widehat{z}\right)\right) = f(\widehat{z}).
    $$
    Since $\widehat{\zeta}\in \partial U$, this is the desired statement.     
\end{proof}

\subsection{Orbit space Laplacian as limit of Riemann surface Laplacians}\label{orbit_space_laplacian_subsec}

For the projection $P_{N,M}$, we define the \emph{averaging pullback operator $P_{N,M}^\#$ on measures} by integrating the fiberwise measures $\nu_{N,M} (z_N\dots z_M) $ for $P_{N.M}$ over a base measure $\mu$ on $\mathcal O_{N,M}$:
$$
    P_{N,M}^\#\mu (X) = \int_{\mathcal O_{N,M}} \nu_{N,M} (\tau) (X\cap P_{M,N}^{-1} (\tau)) \, d\mu (\tau) 
$$
for any measurable set $X\subset \mathcal O$. 
It can also be defined by duality as follows.

For any compactly supported continuous function $\phi:\mathcal O\to \mathbb{C}$, we define
\[
\langle P_{N,M}^\#\mu,\phi\rangle\coloneqq\int \phi_{N,M}d\mu.
\]
This prescription defines a positive (continuous) linear functional on $\mathcal{C}_c(\cO)$.
As $\mathcal{O}$ is locally compact (by Lemma~\ref{le:locallycompact}), the Riesz representation theorem implies that this linear functional is represented by a unique measure that we denote by $P_{N,M}^\#\mu$. Note that if $\mu$ is a probability measure, then so is $P_{N,M}^\#\mu$. Notice that the averaging pullback of measures is dual to the averaging projection of functions (see \S \ref{proj_via_average_subsubsec}).

\begin{remark}
    We remark for later reference that, in particular,
    for a measure $\mu$ on $\C$,  
    we have the averaging pullback $p_n^{\#}\mu =  P_{n,n}^{\#}\mu$ 
    (where $p_n:\cO\to \C$ is the projection to the $n$-th coordinate).
\end{remark}

We use the convention that
$$
d=\partial + \overline{\partial},\quad d^c=\frac{i}{2\pi}(\overline{\partial}-\partial), 
$$
so that 
$$
\quad dd^c=\frac{i}{\pi}\partial \overline{\partial}.
$$
Recall that $dd^c h$, where $h$ is subharmonic on a (disjoint union of) Riemann surface(s) $S$, defines a Radon measure on $S$. We shall use the averaging pullback operator and this fact to define the desired notion of Laplacian on the orbit space. We first need a preliminary lemma, which motivates the normalization factor in Definition~\ref{laplacian_def} below.

We denote by $d_1,d_2$ the degrees in the forward and backward direction of our correspondence $F$, respectively. Recall also the notation $\pi^{-M,M}_{-N,N}=P_{-N,N}\circ P_{-M,M}^{-1}:\cO_{-M,M}\to\cO_{-N,N}$.

\begin{lem}\label{le:changing N}Let $f:\mathcal{O}\to \mathbb{R}\cup\{-\infty\}$ be subharmonic.
    For $M>N$, 
    
    $$
    \left(\nu_N\right)_*dd^c(f_{-N,N}\circ\nu_N)=\frac{1}{(d_1d_2)^{M-N}}\left(\pi^{-M,M}_{-N,N}\right)_{\ast}\big(\left(\nu_M\right)_*dd^c(f_{-M,M}\circ\nu_M)\big)
    $$
    as measures. In particular, 
    
$$
\operatorname{mass}\big(\left(\nu_M\right)_*dd^c(f_{-M,M}\circ\nu_M)\big)=(d_1d_2)^{M-N}\operatorname{mass}\big(\left(\nu_N\right)_* dd^c(f_{-N,N}\circ\nu_N)\big).
$$
\end{lem}
\begin{proof}
To avoid notational clutter, we denote $\pi^{-M,M}_{-N,N}$ by $\pi$ throughout the proof of this lemma.
Let $\Pi:\widetilde{\mathcal{O}}_{-M,M}\to \widetilde{\mathcal{O}}_{-N,N}$ be the unique holomorphic map such that 
\begin{equation}\label{eq:liftingproj}
\nu_N\circ\Pi=\pi\circ \nu_M.
\end{equation}
    We have $f_{-N,N}=\frac{1}{\deg \pi}\pi_*(f_{-M,M})$, where  
\begin{equation}\label{eq:pushforward}
    \pi_*(g)(x)=\sum_{y\in \pi^{-1}(x)}g(y),
\end{equation}
counted with multiplicities. 
If we let $\widetilde{f}_N=f_{-N,N}\circ \nu_N$ and $\widetilde{f}_M=f_{-M,M}\circ \nu_{M}$ we find \begin{equation}\label{eq:pushf}
    \frac{1}{\deg \pi}\Pi_*( \widetilde f_M)=\widetilde f_N.
\end{equation}
Indeed, away from the finite set $\nu_N^{-1}(S)$, where $S$ is the set of singular points of $\mathcal{O}_{-N,N}$, we have equality between the two sides. We have that the left hand side of Relation~\eqref{eq:pushf} is subharmonic, by Lemma~\ref{le:pushissub} and the right hand side is also so by assumption. As a subharmonic function is uniquely determined by its values on the complement of a finite set, Relation~\eqref{eq:pushf} holds.

Then, for $\phi:\widetilde{\mathcal{O}}_{-N,N}\to \mathbb{R}$ with compact support, 
\begin{align*}
&    \langle dd^c(\widetilde f_{N}),\phi\rangle=
    \left\langle \frac{1}{\deg \pi}dd^c(\Pi_*(\widetilde f_{M})),\phi\right\rangle=
    \frac{1}{\deg \pi}\langle \widetilde f_{M},\Pi^{\ast}dd^c(\phi) \rangle\\
=\ &    \frac{1}{\deg \pi}\langle \widetilde f_{M},dd^c(\phi\circ \Pi) \rangle=
    \frac{1}{\deg \pi}\langle dd^c(\widetilde f_{M}),\phi\circ \Pi\rangle=
    \frac{1}{\deg \pi}\langle\Pi_*( dd^c(\widetilde{f}_{M})),\phi \rangle,
\end{align*} 
where we have used that the pullback via a holomorphic map and $dd^c$ commute. Pushing forward under $\nu_N$ gives
\begin{align}\label{eq:pushpullbla}
&\big(\nu_{N}\big)_{\ast}  dd^{c}\widetilde f_{N} 
= \frac{1}{\deg \pi}  \big(\nu_{N}\big)_{\ast} \left(\Pi_{\ast} dd^{c}\widetilde f_{M}\right)\\
=\ &\frac{1}{\deg \pi}  \big(\pi \circ \nu_{M}\big)_{\ast} dd^{c}\widetilde f_{M}= \frac{1}{\deg \pi} \pi_{\ast} \big(\left(\nu_{M}\right)_{\ast} dd^{c}\widetilde f_{M}\big).
\end{align}
As $\deg\pi=(d_1d_2)^{M-N}$, the statement follows.
\end{proof}

\begin{definition}\label{laplacian_def}
Let $f:\mathcal O\to \mathbb{R}\cup\{-\infty\}$ be a subharmonic function. We call a positive Radon measure $\mu_f$ on $\cO$ a Laplacian of $f$ if for each $\phi\in \mathcal{C}_c(\cO)$, the integral $\langle \mu_f,\phi\rangle=\int \phi d\mu_f$ equals the following limit (if it exists)
\begin{align}
    \notag   &\ \lim_{N\to +\infty}\frac{1}{(d_1d_2)^N}\langle P_{-N,N}^\#\big(\left(\nu_N)_* dd^c (f_{-N,N}\circ \nu_N\right)\big),\phi\rangle\\
       =&\ \lim_{N\to +\infty}\frac{1}{(d_1d_2)^N}\langle dd^c( f_{-N,N}\circ\nu_N),\phi_{-N,N}\circ\nu_N\rangle,
      \label{laplacian_limit_eqn}
       \end{align}
where $\nu_N:\widetilde{\mathcal{O}}_{-N,N}\to \mathcal{O}_{-N,N}$ is the normalization of $\mathcal{O}_{-N,N}$. If such a measure exists and is unique, then we call this measure \emph{the Laplacian} of $f$, and denote it by $dd^c f$.
\end{definition} 
In the definition above, $dd^c(f_{-N,N}\circ\nu_N)$ stands for the classical Laplacian of the subharmonic function $f_{-N,N}\circ\nu_N$ on the Riemann surface $\widetilde{\mathcal{O}}_{-N,N}$. Thus, $dd^c(f_{-N,N}\circ\nu_N)$ is a positive Radon measure on $\widetilde{\cO}_{-N,N}$.

\begin{remark}
    If  each $\mathcal{O}_{-N,N}$ is non-singular, then the above definition amounts to the equality 
    \begin{align*}
     \langle dd^c f,\phi\rangle&\coloneqq\ \lim_{N\to +\infty}\frac{1}{(d_1d_2)^N}\langle P_{-N,N}^\#\big( dd^c \left(f_{-N,N}\right)\big),\phi\rangle\\
       &=\ \lim_{N\to +\infty}\frac{1}{(d_1d_2)^N}\langle dd^c(f_{-N,N}),\phi_{-N,N}\rangle.
       \end{align*}
Even in the case when $\mathcal{O}_{-N,N}$ is singular, we shall at times use the notation 
$$
dd^c f_{-N,N}\coloneqq (\nu_N)_* dd^c (f_{-N,N}\circ \nu_N)
$$ to simplify notation.
\end{remark}

The remainder of this section is devoted to proving the existence and uniqueness of the Laplacian of a subharmonic function on the orbit space $\cO$. Our strategy is to first prove the existence of the limit~\eqref{laplacian_limit_eqn} for compactly supported continuous functions $\phi$ yielding a positive linear functional on $\mathcal{C}_c(\cO)$. Subsequently, we appeal to the Riesz representation theorem to realize this functional as the desired positive Radon measure.

\begin{lem}\label{laplacian_positive_functional_lem}
Let $f:\mathcal{O}\to \mathbb{R}\cup\{-\infty\}$ be subharmonic. Then, the limit~\eqref{laplacian_limit_eqn} exists for each $\phi\in\mathcal{C}_c(\cO)$, and defines a positive linear functional on $\mathcal{C}_c(\cO)$.
\end{lem}
\begin{proof}
    As before, for $N\geq 0$, we define $\widetilde{f}_N\coloneqq f_{-N,N}\circ \nu_N$ and let 
    \begin{equation}\label{eq:muNN}
    \mu_N=\frac{1}{(d_1d_2)^N}P_{-N,N}^\#\big((\nu_N)_*dd^c(\widetilde f_N)\big).
    \end{equation}
    Note that subharmonicity of $\widetilde{f}_N$, properness of $\nu_N$, and continuity of $P_{-N,N}$ guarantee that $\mu_N$ is a positive measure on $\cO$ that is finite on compact sets.
    For $\phi\in \mathcal{C}_c(\cO)$, let $\widehat{K}=p_0^{-1}(p_0(\supp(\phi)))$, which is compact by properness and continuity of $p_0$. Thus, there exists a $C_{\widehat{K}}\in[0,\infty)$ such that 
    $$
    \mu_N(\widehat{K})\leq C_{\widehat{K}}\quad \forall\, N\geq 0.
    $$ Indeed, as $\mu_N(\widehat{K})$ is finite for any fixed $N$, Lemma~\ref{le:changing N} gives a uniform bound on $\mu_N(\widehat{K})$. (In fact, the argument gives that $\mu_N(\widehat{K})$ is equal to some constant independent of $N$.) For each $N,$ $\supp(\widehat{\phi_{-N,N}})\subset \widehat K$ and $\supp(\phi) \subset \widehat K$. We thus have 
    $$
    \left|\langle \mu_N,\phi\rangle-\langle \mu_N,\widehat{\phi_{-N,N}}\rangle \right|\leq\mu_N(\widehat{K}) \|\phi-\widehat{\phi_{-N,N}}\|_{\infty},
    $$
    which tends to 0 as $N\to +\infty$ by Lemma~\ref{truncations_converge_lem}. Thus it suffices to show that 
    $$
    \lim_{N\to +\infty}\langle \mu_N,\widehat{\phi_{-N,N}}\rangle
    $$ 
    exists. To this end, take $M\geq N$ and look at 
    \begin{align*}
    &\left|\langle \mu_M,\widehat{\phi_{-M,M}}\rangle-\langle \mu_N,\widehat{\phi_{-N,N}}\rangle \right|\\
    = &\ \left|\langle \mu_M,\widehat{\phi_{-M,M}}-\widehat{\phi_{-N,N}}\rangle+\langle \mu_M,\widehat{\phi_{-N,N}}\rangle-\langle \mu_N,\widehat{\phi_{-N,N}}\rangle \right|\\
    \leq &\  \mu_M(\widehat{K})\|\widehat{\phi_{-M,M}}-\widehat{\phi_{-N,N}}\|_{L^\infty(\mathcal O)},
    \end{align*}
since $\langle \mu_M,\widehat{\phi_{-N,N}}\rangle-\langle \mu_N,\widehat{\phi_{-N,N}}\rangle =0$ for $M\geq N$, by Relation~\eqref{eq:pushpullbla}. Again, by Lemma~\ref{truncations_converge_lem}, there is some $N_0$ such that if $M\geq N\geq N_0$, then $\|\widehat{ \phi_{-M,M}}-\widehat{\phi_{-N,N}}\|_{L^\infty(\mathcal O)}<\varepsilon$. Therefore, $(\langle \mu_N,\widehat{\phi_{-N,N}}\rangle )_N$ is Cauchy, thus convergent.  
We have shown that $\displaystyle\lim_{N\to+\infty}\langle\mu_N,\phi\rangle$ exists for each $\phi\in \mathcal{C}_c(\cO)$. Further, as each $\mu_N$ is a positive measure,
$$
\phi\mapsto \displaystyle\lim_{N\to+\infty}\langle\mu_N,\phi\rangle
$$
is a positive linear functional on $\mathcal{C}_c(\cO)$.
\end{proof}

\begin{proof}[Proof of Theorem~\ref{ddc-gives-measure}]
By Lemma~\ref{laplacian_positive_functional_lem}, $\phi\mapsto\displaystyle\lim_{N\to+\infty}\langle\mu_N,\phi\rangle$ is a positive linear functional on $\mathcal{C}_c(\cO)$. Thus, the Riesz representation theorem provides us with a unique positive Radon measure, denoted by $dd^cf$, such that
$$
\langle dd^cf,\phi\rangle=\displaystyle\lim_{N\to+\infty}\langle\mu_N,\phi\rangle,
$$
for all $\phi\in\mathcal{C}_c(\cO)$.
\end{proof}

For future use, we record the following reformulation of Lemma~\ref{laplacian_positive_functional_lem} and Theorem~\ref{ddc-gives-measure}.

\begin{cor}\label{prop:vagueconvergence}
 For each $\phi\in\mathcal{C}_c(\cO)$, we have that
 $$
\int \phi\ d(dd^cf) \xrightarrow[N\to+\infty]{}\ \int \phi\ d\mu_N,
$$
where $\mu_N$ is defined in \eqref{eq:muNN}.
\end{cor}

\section{The Green function and MME for unbalanced, planar correspondences}\label{planar_family_sec}

We say that a correspondence defined by $\mathtt{P}(w)=\mathtt{Q}(z)$, for polynomial functions $\mathtt{P}$ and $\mathtt{Q}$, is \emph{variable-separated}. We shall now devote our attention to the class of correspondences defined by $R(z,w)=0$, where 
$$
R(z,w)=\prod_{j=1}^k(\mathtt{P}_j(w)-\mathtt{Q}_j(z)),
$$ 
such that
\begin{enumerate}[leftmargin=8mm]
\item $\mathtt{P}_j,\mathtt{Q}_j$ are polynomials with $\frac{\deg \mathtt{Q}_j}{\deg \mathtt{P}_j}=const.=\frac{d_1}{d_2}>1$, and 
\item $R(z,w)$ is square-free.
\end{enumerate}
We shall denote the above class of correspondences by $\mathscr{P}$.
A correspondence in class $\mathscr{P}$ acts on the complex plane $\C$; i.e., they are planar correspondences. Further, the bi-degree of such a correspondence is $\displaystyle\left(\sum_{j=1}^k \deg \mathtt{Q}_j, \sum_{j=1}^k \deg \mathtt{P}_j\right)=(d_1,d_2)$. The assumption $\deg \mathtt{Q}_j>\deg \mathtt{P}_j$, $j\in\{1,\cdots,k\}$, implies that these correspondences are unbalanced. 
As in the previous sections, $\mathcal{O}, \mathcal{O}_+$ will stand for the orbit spaces associated with this correspondence (cf. \S \ref{sec:intro}). 

We note that class $\mathscr{P}$ contains the actions of polynomials, and more generally, of polynomial semi-groups consisting of generating polynomials of the same degree (this corresponds to the case of $\deg \mathtt{P}_j=1$). While we are mainly interested in the case when $\deg \mathtt{P}_j>1$ (cf. \cite{Ing17,SiqSma17}), we shall see in this section that the dynamics of all correspondences in class $\mathscr{P}$ bear a strong resemblance to those of complex polynomials. Specifically, they admit a `basin of infinity': an open neighborhood of $\infty$ where the forward $F$-orbits converge to $\infty$. Further, the `escape rate' of such escaping orbits yield a subharmonic Green function for the correspondences. Further, the Laplacian of this Green function provides us with a dynamically natural measure (a measure of maximal entropy) whose support is contained in the boundary of the basin of infinity. To define these objects formally and to study their topological and analytic properties, it is important to work on the associated orbit spaces. This is where the preparation from \S \ref{laplacian_sec} will play a crucial role.

\subsection{Basin of infinity}\label{basin_of_infty_subsec}
Let $F$ be an algebraic correspondence in class $\mathscr{P}$. We define the \emph{basin of infinity} in $\mathcal{O}$ as the set 
 $$
 \mathcal{A}_{\infty}\coloneqq\left\lbrace\widehat{z}=(z_k)_{k\in\mathbb{Z}}\in\mathcal{O}:\lim\limits_{k\to+\infty}z_k=\infty\right\rbrace.
 $$
Since $d_1/d_2>1$, a neighborhood of $\infty$ in the dynamical plane of the correspondence $F$ acts as a trapping region. More precisely, there exist $R>1$ and $C>0$ such that if $|z|>R$, then for every $w\in F(z)$ we have
$$
|w|>C|z|^{\frac{d_1}{d_2}}>CR^{\frac{d_1}{d_2}-1}\vert z\vert>2\vert z\vert>R.
$$
Therefore, for $|z|>R$, every $\widehat{z}\in p_0^{-1}(z)\in\cO$ belongs to $\mathcal{A}_{\infty}$. Furthermore,
$$
\mathcal{A}_{\infty}=\bigcup\limits_{k\in\mathbb{Z}}p_k^{-1}(\mathbb{C}\setminus \overline{B(0,R)}).
$$
In particular, the basin of infinity $\mathcal{A}_{\infty}$ is an open subset of $\cO$.

The \emph{non-escaping set} of the correspondence $F$ is defined as
$$
\cK:=\cO\, \setminus\, \mathcal{A}_\infty.
$$
By the above discussion, 
$$
\displaystyle\cK\subset \bigcap_{k\in\Z} p_k^{-1}\left(\overline{B(0,R)}\right).
$$ 
It follows from the properness of projection maps that $\cK$ is a closed subset of a compact set, and hence is itself compact.

We remark that $\mathcal{A}_\infty$ and $\cK$ are completely invariant under the action of the shift map.

\subsection{Dynamical Green function and its Laplacian}\label{section:dynamicalgreens}

In classical polynomial dynamics, the \emph{Green function} is a fundamental object associated with the basin of infinity (cf. \cite[\S 9]{Mil06}). It not only captures the topological properties of the basin but also generates the measure of maximal entropy for the polynomial through its Laplacian. We now introduce an analogous Green function for correspondences in class $\mathscr{P}$ (cf. \cite{Ing17}).

Define 
$$
g_n(\widehat z)\coloneqq \left(\frac{d_2}{d_1}\right)^n\log^+|z_n|:\cO\longrightarrow\R,\quad n\geq 1.
$$
It follows directly from the construction that each $g_n$ is a cylinder function (depending only on the $n$-th coordinate).

\subsubsection{Existence of dynamical Green function} 

\begin{lem}\label{le:Gsubharmonic}
    The sequence $(g_n)_{n\geq 0}$ is uniformly Cauchy, and hence converges uniformly to a function $G(\widehat z)=\displaystyle\lim_{n\to +\infty} g_n$. Furthermore, $g_n$ and $G$ are subharmonic on $\cO$ in the sense of Definition~\ref{orbit_space_subharmonic_def}.
\end{lem}

\begin{proof}
The proof is similar to that of \cite[Lemma 3.3]{Ing17}. However, since our setup is more general than the one studied in \cite{Ing17}, we furnish a detailed proof.
\smallskip

\noindent\textbf{Convergence.} For each degree $d$ polynomial $f:\C\to\C$ with leading coefficient $a$, for $\vert z\vert$ large enough, we have 
$$
\frac{|a|}{2}|z|^d\leq |f(z)|\leq 2|a||z|^d.
$$ Thus, $\log|f(z)|=d\log |z| + O(1)$. Moreover, by continuity of $\log^+|f(z)|-d\log^+|z|$, we obtain some constant $C_f$ such that 
$$
|\log^+|f(z)|-d\log^+|z||\leq C_f
$$ for all $z\in \C$. We denote such constants for the polynomials $\mathtt{P}_j$ and $\mathtt{Q}_j$, of degree $d_{\mathtt{P}_j}$ and $d_{\mathtt{Q}_j}$, by $C_{\mathtt{P}_j}$ and $C_{\mathtt{Q}_j}$. Set 
$$
C=\max_{j}\frac{C_{\mathtt{P}_j}+C_{\mathtt{Q}_j}}{d_{\mathtt{Q}_j}}.
$$ 
Now let $w\in F(z)$; i.e., there exists $j$ such that $\mathtt{P}_j(w)=\mathtt{Q}_j(z)$. Then,  $\log^+|\mathtt{P}_j(w)|=\log^+|\mathtt{Q}_j(z)|$, and hence
\begin{align*}
&|d_{\mathtt{P}_j}\log^+|w|-d_{\mathtt{Q}_j}\log^+|z||\\
&\ \leq |d_{\mathtt{P}_j}\log^+|w|-\log^+|\mathtt{P}_j(w)||+|d_{\mathtt{Q}_j}\log^+|z|-\log^+|\mathtt{Q}_j(z)||\\ 
&\ \leq C_{\mathtt{P}_j}+C_{\mathtt{Q}_j},
\end{align*}
where we recall that $\frac{d_{\mathtt{Q}_j}}{d_{\mathtt{P}_j}}=\frac{d_1}{d_2}>1$ for each $j$.
Thus, 
$$
\Big|\frac{d_2}{d_1}\log^+|w|-\log^+|z|\Big|\leq C.
$$
It follows that for any $\widehat z\in \mathcal{O}$, we have $$|g_{n+1}(\widehat z)-g_n(\widehat z)|\leq C \left(\frac{d_2}{d_1}\right)^n.$$
A standard telescoping argument now yields that
$$
|g_{n+m}(\widehat z)-g_n(\widehat z)|\leq C\sum_{j=n}^{n+m-1}\left(\frac{d_2}{d_1}\right)^j\leq C\frac{\left(\frac{d_2}{d_1}\right)^n}{1-\left(\frac{d_2}{d_1}\right)},\quad m\geq 1.
$$ 
This gives that $(g_n)_{n\geq 0}$ is uniformly Cauchy and hence converges uniformly to a function $G$. Since the $g_n$ are continuous, so is $G$. 
\smallskip

\noindent\textbf{Subharmonicity.}
Now let $\nu_N :\widetilde{\mathcal{O}}_{-N,N}\to \mathcal{O}_{-N,N}$ be the normalization of $\mathcal{O}_{-N,N}$. The functions $(g_{n})_{-N,N}$ exist and are continuous by Lemma~\ref{le:contNM}.
To establish subharmonicity of $g_n$, we need to show that $(g_{n})_{-N,N}\circ\nu_N$ is subharmonic for all $N$. We do this by considering two cases. When $N\geq n$, we have
$$
(g_{n})_{-N,N}=\left(\frac{d_2}{d_1}\right)^n\log^+|z_n|.
$$ 
Consequently,
$$
(g_{n})_{-N,N}\circ \nu_N=\left(\frac{d_2}{d_1}\right)^n\log^+|\pi^{-N,N}_n\circ\nu_N|=\left(\frac{d_2}{d_1}\right)^n\log^+|\Pi^{-N,N}_n|,
$$
where  $\pi^{-N,N}_{n}$ is the projection from $\mathcal{O}_{-N,N}$ to the $n$-th coordinate and $\Pi^{-N,N}_n:\widetilde{\mathcal{O}}_{-N,N}\to \C$ is the lift of $\pi^{-N,N}_n$ via the normalization (cf. Relation~\eqref{eq:liftingproj}). Thus $(g_{n})_{-N,N}\circ \nu_N$ is subharmonic for $N\geq n$. Now, for $N<n$, we choose $N_0$ with $N_0\geq n$, and denote by $\Pi_{-N,N}^{-N_0,N_0}:\widetilde{\mathcal{O}}_{-N_0,N_0}\to\widetilde{\mathcal{O}}_{-N,N}$ the lift (via normalizations) of the projection map $\pi_{-N,N}^{-N_0,N_0}: \mathcal{O}_{-N_0,N_0}\to\mathcal{O}_{-N,N}$ (cf. Relation~\eqref{eq:liftingproj}. Then,
$$
(g_{n})_{-N,N}\circ \nu_{N}=\frac{1}{\deg \Pi_{-N,N}^{-N_0,N_0}}\left(\Pi_{-N,N}^{-N_0,N_0}\right)_*((g_n)_{-N_0,N_0}\circ \nu_{N_0})
$$ 
is subharmonic by the first case and Lemma~\ref{le:pushissub}.

The uniform convergence above also implies that for any fixed $N$, $ (g_{n})_{-N,N} \to  G_{-N,N}$ uniformly. Indeed,
$$\|(g_{n})_{-N,N} - G_{-N,N}\|_\infty\leq \|(g_{n}) -  G\|_\infty.$$ Since $h_n\coloneqq (g_n)_{-N,N}\circ\nu_N\to h\coloneqq G_{-N,N}\circ \nu_N$, uniformly on the finite union of Riemann surfaces $\widetilde{O}_{-N,N}$, and each $h_n$ is subharmonic, it follows that $h$ is subharmonic. It follows that $G$ is subharmonic.
\end{proof}

We call 
$$
G(\widehat z)=\lim\limits_{n\to+\infty}\left(\frac{d_2}{d_1}\right)^n\log^+|z_n|
$$
the \emph{Green function} for $F$.
As $G, g_n$ are subharmonic, their Laplacians are given by measures on $\cO$ (cf. Definition~\ref{laplacian_def} and Theorem~\ref{ddc-gives-measure}). Note that by construction, we have the functional equation
$$
G\circ\sigma=\frac{d_1}{d_2}G.
$$

\begin{lem}
    The basin of infinity $\mathcal{A}_\infty$ is connected.
\end{lem}
\begin{proof}
    We first note that there exists only one component that is not pre-compact (the one containing $\infty$ in its interior, if we compactify our orbit space to contain the constant sequence $(\dots,\infty,\infty,\dots)$). So suppose there exists a pre-compact component $U\subset \mathcal{O}$. Then by Lemma~\ref{lem:maximumprinciple}, $G$ attains its maximum on the boundary of $U$. But the boundary of $U$ is contained in the non-escaping set $\mathcal{K}$, so the maximum of $G$ on $U$ is 0, a contradiction.
\end{proof}

Before continuing with our study of the measure $dd^cG$, let us recall some basic facts from measure theory. The collection of probability measures on a non-compact, locally compact, metric space (such as $\cO,\cO_+,\C$) is not sequentially compact in the weak$^\ast$ topology. To handle this issue, we shall appeal to tightness of measures. A sequence of probability measures $(\tau_n)_{n\geq 1}$ (on $\C$, or $\cO$, or $\cO_+$) is \emph{uniformly tight} if for any $\varepsilon>0$, there exists a compact subset $K_\varepsilon$ such that $\tau_n(K_\varepsilon)>1-\varepsilon$ for all $n$. This notion will be useful in what follows as Prokhorov's theorem tells us that every uniformly tight sequence of probability measures (on $\C$, or $\cO$, or $\cO_+$) has a weakly convergent subsequence, whose limit is also a probability measure.

The next result asserts weak convergence of the measures $dd^cg_n$ to the measure $dd^cG$ which in turn allows us to give an alternative description of the measure $dd^cG$.

\begin{lem}\label{le:measurelimitexists}
 $dd^cG$ and $dd^cg_n$, $n\geq 1$, are probability measures, and 
  $$
  \displaystyle dd^c G=\lim_{n\to +\infty} dd^c g_n
  $$ 
  weakly as measures.
\end{lem}
\begin{proof}
For $N\geq n$, we denote by $\pi^{-N,N}_{n}$ the projection from $\mathcal{O}_{-N,N}$ to the $n$-th coordinate, and for all $N\geq 1$, we have the normalization $\nu_N:\widetilde{\mathcal{O}}_{-N,N}\to \mathcal{O}_{-N,N}$.
We recall the averaging pullback operator $P_{\bullet,\bullet}^{\#}$ from \S \ref{orbit_space_laplacian_subsec}, and introduce the measures
$$
\mu_{n,N}=\frac{1}{(d_1d_2)^N}P_{-N,N}^\#((\nu_N)_*dd^c((g_{n})_{-N,N}\circ \nu_N)),\quad N\geq 1,
$$
and 
$$
\mu_N=\frac{1}{(d_1d_2)^N}P_{-N,N}^\#((\nu_N)_*dd^c(G_{-N,N}\circ \nu_N)),\quad N\geq 1.
$$
The measures $\mu_{n,N}$ (respectively, $\mu_N$) are those appearing in the definition of $dd^c g_n$ (respectively, $dd^cG$) (see Definition~\ref{laplacian_def}).
\smallskip

\noindent\textbf{Claim:} $\mu_{n,N}$ is a probability measure for $n,N\geq 1$.
\begin{proof}[Proof of claim]
Recall that $g_n$ is a cylinder function which depends only on the $n$-th coordinate. It follows that for $N\geq n$, we have $(g_n)_{-N,N}=\left(\frac{d_2}{d_1}\right)^n\log^+|z_n|.$ Thus, denoting by $\mu_{\mathbb{S}^1}$ the normalized Lebesgue measure on the unit circle in $\mathbb{C}$, for $N\geq n,$ 
\begin{align*}
&\ dd^c((g_n)_{-N,N}\circ \nu_N)=\left(\frac{d_2}{d_1}\right)^ndd^c\log^+|\pi^{-N,N}_{n}\circ \nu_N|\\
=&\ \left(\frac{d_2}{d_1}\right)^n(\pi^{-N,N}_{n}\circ \nu_N)^{\ast}dd^c\log^+|z|
=\left(\frac{d_2}{d_1}\right)^n(\pi^{-N,N}_{n}\circ \nu_N)^{\ast}(\mu_{\mathbb{S}^1}).
\end{align*}
(Here, we have used the fact that $dd^c$ commutes with the pullback via a holomorphic map.)
Now, by definition of the pullback via normalization, 
   $\left(\pi^{-N,N}_n\right)^{\ast}=(\nu_N)_*(\pi^{-N,N}_n\circ \nu_N)^{\ast}$, and hence
    \begin{equation}\label{eq:ddcgn}
    (\nu_N)_*dd^c((g_n)_{-N,N}\circ\nu_{N})=\left(\frac{d_2}{d_1}\right)^n\left(\pi^{-N,N}_n\right)^{\ast}(\mu_{\mathbb{S}^1}).
\end{equation}
Note that $\pi^{-N,N}_n$ has degree $d_1^{N+n}d_2^{N-n}$, so the total mass of $(\nu_N)_*dd^c((g_n)_{-N,N}\circ\nu_{N})$ is equal to 
$$
\left(\frac{d_2}{d_1}\right)^nd_1^{N+n}d_2^{N-n}=(d_1d_2)^N.
$$ It now follows from the definition of $\mu_{n,N}$ that is has mass $1$ for any $n\geq 1$ and $N\geq n$.
By Lemma~\ref{le:changing N}, this remains true for all $n,N\geq 1$.
\end{proof}

We shall now establish that the measures $dd^cg_n$ converge to $dd^cG$ when tested against compactly supported continuous functions. 
Subsequently, we shall promote the convergence to weak convergence of measures.
\smallskip

\textbf{Claim:} For each $\phi \in \mathcal{C}_c(\cO)$, 
$$
\lim_{n\to+\infty} \langle dd^c g_n,\phi\rangle= \langle dd^cG,\phi\rangle.
$$
\begin{proof}[Proof of claim]
We fix a function $\phi \in \mathcal{C}_c(\cO)$ with compact support $\widehat{K}$, and $\varepsilon>0$. Local finiteness of the Laplacian of a subharmonic function on a Riemann surface, combined with Lemma~\ref{le:changing N}, implies that for any compact $K$, there exists a constant $C_{\widehat{K}}\in[0,\infty)$ such that $\mu_N(K)\leq C_{\widehat{K}}$ for all $N\geq 0$ (cf. the proof of Lemma~\ref{laplacian_positive_functional_lem} for this). We need to show that for sufficiently large $n$,
$$
\left|\langle dd^cg_n,\phi\rangle-\langle dd^cG,\phi\rangle\right|=\left|\lim_{M\to +\infty}\langle \mu_{n,M},\phi\rangle-\lim_{M\to +\infty}\langle \mu_{M},\phi\rangle\right|<\varepsilon.
$$
For any $n, N\geq 1$, we have
\begin{align*}
&\left|\lim_{M\to +\infty}\langle \mu_{n,M},\phi\rangle-\lim_{M\to +\infty}\langle \mu_{M},\phi\rangle\right|\\ 
\leq &\ \left|\lim_{M\to+\infty}\langle \mu_{n,M},\phi\rangle
-\langle \mu_{n,N},\widehat\phi_{-N,N}\rangle\right|+\left|\langle \mu_{n,N},\widehat\phi_{-N,N}\rangle-\langle \mu_{N},\widehat\phi_{-N,N}\rangle\right|\\
&\ +\left|\langle \mu_{N},\widehat\phi_{-N,N}\rangle-\lim_{M\to+\infty}\langle \mu_{M},\phi\rangle\right|.
\end{align*}
For the first term, note that the sequence $\widehat\phi_{-M,M}$ converges uniformly to $\phi$ by Lemma~\ref{truncations_converge_lem}. By Relation~\eqref{eq:pushpullbla}, we have for $M\geq N$, 
$$
\langle\mu_{n,M},\widehat\phi_{-N,N}\rangle=\langle\mu_{n,N},\widehat\phi_{-N,N}\rangle.
$$ 
Thus,  
\begin{eqnarray*}
\left|\lim_{M\to+\infty}\langle \mu_{n,M},\phi\rangle
-\langle \mu_{n,N},\widehat\phi_{-N,N}\rangle\right|&=&\left|\lim_{M\to+\infty}(\langle \mu_{n,M},\phi\rangle
-\langle \mu_{n,M},\widehat\phi_{-N,N}\rangle)\right|\\
&\leq& \|\phi-\widehat\phi_{-N,N}\|_\infty<\varepsilon/3
\end{eqnarray*} 
for sufficiently large $N$. Here we have used that $\mu_{n,M}(\mathcal{O})=1$ for each $n$ and $M$.
For the third term, we have 
$$
\left|\langle \mu_{N},\widehat\phi_{-N,N}\rangle-\lim_{M\to+\infty}\langle \mu_{M},\phi\rangle\right|\leq \varepsilon/3
$$
for sufficiently large $N$, by Lemma~\ref{laplacian_positive_functional_lem} and its proof. Now assume $N$ is large enough for the two inequalities we have derived above to hold. 

Since $h_n\coloneqq (g_n)_{-N,N}\circ\nu_N\to h\coloneqq G_{-N,N}\circ \nu_N$ uniformly on the Riemann surface $\widetilde{O}_{-N,N}$, the sequence of measures 
$\left(dd^c h_n\right)_{n\geq 0}$ converges to the measure $dd^c h$ when tested against compactly supported continuous functions.
Thus, for the second term
\begin{equation*}
\left|\langle \mu_{n,N},\widehat\phi_{-N,N}\rangle-\langle \mu_{N},\widehat\phi_{-N,N}\rangle\right|=\frac{1}{(d_1d_2)^N}\left|\langle dd^c(h_n-h),\phi_{-N,N}\circ \nu_N\rangle\right|<\varepsilon/3
\end{equation*}
for sufficiently large $n$, since $\phi_{-N,N}\circ \nu_N$ is continuous with compact support. Putting all three inequalities together, we conclude that 
$$
\left|\langle dd^cg_n,\phi\rangle-\langle dd^cG,\phi\rangle\right|<\varepsilon,
$$ for sufficiently large $n$, as required.
\end{proof}

We now proceed to prove weak convergence of the measures $dd^cg_n$ to $dd^cG$. We set 
$$
\lambda_n=dd^c g_n,\qquad \mathrm{and}\qquad \mu_\mathcal{O}=dd^c G.
$$ 
For each $n$, the former is a probability measure. Indeed, $\lambda_n$ coincides with the probability measure $p_{n}^\#(\mu_{\mathbb{S}^1})$, where $p_n:\cO\to \C$ is the projection to the $n$-th coordinate (this description of $dd^cg_n$ will be useful later). To see this, note that from Relation~\eqref{eq:ddcgn}, we have that for $N\geq n$, 
$$
P_{-N,N}^\#( (\nu_N)_*dd^c((g_n)_{-N,N}\circ \nu_N))=(d_1d_2)^N p_{n}^\#(\mu_{\mathbb{S}^1}).
$$
(Note that up to multiplication by the mass of the measure, pulling $\mu_{\mathbb{S}^1}$ back from $\C$ to $\cO_{-N,N}$ via $\pi^{-N,N}_{n}$, followed by performing the averaging pullback of $\left(\pi^{-N,N}_n\right)^{\ast}(\mu_{\mathbb{S}^1})$ from $\cO_{-N,N}$ to $\cO$ via $P_{-N,N}$, is equivalent to directly carrying out the averaging pullback of $\mu_{\mathbb{S}^1}$ from $\C$ to $\cO$ via the projection $p_n$.) Hence, 
$$
dd^cg_n=\lim_{N\to +\infty}P_{-N,N}^\#\frac{1}{(d_1d_2)^N}( (\nu_N)_*dd^c((g_n)_{-N,N}\circ \nu_N))=p_{n}^\#(\mu_{\mathbb{S}^1}).
$$

Recall that the measures $\lambda_n$ converge to $\mu_{\cO}$ when tested against compactly supported continuous functions. To upgrade this to weak convergence (i.e., $\int \phi d\lambda_n \to \int \phi d\mu_\mathcal{O}$ for all bounded, continuous complex-valued functions on $\cO$), it suffices to argue that $(\lambda_n)_{n\geq 0}$ is a uniformly tight sequence of measures (cf. \cite{Bil99}). We now proceed to justify this assertion. Since $\lambda_n=p_n^{\#}(\mu_{\mathbb{S}^1})$, we have that $\supp(\lambda_n)\subset p_n^{-1}(\mathbb{S}^1)$. Let $R>0$ be as in \S \ref{basin_of_infty_subsec}; i.e., 
$$
\vert z\vert>R\quad \mathrm{and}\quad w\in F(z)\quad \implies\quad \vert w\vert>2\vert z\vert.
$$ 
Then, $p_n^{-1}(\mathbb{S}^1)\subset p_0^{-1}\left(\overline{B(0,R)}\right)$ for each $n$; i.e., the support of the measures $\lambda_n$ is contained in a fixed compact set. Therefore, $(\lambda_n)_{n\geq 0}$ is uniformly tight.

Finally, as $\lambda_n$ is a probability measure for each $n$, so is their weak limit $\mu_{\cO}$.
\end{proof}

\subsubsection{Relationship between the Laplacian of the Green function and the Dinh measure}\label{green_laplacian_dinh_meas_subsubsec}

Recall from the proof of Lemma~\ref{le:measurelimitexists} that 
\begin{equation}
\lambda_n=dd^cg_n=p_{n}^\#(\mu_{\mathbb{S}^1}).
\label{ddc_gn_formula}
\end{equation}

\begin{lem}\label{dinh_meas_existence_lem}
The sequence of probability measures $\mu_n=\frac{1}{d_1^n}(F^{n})^{\ast}(\mu_{\mathbb{S}^1})$ on $\C$ converges weakly to a measure $\mu$ with $F^{\ast}(\mu)=d_1\mu$.
\end{lem}
\begin{proof}
 Let $\phi\in \mathcal{C}_c(\C)$. We define $f:\mathcal{O}\to \C$ as
    $$
    f\coloneqq \phi\circ p_0;\quad \mathrm{i.e.,}\quad f(\widehat z)=\phi(z_0).
    $$ 
  Then $f\in \mathcal{C}_c(\mathcal{O})$, and hence
    $$
    \lim_{n\to +\infty} \langle \lambda_n,f\rangle 
    $$ 
    exists by Lemma~\ref{le:measurelimitexists}. Using the definition of the pullback $F^*$, we see that 
    $$
    \lim_{n\to +\infty} \langle \lambda_n,f\rangle =\lim_{n\to +\infty}\int_{\C} \phi(z) d \mu_n,
    $$
    where $\mu_n=\frac{1}{d_1^n}(F^{n})^{\ast}(\mu_{\mathbb{S}^1})$. Thus, $\displaystyle\lim_{n\to+\infty}\int\phi d\mu_n$ exists for each $\phi\in \mathcal{C}_c(\C)$.
    We claim that $(\mu_n)_{n\geq 0}$ is uniformly tight. Indeed, $\mu_n$ is supported on the set $F^{-n}(\mathbb{S}^1)$, and by \S \ref{basin_of_infty_subsec}, each $F^{-n}(\mathbb{S}^1)$ lies inside the compact set $\overline{B(0,R)}$. Thanks to uniform tightness, there exists a probability measure $\mu$ on $\C$ and a weakly convergent subsequence $\mu_{n_k}\to \mu$. By the above discussion, this means that
    $$
    \displaystyle\int\phi d\mu_n\longrightarrow \int\phi d\mu
    $$
    for each $\phi\in \mathcal{C}_c(\C)$. We conclude that $\mu$ is the unique weak subsequential limit of $(\mu_n)_{n\geq 1}$. Therefore, the uniformly tight sequence $(\mu_n)_{n\geq 1}$ converges to $\mu$ weakly.
Since the pullback $F^{\ast}$ is continuous with respect to weak convergence of measures, it follows from the definition of $\mu_n$ that its limit $\mu$ satisfies $F^*\mu=d_1\mu$.
\end{proof}

     The measure $\mu$ constructed in Lemma~\ref{dinh_meas_existence_lem} is called the \emph{Dinh measure}, and has the property that for all $z\in \C\setminus \mathcal E$,
    $$
    \lim_{n\to +\infty}\frac{1}{d_1^n}(F^n)^{\ast}(\delta_z)\to \mu,
    $$
    where $$\mathcal{E}=\bigcup_{n=0}^\infty F^n(E),$$ and $E\subset \C$ is the maximal finite set such that $F^{-1}(E)\subset E$ \cite[Corollary 3.10]{Din05}. In \S \ref{equidistibute_sec}, we shall give an alternative proof of this statement in our setting, and show that for the case $\mathtt{P}(w)=w^2, \mathtt{Q}(z)=z^3+c$, $c\neq 0$, we have $\mathcal E=\emptyset$.

We are now ready to give an alternative characterization of the measure $dd^c G=\mu_{\mathcal O}= \displaystyle\lim_{n\to +\infty}\lambda_n$. Specifically, we shall construct a shift-invariant measure $\widehat{\mu}_\cO$ on the orbit space $\cO$ which pushes forward to the Dinh measure $\mu$ under each $n$-th coordinate projection map $p_n$. Subsequently, we shall show that $\widehat{\mu}_\cO$ and $\mu_\cO$ are the same measure. While the following analysis is similar in nature to the construction in \cite[\S 4]{Din05}, we  nonetheless carry out the details for completeness. For $w\in \mathbb{C}$, define the probability measure \begin{equation}\label{eq:backwardKernel}
    \mu_{w}\coloneqq \frac{1}{d_1}F^{\ast}(\delta_w).
\end{equation}
Then, 
$$
(w,A)\to \mu_w(A), \quad w\in \C, A\in \mathcal B(\C)
$$ 
is a Markov kernel.

Let $M\geq N$.
For any product of open sets $A\coloneqq A_0\times A_{1}\cdots A_{M-N-1}\times A_{M-N}$, $A_j\subset \C$, define 

\begin{align}
\notag & \widehat{\mu}_{\mathcal O}(\operatorname{Proj}_{N,M}^{-1}(A))\coloneqq\\
&\ \int_{A_{M-N}}\int_{A_{M-N-1}}\cdots\int_{A_0}
 d\mu_{x_{1}}(x_0)d\mu_{x_{2}}(x_{1})\cdots 
 d\mu_{x_{M-N}}(x_{M-N-1}) 
d\mu(x_{M-N}),
\label{eq:defmu0}
\end{align}
where $\operatorname{Proj}_{N,M}$ denotes the projection from $\C^{\Z}$ to the coordinates $(x_N,\cdots x_M)$.
Here, we use the notation $x_j\in A_j$. Note that the measure in the outermost integral is $\mu=\displaystyle\lim_{n}\mu_n$. The sets $\operatorname{Proj}_{N,M}^{-1}(A)$ with $A$ of the above form generate the Borel sigma algebra on $\C^{\Z}$ and since $F^{\ast}(\mu)=d_1\mu$, we have \begin{equation}\label{eq:invariance}
    \int_{\C}\mu_{w}(B)d\mu(w)=\mu(B).
\end{equation}
Thus, these finite-dimensional distributions are consistent under forgetting the left- and rightmost coordinates. Then, this prescription defines a unique Borel probability measure $\widehat{\mu}_{\mathcal O}$ on $\C^{\Z}$ by the Kolmogorov extension theorem.

Since $\mu_w$ is supported on $F^{-1}(w)$, the measure  $\widehat{\mu}_{\mathcal O}$ is supported on $\mathcal{O}$. Abusing notation slightly, we also use $\widehat{\mu}_{\mathcal O}$ to denote its restriction on $\mathcal{O}$. Hence, Relation~\eqref{eq:defmu0} also remains valid when we replace $\operatorname{Proj}_{N,M}$ with $P_{N,M}$ (recall that the projection $\operatorname{Proj}_{N,M}$ is defined on $\C^\Z$, while $P_{N,M}$ is denoted on the orbit space $\cO$).
Moreover, by Relation~\eqref{eq:invariance}, if $A=p_m^{-1}(B)$, then 
$$
\widehat{\mu}_{\mathcal O}(A)=\int_Bd\mu=\mu(B),
$$
so
$(p_m)_*(\widehat{\mu}_{\mathcal O})=\mu$ for each $m$. Moreover, if $A=A_0\times A_{1}\cdots A_{M-N-1}\times A_{M-N}$, then $\sigma^{-1}(P_{N,M}^{-1}(A))=P_{N+1,M+1}^{-1}(A)$ so $\widehat{\mu}_\mathcal{O}$ is $\sigma$-invariant on cylinder sets, hence invariant under $\sigma$.

Recall the notation $\mu_{\cO}=dd^cG$.
\begin{prop}\label{prop:ddcequalsdinh} We have
$\widehat{\mu}_\mathcal{O}=\mu_\mathcal O$.
\end{prop}
\begin{proof}
From Relation~\eqref{ddc_gn_formula}, we have 
$$
\lambda_n=dd^cg_n=p_{n}^\#(\mu_{\mathbb{S}^1}).
$$ 
We want to show that 
$\lambda_n\to \widehat{\mu}_{\mathcal O}$ weakly.

Let $\phi\in\mathcal{C}_c(\cO)$ and $\varepsilon>0$ be given. By Lemma~\ref{truncations_converge_lem}, for $N$ large enough, we have
$$
|\phi(z)-\widehat{\phi_{-N,N}}(z)|<\varepsilon/3\quad \forall\ z\in \cO.
$$
In particular, since $\widehat\mu_{\mathcal O}$ and $\lambda_n$ are probability measures,

    \begin{equation}\label{eq:inequalityIntegralapprox}
        \left|\int_{\mathcal O}\phi\,d\widehat\mu_{\mathcal O}-\int\phi \,d\lambda_n\right|\leq \frac{2\varepsilon}{3}+\left|\int_{\mathcal{O}}\widehat{\phi_{-N,N}}\,d\widehat\mu_{\mathcal O}-\int_{\mathcal{O}}\widehat{\phi_{-N,N}}\,d\lambda_n\right|.
    \end{equation}
    
    For the rest of the proof, we fix $N$ as above. Recall the notation
    $$
    \mu_n=\frac{1}{d_1^n}\left(F^n\right)^{\ast}\left(\mu_{\mathbb{S}^1}\right)
    $$
    from Lemma~\ref{dinh_meas_existence_lem} 
Observe now that, for $n\geq N$ and any product of open sets $A\coloneqq A_{-N}\times A_{-N+1}\cdots A_{N-1}\times A_N$, $A_j\subset \C$, 
\begin{align}\label{eq:formulaforlambdan}
\notag & \lambda_n(P_{-N,N}^{-1}(A))\coloneqq\\
&\ \int_{A_N}\int_{A_{N-1}}\cdots\int_{A_{-N}}
 d\mu_{x_{{-N}+1}}(x_{-N})d\mu_{x_{-N+2}}(x_{-N+1})\cdots 
 d\mu_{x_{N}}(x_{N-1}) 
d\mu_{n-N}(x_N).
\end{align}
This follows from the definition of $P_n^{\#}$ and $F^*$.
In particular, for $n\geq N$, 

\begin{align*}
& \int_{\mathcal{O}}\widehat\phi_{-N,N}\,d\lambda_n=\int_{\mathcal{O}}\phi_{-N,N}\circ P_{-N,N}\,d\lambda_n\\
=&\ \int_{\C}\cdots\int_{\C}\phi_{-N,N}(x_{-N},\dots x_N)
 d\mu_{x_{-N+1}}(x_{-N})d\mu_{x_{-N+2}}(x_{-N+1})\cdots 
 d\mu_{x_{N}}(x_{N-1}) 
d\mu_{n-N}(x_N)\\
=&\ \int_{\C}\Phi(x_N)\,d\mu_{n-N}(x_N)
\end{align*}
where
\begin{eqnarray*}\Phi(x_N)
&\coloneqq& \int_{\C}\cdots\int_{\C}
\phi_{-N,N}(x_{-N},x_{-N+1},\dots, x_N)
d\mu_{x_{-N+1}}(x_{-N})\cdots d\mu_{x_{N}}(x_{N-1})\\
&=&\ \frac{1}{d_1^{2N}}\sum_{(x_{-N},\dots, x_{N})\, \in\, \mathcal{O}_{-N,N}}\phi_{-N,N}(x_{-N},\dots, x_N)\\&=&\frac{1}{d_1^{2N}}\left(\pi^{-N,N}_N\right)_*\phi_{-N,N},
\end{eqnarray*}
is continuous and compactly supported.
Here, $\pi^{-N,N}_N$ is the projection from $\mathcal{O}_{-N,N}$ to the $N$-th coordinate.

In the same way, we can write 
$$
\int_{\mathcal O}\widehat\phi_{-N,N} \,d\widehat{\mu}_{\mathcal{O}}=\int_{\C}\Phi(x_N)d\mu(x_N).
$$
Since $\mu_{n-N}\to \mu$ weakly as $n\to+\infty$, the equalities above implies that for sufficiently large $n$, 
$$
\left|\int_{\mathcal{O}}\widehat{\phi_{-N,N}}\,d\widehat{\mu}_{\mathcal O}-\int_{\mathcal{O}}\widehat{\phi_{-N,N}}\,d\lambda_n\right|<\varepsilon/3.
$$
Together with Inequality~\eqref{eq:inequalityIntegralapprox}, this implies that $\int\phi d\lambda_n\to \int\phi\widehat{\mu}_\mathcal{O}$ for all $\phi\in\mathcal{C}_c(\cO)$. Uniform tightness of $(\lambda_n)_{n\geq 0}$ now gives that $\lambda_n\to\widehat{\mu}_\cO$ weakly.
\end{proof}

From here on we shall use the notation $\mu_\mathcal{O}$ for the measure $dd^cG$. We also remark that $\mu_{\cO}$ is $\sigma$-invariant and $(p_m)_*(\mu_{\mathcal O})=\mu$ (see the discussion before Proposition~\ref{prop:ddcequalsdinh}). It now follows from Lemma~\ref{le:changing N} that 
$$
dd^c G_{0}=\mu,
$$ 
where $G_0$ is the projection of $G:\cO\to\R$ to the $0$-th coordinate (see \S \ref{proj_via_average_subsubsec}). In other words, the projection $G_0$ of the Green function $G:\cO\to\R$ is the potential of the Dinh measure $\mu$, up to an addition of a harmonic function (however, as we shall see in \S \ref{green_dinh_potential_subsec}, both $G_0$ and the potential of $\mu$ grow like $\log\vert z\vert$ near $\infty$, forcing them to agree everywhere). This is in consonance with the corresponding situation in polynomial dynamics.

\subsection{Laplacian of the Green function is a maximal entropy measure}\label{mme_subsec}
We continue to work with correspondences in class $\mathscr{P}.$
In this subsection, we shall find the topological and measure-theoretic entropy of $(\sigma,\mu_{\mathcal{O}})$, thereby showing that the Laplacian of the Green function $G$ is a measure of maximal entropy for the shift map on the orbit space.

\subsubsection{Integrability of subharmonic cylinder functions}\label{L1_subsubsec}
We begin this section with a technical lemma asserting integrability of subharmonic cylinder functions with respect to the measure $\mu_\cO$. This will play an important role in what follows.

\begin{lem}\label{lem:subharmint}
    Each subharmonic cylinder function $\phi:\mathcal{O}\to \R\cup\{-\infty\}$ belongs to $L^1(\mu_{\mathcal{O}})$.
\end{lem}
\begin{proof}
    By definition of $\mu_{\mathcal{O}}=dd^c G$ and  Proposition~\ref{prop:vagueconvergence}, for each continuous compactly supported function
    $\psi:\mathcal{O}_{-N,N}\to \C$ we have (assuming $M\geq N$)
    \begin{align*}
        \int \psi \circ P_{-N,N} d \mu_\mathcal{O}&=\lim_{M\to +\infty}\frac{1}{(d_1d_2)^M}\int \psi \circ P_{-N,N} d(P_{-M,M}^{\#}((\nu_M)_*dd^c (G_{-M,M}\circ \nu_M)))\\
&=\lim_{M\to +\infty}\frac{1}{(d_1d_2)^M}\int \psi \circ \pi^{-M,M}_{-N,N}d((\nu_M)_*dd^c (G_{-M,M}\circ \nu_M))).
    \end{align*} By Lemma~\ref{le:changing N}, we have
    $$\frac{1}{(d_1d_2)^{M-N}}\int \psi \circ \pi^{-M,M}_{-N,N}d((\nu_M)_*dd^c (G_{-M,M}\circ \nu_M)))=\int \psi\, d\left((\nu_{N})_* dd^c \left(G_{-N,N}\circ \nu_{N}\right)\right).$$
Consequently, we have the equality of measures 
\begin{equation}\label{eq:measureeq}
    (P_{-N,N})_*\mu_\mathcal{O}=\frac{1}{(d_1d_2)^N}(\nu_{N})_*dd^c (G_{-N,N}\circ \nu_N).
\end{equation}
Now let $\phi:\mathcal{O}\to \R\cup\{-\infty\}$ be a subharmonic cylinder function. For sufficiently large $N$, we can write $\phi= \phi_{-N,N}\circ P_{-N,N}$, where $\phi_{-N,N}\circ \nu_N$ is subharmonic. Integrating $\phi_{-N,N}$ with respect to the measures on either sides of Relation~\eqref{eq:measureeq}, we have
$$
\int \phi d\mu_{\mathcal{O}}=\frac{1}{(d_1d_2)^N}\int \phi_{-N,N} \circ \nu_N dd^c (G_{-N,N}\circ \nu_N).
$$
The integral on the right is not equal to $-\infty$. Indeed, by the one-dimensional Chern--Levine--Nirenberg inequality or the standard fact that the $dd^c$ of a continuous potential integrates a subharmonic function locally and $dd^c (G_{-N,N}\circ \nu_N)$ has compact support, we have 
$$
\int \phi d\mu_{\mathcal{O}}=\frac{1}{(d_1d_2)^N}\int \phi_{-N,N} \circ \nu_N dd^c (G_{-N,N}\circ \nu_N)>-\infty.
$$
(See for instance \cite[Corollary 2.4]{Dil11}. Strictly speaking, to apply this corollary to our setting one would need to cover the support of $dd^c (G_{-N,N}\circ \nu_N)$ with finitely many coordinate disks.) As $\mu_{\mathcal{O}}$ has compact support $K$, and $\phi$ is upper semicontinuous, we have that $\sup_{x\in K}\phi(x) <\infty$. Hence, $\int \phi^+d\mu_{\mathcal{O}}<\infty$, allowing us to conclude that $\phi \in L^1(\mu_{\mathcal{O}}).$
\end{proof}

\subsubsection{Topological and metric entropy of the shift on the orbit space}\label{entropy_computation_subsubsec}

We denote the projection from $\mathcal{O}$ to $\mathcal{O}_+$, defined by forgetting the negative coordinates, as $p_+:\cO\to\cO_+$. We also define the measure 
$$
\muplus=(p_+)_*(\mu_{\mathcal{O}}).
$$
Observe that the shift map on the orbit space $\sigma:\mathcal{O}\to\mathcal{O}$ extends continuously to its one-point compactification by adding the constant sequence equal to $\infty$. We denote this extension by $\widehat{\sigma}:\widehat{\mathcal{O}}\to\widehat{ \mathcal{O}}$. Similarly, we can extend $\sigma_+:\mathcal{O}_+\to\cO_+$ to $\widehat{ \sigma}_+$ on $\widehat{\mathcal{O}}_+$ (see \S \ref{sec:intro} for the definitions of $\sigma_+$ and $\cO_+$). We can also extend the measures $\mu_{\mathcal{O}}$ and $\muplus$ (keeping these notations), by letting the sequence $(\dots,\infty,\infty,\dots)$ and $(\infty,\infty,\dots)$ have mass zero. 

\begin{prop}\label{prop:entropy}
    $h_{\mu_\mathcal{O}}(\widehat\sigma)=h_{top}(\widehat \sigma)=\log d_1$, where $h_{\mu_\mathcal{O}}(\widehat\sigma)$ (respectively, $h_{top}(\widehat \sigma)$) denotes the measure-theoretic entropy of $\widehat{\sigma}$ with respect to $\mu_{\cO}$ (respectively, the topological entropy of $\widehat{\sigma}$).
\end{prop}
\begin{proof}
We remark that the one-sided shift map, as defined in this paper, is a factor of the shift studied in \cite{DinhSibonyEntropy} (cf. the proof of \cite[Theorem~5.2]{BharaliSridharan2021}). In particular, by \cite[Theorem~1.1]{DinhSibonyEntropy}, we have \begin{equation*}
    h_{top}(\widehat \sigma_+)\leq\log d_1.
\end{equation*}
Since $(\widehat{\mathcal{O}},\widehat \sigma,\mu_{\mathcal{O}})$ is the natural extension of $(\widehat{\mathcal{O}}_+,\widehat\sigma_+,\muplus)$, they have the same entropy (both measure-theoretic and topological). It follows that 
\begin{equation}\label{eq:htop}
    h_{top}(\widehat \sigma)\leq\log d_1.
\end{equation}

\medskip
The opposite  inequality follows from the property that the conditional measures of $\widehat\sigma_+$ 
on the preimages of points  are homogeneous and hence have entropy $\log d_1$.
It can also be justified more directly as follows.

Let $C_j=\{z \in\C:\mathtt{Q}_j'(z)=0\}$. Let $\Gamma_j$, $j\in\{1\dots,k\}$, be the curves of $R(z,w)=0$ defined by $\mathtt{P}_j(w)-\mathtt{Q}_j(z)=0$. Since $R$ is assumed to be square-free, the set 
$$\bigcup_{\substack{r,s=1\\r\neq s}}^k\left(\Gamma_r\cap \Gamma_s\right)
$$ is finite. Define 
$$
D=\left(\bigcup_{j=1}^k\mathtt{P}_j^{-1}(\mathtt{Q}_j(C_j))\right)\cup\pmb{\pi}_2\left( \bigcup_{\substack{r,s=1\\r\neq s}}^k\left(\Gamma_r\cap \Gamma_s\right)\right)\cup\{\infty\},
$$
which is finite. For every $z\notin D$, $F^{-1}(z)$ contains exactly $d_1$ points. Consequently, on $\C\setminus D$, we can define $d_1$ measurable inverse branches of $F$, denoted $r_1(z)<_lr_2(z)\dots <_l r_{d_1}(z)$, where $l$ denotes the lexicographic order on the real and imaginary parts of a complex number (i.e., $a<_lb$ if $\Re a<\Re b$, or $\Re a=\Re b$ and $\Im a<\Im b$).

Since $D$ is finite, by Lemma~\ref{lem:subharmint},
$$
B\coloneqq \{\widehat z\in \widehat{\mathcal{O}}: z_m\notin D,\, \forall\, m\in \mathbb{Z}\}
$$ 
has full $\mu_\cO$-measure. Indeed, it is the complement of the countable union $$
\bigcup_{m\in \mathbb{Z}}\{\widehat z\in \widehat{\mathcal{O}}: z_m\in D\},
$$ 
each member of which has measure zero. Consequently, we can define the measurable partition
$$
\mathcal{A}=\{A_1,A_2,\dots,A_{d_1}\},\quad \textrm{where}\quad A_m=\{\widehat z\in \widehat{\mathcal{O}}\cap B:z_0=r_m(z_1)\}.
$$ 
By the definition of $\widehat{\mu}_{\cO}$ and Proposition \ref{prop:ddcequalsdinh}, we have for any $(m_0,\dots, m_{n-1})\in \{1,\dots d_1\}^n$,
    $$
    \mu_{\mathcal{O}}(A_{m_0}\cap \widehat{\sigma}^{-1}(A_{m_1})\cap \cdots \cap \widehat{\sigma}^{-n+1}(A_{m_{n-1}}))=d_{1}^{-n},
    $$ 
    so $h_{\mu_{\cO}}(\widehat\sigma ,\mathcal{A})=\log d_1$ and $h_{\mu_{\cO}}(\widehat\sigma)\geq \log d_1$. By the Variational Principle (see e.g., \cite{Bow73}), $h_{top}(\widehat{\sigma})\geq h_{\mu_{\cO}}(\widehat\sigma)\geq \log d_1$. Combining this with Inequality~\eqref{eq:htop}, we obtain the desired statement.
\end{proof}

\begin{example}\label{ex:leaf-entropy}
For the correspondence $F$ given by $\lbrace w^2=z^3\rbrace$, the circle splits into three arcs, $\alpha,\beta$ and $\gamma$, that map onto $\mathbb{S}^1$ under $z\mapsto z^3$. There are two branches of the square root which have codomain the upper and lower half circle, respectively. Therefore, the correspondence on the circle is an IFS (Iterated Function System) of the two branches $f_+$ and $f_-$, that map the circle $3$-to-$1$ onto a semicircle.
\begin{center}
\includegraphics[scale=0.58]{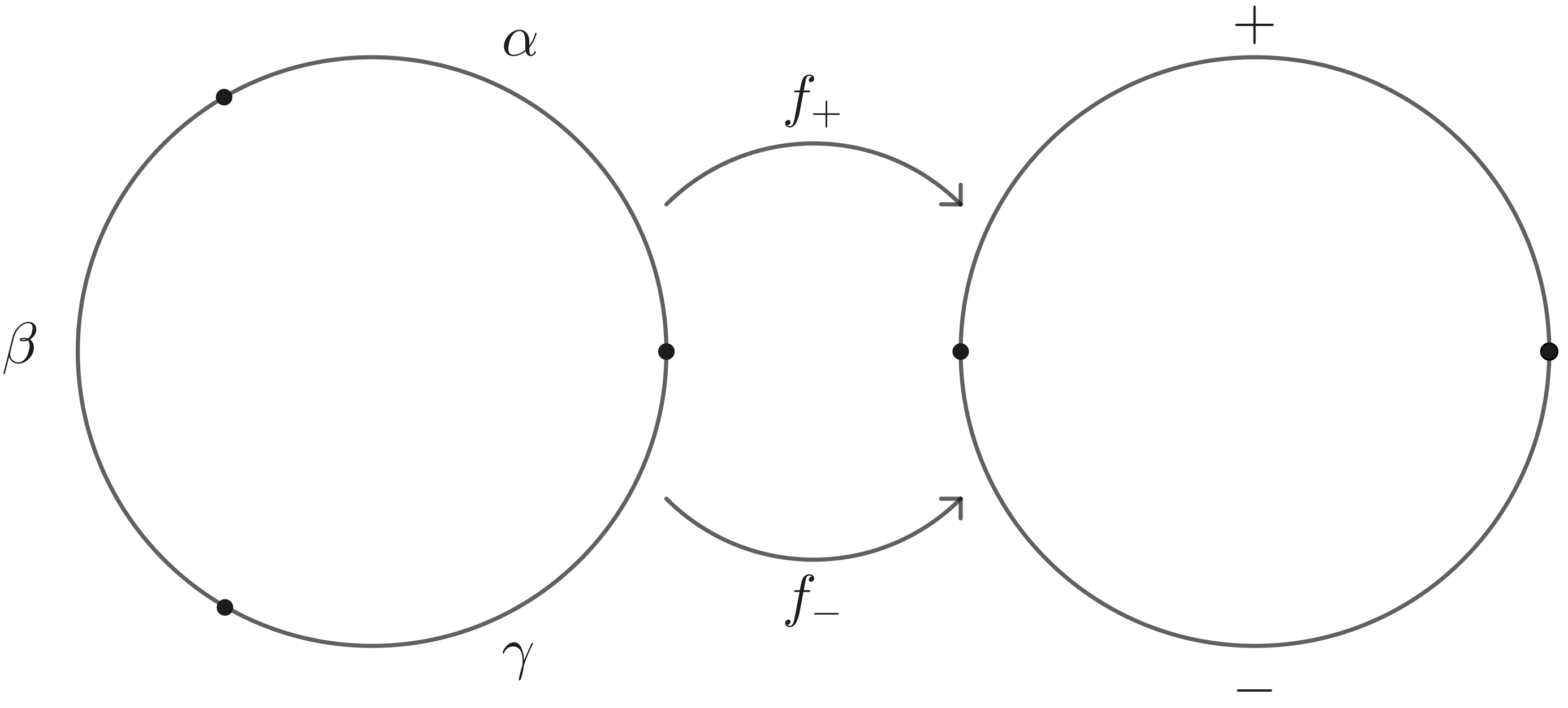}
\end{center}
The IFS can be encoded by $\{+,-\}^{\N}$, and the orbits of our IFS are exactly $\cO_+$. We then have the following schematic representation of the dynamics.
\begin{center}
\includegraphics[scale=0.39]{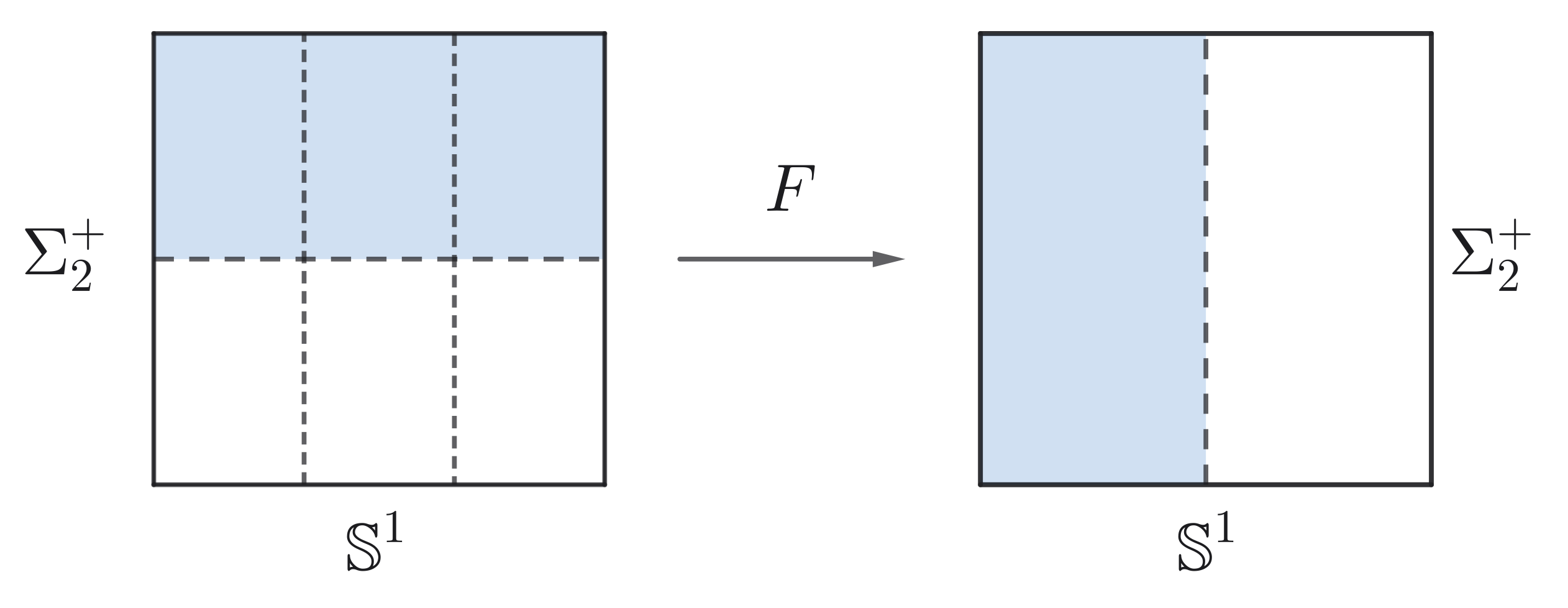}
\end{center}
On the left side, a point in the square represents a choice of starting point in $\mathbb{S}^1$ and a choice of sequence $\omega\in\{+,-\}^{\N}$ that determines the choices of forward branches. The three vertical strips correspond to the splitting of $\mathbb{S}^1$ into the three arcs depicted above, and the horizontal strips correspond to the choice of the first letter of $\omega$ being $+$ or $-$. On the right hand side, the vertical strips depict the upper and lower half circles. Therefore, $F$ is piecewise affine on these pieces, mapping each subrectangle of the top row of the left hand side onto the left rectangle of the right hand side. Therefore, each such rectangle undergoes a width expansion of $3/2$ and a height expansion of $2$
(in the natural metric on the dyadic Cantor set), 
corresponding to $\log(3/2)$ topological entropy on the direction of the circle, and $\log 2$ topological entropy on the (transverse) Cantor set direction. Then, the entropy of the shift map on $\cO_+$ ($\log 3$) 
is given by the sum of these two entropies. 

The two-sided dynamics on $\cO$ is the natural extension (inverse limit) of the one-sided dynamics on  $\cO_+$. 
The space $\cO$ can be viewed as a fibration over $\cO_+$ with Cantor  fibers naturally homeomorphic to $\Sigma_3^-$.
 The map contracts the natural metric on $\Sigma_3^-$ with factor $3$ corresponding to its full topological entropy 
 ($\log 3$). 

We note that this example can be easily stated for $\lbrace z^{d_1}=w^{d_2}\rbrace$ where $d_1>d_2$. We will recall this example in Remark \ref{rmk:leafwise-entropy} to connect our Lyapunov Exponent Formula with those in the literature.
\end{example}

\subsection{Support of the measure $\mu_{\cO}$}\label{mme_supp_subsec}

It is well-known that the Laplacian of the Green function of a complex polynomial (which is the unique measure of maximal entropy for the polynomial) is supported on the boundary of the basin of infinity (i.e., the Julia set). We now establish a weaker version of this fact for correspondences in class $\mathscr{P}$.

\begin{prop}\label{supp_mme_prop}
    $\supp(\mu_{\mathcal{O}})\subset \partial \mathcal{A}_\infty$.
\end{prop}
\begin{proof} Since $G$ is identically $0$ in the open set $\mathcal{O}\, \setminus\, \overline{\mathcal{A}_{\infty}}=\Int{\cK}$, for every $\phi\in \mathcal{C}_c(\mathcal{O})$ supported in $U$, there exists $N_0$ such that for $N\geq N_0$, $G_{-N,N}\equiv 0$ on a neighborhood of $\supp(\phi_{-N,N})$. Consequently, it follows that  $dd^cG$ has no mass in $\mathcal{O}\, \setminus\, \overline{\mathcal{A}_{\infty}}$. Now choose $\phi\in\mathcal{C}_c(\cO)$ with $\supp(\phi)\subseteq\mathcal{A}_{\infty}$. According to \S \ref{basin_of_infty_subsec}, for every $\widehat z=(z_n)_{n\in\Z}\in \supp(\phi)$, there exists $N(\widehat z)\geq 1$ (the \emph{escape time}) such that $|z_{N(\widehat z)}|>R$, and hence $|z_n|>R$ for $n \geq N(\widehat z)$. Moreover, the escape time is locally constant; more precisely, each such $\widehat z$ has a neighborhood $U_{\widehat z}\subset\cO$ such that if $\widehat w\in U_{\widehat z}$, then $|w_{N(\widehat z)}|> R$, and consequently $|w_n|>R$ for each $n\geq N(\widehat z)$. Let us cover $\supp(\phi)$ with such neighborhoods (on each of which the escape time is constant) and extract a finite subcover $\{U_{\widehat z_j}\}_{1\leq j \leq M}$. Setting $$
N_0=\max\{ N_{\widehat z_j}:1\leq j\leq M\},
$$
we have that 
$$
\widehat w\in \supp(\phi)\quad \implies\quad |w_n|>R,\ \forall\ n\geq N_0.
$$
Thus, $\supp(\phi) \cap \supp (p_n^\#(\mu_{\mathbb{S}^1}))=\emptyset$ for $n\geq N_0$. Consequently,
$$
\langle dd^cG,\phi\rangle=\lim\limits_{n\to+\infty}\langle p_n^\#(\mu_{\mathbb{S}^1}),\phi\rangle=0.
$$
This proves that $dd^cG=0$ in $\mathcal{A}_{\infty}$ as well. It follows that $\supp(\mu_{\mathcal{O}})\subset\partial\mathcal{A}_{\infty}.$
\end{proof}

As $dd^c G =0$ on the basin of infinity $\mathcal A_\infty$, 
we can say   that the  Green function $G$ is {\em harmonic } on $\mathcal A_\infty$
(in the sense of the Laplacian $dd^c$ on $\mathcal O$). 

The containment in Proposition~\ref{supp_mme_prop} can be strict, as the following example shows. We emphasize that this is a special feature of multivalued maps.

\begin{example}
Let $f(z)=z^2$, and let $\phi(z)=z+c$ for some $c>2$. Define $f_0=\phi\circ f \circ \phi^{-1}$, and $f_1=\phi^{-1}\circ f \circ \phi$. Then $f_0$ has a superattracting fixed point at $c$ and $f_1$ has a superattracting fixed point at $-c$. Define 
$$
X\coloneqq \{z\in \C: |z|>3c\}.
$$ 
Then $f_0(X)\cup f_1(X)\subset X$ for large enough $c$ (in fact $c>2$ is enough).

Let $F$ be the correspondence defined by 
$$
(w-f_0(z))(w-f_1(z))=0.
$$ 
We have that $\widehat c=(\dots,c,c,c,\dots)\notin \mathcal{A}_\infty$. Take an open neighborhood $U$ of $c$ contained in the filled Julia set of $f_0$ such that $f_0(U)\subset U$. Moreover, choose it small enough so that $f_1(U)\subset X$. This is possible since $f_1(c)>3c$.

Take an open neighborhood $\widehat U$ of $(\dots,c,c,c,\dots)$ whose $0$-th component is contained in $U$. In $\widehat U$ there exists a point which at some point uses the branch $f_1$. For any $z\in U$, $f_1(z)$ escapes to infinity under any combination of the branches $f_j$. Thus $\widehat c\in \partial \mathcal{A}_\infty$. Since $f_0(X)\cup f_1(X)\subset X$ and $c>2$, 
$$
X\cap \mathbb{S}^1=U\cap \mathbb{S}^1=\emptyset.
$$ For $\widehat{z}=(z_n)_{n\in\Z}\in \widehat V:=p_0^{-1}(U)$, we have $z_n\in X\cup U$, for all $n\geq 1$. Consequently $dd^cg_n(\widehat V)=p_n^{\#}\mu_{\mathbb{S}^1}(\widehat V)=0$. Since $dd^cg_n\to dd^cG$ weakly, Portmanteau Theorem gives
$$
dd^cG(\widehat V)\leq \displaystyle\liminf_{n\to +\infty}dd^cg_n(\widehat V)=0.
$$ 
In particular, $\widehat c\notin \supp(dd^c G)$.
\end{example}
It would be interesting to find an example where $F$ is variable-separated and $\supp(\mu_{\mathcal{O}})\subsetneq \partial\mathcal{A}_\infty$.

\section{Equidistribution of preimages}\label{equidistibute_sec}

In the \S \ref{planar_family_sec}, we constructed the Green function $G$ and the associated Laplacian measure $\mu_{\cO}=dd^cG$ for each correspondence in class $\mathscr{P}$. The measure $\mu_{\cO}$ was also shown to be a measure of maximal entropy for the shift map on the orbit space $\cO$. The goal of this section, is to prove an equidistribution result on the orbit space for correspondences in class $\mathscr{P}$; specifically, we show that the iterated preimages under the shift map equidistribute to the measure $\mu_{\cO}$. We remark that the corresponding equidistribution statement was already established in the dynamical plane of the correspondences by Dinh (cf. \cite{Din05}). Our proof is modeled on the techniques of \cite{Lyubich1983}.

Throughout this section, we will work with a correspondence $F\in\mathscr{P}$ defined by
$$
\prod_{j=1}^k(\mathtt{P}_j(w)-\mathtt{Q}_j(z))=0,
$$ 
for polynomials $\mathtt{P}_j,\mathtt{Q}_j$.
For notational convenience, we set $d_{\mathtt{P}_j}=\deg \mathtt{P}_j$, $d_{\mathtt{Q}_j}=\deg \mathtt{Q}_j$. By definition, $\frac{d_{\mathtt{Q}_j}}{d_{\mathtt{P}_j}}=\frac{d_1}{d_2}>1$. We will denote the set of critical points and the set of critical values of a polynomial $\mathtt{P}\in\C[z]$ by $\operatorname{Crit}(\mathtt{P})$ and
$\operatorname{CritVal}(\mathtt{P})\coloneqq \mathtt{P}(\operatorname{Crit}(\mathtt{P}))$, respectively.

\subsection{Size of finite, backward invariant sets}

We begin with a size estimate for finite, backward invariant sets under the correspondence $F$.
Lemma~\ref{le:nofinitebackward} can be regarded as an extension of the classical result that a complex polynomial has at most one exceptional point in the plane (cf. \cite[\S 4]{Mil06}).

\begin{lem}\label{le:nofinitebackward} If there exists a non-empty finite set $E\subset\C$ such that $F^{-1}(E)\subset E$, then $|E|\leq \min_jd_{\mathtt{P}_j}\frac{d_{\mathtt{Q}_j}-1}{d_{\mathtt{Q}_j}-d_{\mathtt{P}_j}}$, and $\mathtt{P}_j(E)\cap\operatorname{CritVal}(\mathtt{Q}_j)\neq\emptyset$ for each $j$.
\end{lem}
\begin{proof}Let $E$ be a non-empty finite set with $F^{-1}(E)\subset E$ and let $j\in\lbrace 1,\dots, k\rbrace$. Denote by $S_j\coloneqq\mathtt{P}_j(E)$ and observe that 
\begin{equation}
|E|\leq d_{\mathtt{P}_j}|S_j|.
\label{E_S_compare_eqn}
\end{equation}
If $s\in S_j\setminus\operatorname{CritVal}(\mathtt{Q}_j)$, the equation $\mathtt{Q}_j(z)=s$ has exactly $d_{\mathtt{Q}_j}$ distinct roots. Hence, 
    
    \begin{eqnarray*}
    |\mathtt{Q}_j^{-1}(S_j)|&=&\sum_{s\in S_j}|\mathtt{Q}_j^{-1}(s)|=d_{\mathtt{Q}_j}|S_j|-\sum\limits_{s\in S_j\cap\operatorname{CritVal}(\mathtt{Q}_j)}(d_{\mathtt{Q}_j}-|\mathtt{Q}_j^{-1}(s)|)
    \end{eqnarray*}
    In addition, we observe that $\mathtt{Q}_j^{-1}(\mathtt{P}_j(w))\subset F^{-1}(w)$, for all $w\in\mathbb{C}$, and thus $\mathtt{Q}_j^{-1}(S_j)\subset F^{-1}(E)\subset E$. Therefore,
\begin{align}\label{le: critvalintersection}
\notag &\ d_{\mathtt{Q}_j}|S_j|-\sum\limits_{s\in S_j\cap\operatorname{CritVal}(\mathtt{Q}_j)}(d_{\mathtt{Q}_j}-|\mathtt{Q}_j^{-1}(s)|)\leq |E|\leq d_{\mathtt{P}_j}|S_j|\\
\implies &\   1\leq (d_{\mathtt{Q}_j}-d_{\mathtt{P}_j})|S_j|\leq \sum\limits_{s\in S_j\cap\operatorname{CritVal}(\mathtt{Q}_j)}(d_{\mathtt{Q}_j}-|\mathtt{Q}_j^{-1}(s)|).
    \end{align}
    (Recall that $E$, and hence $S_j$ is assumed to be non-empty.) This immediately implies that the rightmost term in Inequality~\eqref{le: critvalintersection} is non-zero, and hence, $S_j\cap\operatorname{CritVal}(\mathtt{Q}_j)\neq\emptyset$. Note also that the rightmost term in Inequality~\eqref{le: critvalintersection} is bounded from above by the total number of critical points of $\mathtt{Q}_j$, counted with multiplicities. Since $\deg \mathtt{Q}_j=d_{\mathtt q_j}$, we have that
    $$
    \sum\limits_{s\in S_j\cap\operatorname{CritVal}(\mathtt{Q}_j)}(d_{\mathtt{Q}_j}-|\mathtt{Q}_j^{-1}(s)|)\leq d_{\mathtt{Q}_j}-1. 
    $$ 
    Consequently,
    \begin{equation}\label{le:cardinality 1} 
    |S_j|\leq \frac{d_{\mathtt{Q}_j}-1}{d_{\mathtt{Q}_j}-d_{\mathtt{P}_j}}.
    \end{equation}
    By Inequalities~\eqref{E_S_compare_eqn} and~\eqref{le:cardinality 1}, we have that $|E|\leq d_{\mathtt{P}_j}\frac{d_{\mathtt{Q}_j}-1}{d_{\mathtt{Q}_j}-d_{\mathtt{P}_j}}$ for each $j$.
\end{proof}

\begin{example}\label{ex:runningexfiniteback}
       Suppose $F$ is defined by $\mathtt{P}(w)-\mathtt{Q}(z)=0$, where $\mathtt{P}(w)=w^2$ and $\mathtt{Q}(z)=z^3+c$. If $c= 0$, it is easy to that $\{0\}$ is the only finite, backward invariant set in $\C$. Let $c\neq 0$ and let $E$ be a backward invariant finite set for $F$.  As $\operatorname{CritVal}(\mathtt{Q})=\lbrace c \rbrace$, Lemma~\ref{le:nofinitebackward} implies that $c\in \mathtt{P}(E)=S$. Therefore, 
       $$
       \{0\}=Q^{-1}(c)\subset\mathtt{Q}^{-1}(\mathtt{P}(E))\subset F^{-1}(E)\subset E.
       $$ 
       Hence, $0=\mathtt{P}(0)\in S$.
       By Inequality~\ref{le:cardinality 1}, we have $|S|\leq 2$, which forces the equality of sets $S=\lbrace 0,c\rbrace$. Hence, $E\subset\mathtt{P}^{-1}(S)=\lbrace 0,\sqrt{c}, -\sqrt{c}\rbrace$; i.e., $|E|\leq 3$. Now, $0\in E$ implies that 
       $$
       \mathtt{Q}^{-1}(0)= \mathtt{Q}^{-1}(\mathtt{P}(0))\subset F^{-1}(E)\subset E.
       $$
       Thus, the three distinct non-zero roots of $z^3=-c$ belong to $E$, implying that $|E|\geq 4$. This contradiction proves that $F$ does not admit any non-empty finite, backward invariant set $E\subset\C$.
\end{example}

\subsection{The transfer operator}\label{transfer_op_subsec}

Recall that 
$$
\mathcal{O}_+=\{\widehat{z}_+=(z_n)_{n\geq 0}: z_{n+1}\in F(z_n), \forall n\geq 0\}.
$$
On $\mathcal{O}_{+}$, we have the shift $\sigma_+:\mathcal{O}_+\to \mathcal{O}_+$ defined by forgetting the first coordinate. This is a degree $d_1$ endomorphism. Define the pullback $\sigma_+^{\ast}$ by putting, for continuous functions $\phi$ on $\mathcal{O}_+$ with compact support 
$$
\langle \sigma_+^{\ast}(\nu),\phi\rangle =\int L_{\sigma_+}(\phi) d\nu,
$$
where $$L_{\sigma_+}(\phi)(\widehat{z}_+)=\sum_{\widehat{x}_+\in \sigma_+^{-1}(\widehat{z}_+)}\phi(\widehat{x}_+),$$ where the containment is considered with multiplicities; i.e., if $\widehat{x}_+=(x_0,z_0,z_1,\dots)\in\sigma_+^{-1}(\widehat{z}_+)$ and $x_0\in F^{-1}(z_0)$ with multiplicity $m$, then $\widehat{x}_+\in\sigma_+^{-1}(\widehat{z}_+)$ with multiplicity $m$. We recall the measure $\muplus=(p_+)_*(\mu_{\mathcal{O}})$ (where $p_+$ is the projection map $\mathcal{O}\to\mathcal{O}_+$) from \S \ref{entropy_computation_subsubsec}. By Relations~\eqref{eq:invariance} and~\eqref{eq:defmu0}, we have $\sigma^{\ast}_+(\mu_{\mathcal{O}_+})=d_1\mu_{\mathcal{O}_+}$, i.e. $\muplus$ is a \emph{stationary measure}. That is, for $\muplus$-a.e. $\widehat{z}_+$, the conditional measure on the fiber $\sigma_+^{-1}(\widehat{z}_+)$ assigns mass $1/d_1$ to each point in the fiber, counted with multiplicities.

\subsection{Inverse branches for the iterates of the correspondence}

Let
$$
\mathcal C\coloneqq \bigcup_j\operatorname{Crit}(\mathtt{Q}_j)
$$ 
be the set of critical points of the polynomials $\mathtt{Q}_j$, and 
$$
\mathcal{V}=\bigcup_j\mathtt{P}_j^{-1}(\operatorname{CritVal}(\mathtt{Q}_j)).
$$
Then each point in the complement of $\mathcal{V}$ has a neighborhood on which all branches of $F^{-1}$ are defined as local holomorphic maps (such a branch can fail to be conformal at a critical point of $\mathtt{P}_j$). We have $\mathcal V\subset F(\mathcal{C})$.
Lastly, set 
$$
Z_\ell=\bigcup_{i=0}^{\ell}F^{i}(\mathcal C).
$$ 
As $F$ is multivalued, we need to precisely introduce what we mean by inverse branches of $F^m$, in order to obtain the correct count. The projection map from the finite-length orbit space $\cO_{r,s}$ to the $l$-th coordinate, where $l\in\{r,\cdots,s\}$, is denoted by
$$
\pi^{r,s}_{l}:\cO_{r,s}\to\cO_{l,l}=\C.
$$ 
The corresponding holomorphic map between their normalizations is denoted by
$$
\Pi^{r,s}_l:\widetilde{\cO}_{r,s}\to\C.
$$
Formally, an \emph{inverse branch} of $F^m$ on a simply connected set $U\subset \C$ is a holomorphic section $s_m:U\to \widetilde{\mathcal{O}}_{-m,0}$ such that 
$$
\Pi^{-m,0}_0\circ s_m=\operatorname{id}.
$$ 
The number of such sections is denoted $\chi_{m}(U)$. For each such section $s_{m,j}$, we shall write 
$$
f_{m,j}=\Pi^{-m,0}_{-m}\circ s_{m,j}.
$$ 
We shall also refer to the maps $f_{m,j}$ as \emph{inverse branches} of $F^m$. Note that for $z_0\in U$, the section $s_{m,j}(z_0)$ keeps track of a finite backward path $z_{-m}\mapsto\cdots\cdots\mapsto z_{-1}\mapsto z_0$, while $f_{m,j}(z_0)$ only remembers the last point $z_{-m}$ in this backward path. While $f_{m,j}(z_0)$ completely determines $s_{m,j}(z_0)$ (equivalently, $z_{-m}$ determines the path $z_{-m}\mapsto\cdots\cdots\mapsto z_{-1}\mapsto z_0$) for a single-valued map, this is not true in general for a multi-valued map. It will be clear from the context whether the phrase `inverse branch' refers to $s_{m,j}(z_0)$ or $f_{m,j}(z_0)$.

\begin{remark}
By definition, an inverse branch $s_{m,j}\vert_U$ is injective. However, this is not necessarily true for $f_{m,j}$. For instance, if $F$ is defined by the polynomial equation $w^2=z^3-1$ , then there exists an (injective) inverse branch $s_{1}:B(0,\varepsilon)\to\widetilde{\cO}_{-1,0}$ with $s_1(0)=(1,0)$. But the corresponding map $f_1=\Pi^{-1,0}_{-1}\circ s_1:B(0,\varepsilon)\to B(1,\varepsilon')$ is not injective as $f_1(-\delta)=f_1(\delta)=+\sqrt[3]{1+\delta^2}$, for $\delta\in(0,\varepsilon)$.
\end{remark}

The following lemma helps us construct sufficiently many inverse branches for the iterates of $F$.

\begin{lem}\label{counting_inverse_branches_lem}
 Let $U$ be a simply connected domain such that $U\cap Z_{\ell}=\emptyset$. Then, 
 \begin{equation}\label{eq:numberbranches}
     \chi_m(U)
     \begin{cases}
         =\quad d_1^m\hspace{4cm} \mathrm{for}\quad m\in\{1,\cdots,\ell\},\\
         \geq\quad d_1^{m}-|\mathcal{C}|\displaystyle\sum_{j=1}^{m-\ell} d_1^j d_2^{m+1-j}\quad \forall\ m> \ell.
     \end{cases}
 \end{equation}
 In particular, 
  $$
\frac{\chi_m(U)}{d_1^m}\ \geq\ 1-C_\ell\quad \forall\ m\geq 1,
$$
where $C_\ell=\frac{|\mathcal{C}|d_2}{1-d_2/d_1}\left(\frac{d_2}{d_1}\right)^{\ell}$.
\end{lem}
\begin{proof}
By the assumption that $U\cap Z_\ell=\emptyset$, for $1\leq m\leq \ell$, there exist $d_1^m$ branches of $F^{-m}$ defined in $U$. Let us now prove the statement in the lemma for $m=\ell+1$. To this end, denote the $d_1^\ell$ branches of $F^{-\ell}$ defined on  $U$  by 
 $$
 f_{\ell,j}=\Pi^{-\ell,0}_{-\ell}\circ s_{\ell,j},\quad j=1,\cdots d_1^{\ell}.
 $$  
 We first argue that the image of two distinct branches $s_{\ell,j}$ cannot intersect. This essentially follows from the fact that the branches of $F^{-1}$ are given by $\mathtt{Q}_j^{-1}\circ \mathtt{P}_j$, and away from $\mathcal{V}$, each such local branch is uniquely determined by its value at a point. We provide a formal proof for completeness.
 Suppose $s_{\ell,1}(w_1)=s_{\ell,2}(w_2)$. Then, $\Pi^{-m,0}_0\circ s_{\ell,j}(w_j)=w_j$, and hence $w_1=w_2=:w_0$. Again, since $\Pi^{-m,0}_0\circ s_{\ell,1}=\operatorname{id}$, the projection $\Pi^{-m,0}_0$ is injective in some neighborhood $V$ of $s_{\ell,1}(w_0)$. By continuity of $s_{\ell,j}$, we have $s_{\ell,j}(w)\in V$ for $w$ close to $w_0$. Then, $\Pi^{-m,0}_0\circ s_{\ell,1}(w)=w=\Pi^{-m,0}_0\circ s_{\ell,2}(w)$, implying that $s_{\ell,1}(w)=s_{\ell,2}(w)$ for $w$ near $w_0$. By the identity principle, the branches $s_{\ell,1}, s_{\ell,2}$ agree on all of $U$.  
   
   Suppose that $f_{\ell,j}(U)\cap F(\mathcal{C})\neq \emptyset$; i.e., there exists $c\in \mathcal{C}$ such that $F(c)\cap f_{\ell,j}(U)\neq \emptyset$. Thus
    $$
    s_{\ell,j}(U)\cap \left(\Pi^{-\ell,0}_{-\ell}\right)^{-1}(F(c))\neq \emptyset.
    $$ Since the forward degree of $F$ is $d_2$, the set
    $\left(\Pi^{-\ell,0}_{-\ell}\right)^{-1}(F(c))$ contains no more than $d_2^{\ell+1}$ points (note that $F(c)$ generically consists of $d_2$ points). Since the different branches $s_{\ell,j}$ have disjoint images, at most $d_2^{\ell+1}$ indices $j$ can be such that $f_{\ell,j}(U)\cap F(c)\neq \emptyset$.  Applying this argument to each $c\in \mathcal{C}$, we conclude that there are at most $|\mathcal C|d_2^{\ell+1}$ indices $j$ such that $f_{\ell,j}(U)$ intersect $F(\mathcal{C})$.  As $\mathcal V\subset F(\mathcal{C})$, each of the other $d_1^{\ell}-|\mathcal C|d_2^{\ell+1}$ branches gives rise to $d_1$ inverse branches of $F^{\ell+1}$. Consequently, there are at least $d_1(d_1^{\ell}-|\mathcal C|d_2^{\ell+1})$ inverse branches of $F^{\ell+1}$ defined on~$U$; i.e., $\chi_{\ell+1}(U)\geq d_1^{\ell+1}-|\mathcal C|d_1d_2^{\ell+1}$. This proves Inequality~\eqref{eq:numberbranches} for $m=\ell+1$.   
    
    In general, assume that Inequality~\eqref{eq:numberbranches} holds for $m\leq N$. Out of the $\chi_N(U)$ indices $j$, by the same reasoning as above, at most $|\mathcal C|d_2^{N+1}$ of them are such that $f_{N,j}(U)$ intersect $F(\mathcal{C})$. Hence,
    $$
    \chi_{N+1}(U)\geq d_1(\chi_N(U)-|\mathcal C|d_2^{N+1}).
    $$ Using the induction hypothesis gives
    $$
    \chi_{N+1}(U)\geq d_1\left(d_1^{N}-|\mathcal C|\sum_{j=1}^{N-\ell} d_1^j d_2^{N+1-j}-|\mathcal C|d_2^{N+1}\right)= d_1^{N+1}-|\mathcal C|\sum_{j=1}^{N+1-\ell} d_1^{j} d_2^{N+2-j}.
    $$ 
    The previous analysis implies the following. 
\begin{itemize}[leftmargin=8mm]
    \item If $m\in\{1,\cdots,\ell\}$, then $\chi_m(U)=d_1^m$.
    \item For $m> \ell$, 
    \begin{eqnarray*}
    \frac{\chi_m(U)}{d_1^m}&\ \geq & 1-|\mathcal{C}|\sum_{j=1}^{m-\ell}d_2\left(\frac{d_2}{d_1}\right)^{m-j}=1-|\mathcal{C}|d_2\sum_{j=\ell}^{m-1}\left(\frac{d_2}{d_1}\right)^{j}\\
    &\ > & 1-\frac{|\mathcal{C}|d_2}{1-d_2/d_1}\left(\frac{d_2}{d_1}\right)^{\ell}.
\end{eqnarray*}
\end{itemize}
The result now follows.
\end{proof}

Our next preparatory lemma guarantees that most inverse branches of the iterates of $F$ (whose existence was established in Lemma~\ref{counting_inverse_branches_lem}) are `uniformly shrinking'.

\begin{lem}\label{most_branches_good_lem}
Let $U$ be a bounded, simply connected domain with $U\cap Z_\ell=\emptyset$, and for $n\geq 1$, let $\{f_{n,j}\}_{j=1}^{\chi_n(U)}$ be the inverse branches of $F^n$ defined on $U$. Further, let $U'$ be a simply connected domain which is compactly contained in $U$. Then, there exists a constant $C_{U,U'}>0$ (independent of $n$) such that the proportion of inverse branches for which
$$
\operatorname{Diam} (f_{n,j}(U'))\leq C_{U,U'}\left(\frac{d_2}{d_1}\right)^{n/4}
$$ 
tends to $1$ as $n\to+\infty$.
\end{lem}
\begin{proof}
We will use the standard notation
$$
\mathrm{Area}(f_{n,j}(U))\coloneqq \int_U |f_{n,j}'(z)|^2dA(z).
$$
Let $K$ be a compact subset of $\C$ such that $F^{-j}(U)\subset K$ for all $j\geq 0$ (such a compact set $K$ exists by \S \ref{basin_of_infty_subsec}), and let $C_U>\mathrm{Area}(K)$ be a positive constant. 
Since the forward degree of $F$ is $d_2$, any open subset of $K$ is contained in the image of at most $d_2^n$ many branches $f_{n,j}(U)$. It follows that
\begin{equation}\label{eq:sumarea}
\sum_{j=1}^{\chi_n(U)} \mathrm{Area}(f_{n,j}(U))\leq C_U d_2^n.
\end{equation}
Then, the number of branches satisfying 
$$
\mathrm{Area} (f_{n,j}(U))\geq (\frac{d_2}{d_1})^{n/2}\eqcolon \alpha_n
$$ 
(which we call \emph{bad} branches) is no more than $\frac{C_Ud_2^n}{\alpha_n}$. 
Thus by Lemma~\ref{counting_inverse_branches_lem}, for $n\geq 1$, the proportion of bad branches does not exceed
\begin{equation}
\frac{C_Ud_2^n}{\chi_n(U)\alpha_n}\ \leq\ \frac{C_U}{1-C_\ell}\left(\frac{d_2}{d_1}\right)^{n/2}.
\label{most_branches_shrink_area_eqn}
\end{equation}
Since $d_2/d_1<1$ and $U'$ is compactly contained in $U$, Inequality~\eqref{most_branches_shrink_area_eqn} and the Koebe distortion principle now supply a constant $C_{U,U'}>0$ (depending on $U, U'$, but independent of $n$) such that the proportion of inverse branches for which 
$$
\operatorname{Diam} (f_{n,j}(U'))\leq C_{U,U'}\left(\frac{d_2}{d_1}\right)^{n/4}
$$ 
tends to 1 as $n\to +\infty$ (see e.g. \cite[Lemma~3.5]{Din05} or \cite[p.~147]{BriendDuval2001}). 
\end{proof}

Branches $f_{n,j}$ with the uniform shrinking property of Lemma~\ref{most_branches_good_lem} will be called \emph{good} branches for simplicity.

\subsection{Equidistribution of preimages on the orbit space}\label{thm_equidist_proof_subsec}
Note that for each $a,R$, $R\neq 0$, $$\log^+\Big|\frac{z-a}{R}\Big|-\log^+|z|$$ is bounded. Since $g_n(\widehat z)\to G(\widehat z)$ uniformly, as $n\to+\infty$, we have 
$$
g_{a,R,n}(z)\coloneqq\left(\frac{d_2}{d_1}\right)^n\log^+|\frac{z_n-a}{R}|\longrightarrow G(z)
$$ 
uniformly as well. By Lemma~\ref{dinh_meas_existence_lem}, we have 
$$
\frac{1}{d_1^m}(F^{m})^{\ast}(\mu_{R,a})\to \mu
$$ 
where $\mu_{R,a}$ is the normalized Lebesgue measure on the circle of radius $R$ centered at $a$. 

We are now ready to prove the following result which is an expanded version of Item~(iv) of Theorem~\ref{ddc-of-green}. As remarked before, the first part of the theorem was proved in \cite{Din05}, although our proof is slightly different. Denote by $E$ the unique maximal finite set such that $F^{-1}(E)\subset E$. Such set exists by Lemma~\ref{le:nofinitebackward}.

\begin{theorem}\label{equidistribution_thm}
For $F\in\mathscr{P}$, the following statements are true.
\noindent{\begin{enumerate}[leftmargin=*]
    \item If $z\notin \displaystyle\bigcup_{n=0}^\infty F^{n}(E)=:\mathcal E$, then
\begin{equation}\label{eq:equi}
    \frac{1}{d_1^n}(F^{n})^{\ast}(\delta_z)\longrightarrow \mu\quad \mathrm{weakly}.
\end{equation} 

\item Further,
\begin{equation}\label{eq:equi2}
    \frac{1}{d_1^n}(\sigma^n_+)^{\ast}(\delta_{\widehat{z}_+})\longrightarrow \muplus\quad \mathrm{weakly},
\end{equation} 
for every $\widehat{z}_+=(z_0,z_1,\dots)$ such that $z_0\notin \mathcal E$. 
\end{enumerate}}

\end{theorem}
\begin{proof}  (1)  By the discussion of \S \ref{basin_of_infty_subsec}, the sequence of measures on the left side of \eqref{eq:equi} is uniformly tight. Hence, it suffices to show that for each $\phi\in \mathcal{C}_c(\C)$, 
\begin{equation}
\phi_n(z)=\frac{1}{d_1^n}\sum_{x\in F^{-n}(z)}\phi(x)=\int \phi\ d\left(\frac{1}{d_1^n}(F^{n})^{\ast}(\delta_z)\right)\longrightarrow \int \phi d\mu=:m_\phi
\label{vague_equidist_eqn}
\end{equation}
pointwise for each $z\notin \mathcal E$, as $n\to+\infty$. In fact, by linearity, it suffices to prove the above pointwise convergence for $\phi$ real-valued.

Recall the constant
    $$
    C_{\ell}= \frac{|\mathcal{C}|d_2}{1-d_2/d_1}\left(\frac{d_2}{d_1}\right)^{\ell}
    $$ 
    from Lemma~\ref{counting_inverse_branches_lem}.
\smallskip

\noindent\textbf{Claim:} Let $\phi\in\mathcal{C}_c(\C)$ be real-valued. If $z\notin Z_{\ell}$ for some $\ell\geq 1$, then
$$
\limsup_{n\to +\infty}|\phi_n(z)-m_\phi|\leq 2\|\phi\|_\infty C_{\ell}.
$$
\begin{proof}[Proof of claim]
Since $z\notin Z_\ell$ and $Z_\ell$ is a finite set, we can choose an open neighborhood $U$ of $z$ such that $U\cap Z_{\ell}=\emptyset$. We also select a simply connected sub-domain $U'\Subset U$ containing $z$.   

By the uniform bound on the diameter $\operatorname{Diam}(f_{n,j}(U'))$ (see Lemma~\ref{most_branches_good_lem}) and uniform continuity of $\phi$, we have that
    $$
    \phi(f_{n,j}(w))-\phi(f_{n,j}(z))\to 0
    $$
    uniformly over the good branches and for all $w\in U'$. The remaining preimages in $F^{-n}(z)$ do not correspond to good inverse branches of $F^n$, and the proportion of these remaining preimages is no greater than $C_\ell+o(1)$ as $n\to +\infty$ (by Lemma~\ref{counting_inverse_branches_lem} and Lemma~\ref{most_branches_good_lem}).  Each of the corresponding \emph{bad} summands in $(\phi_n(z)-\phi_n(w))$ contributes at most $2\|\phi\|_{\infty}$ each, and hence
    \begin{equation*}
        \limsup_{n\to +\infty}\sup_{w\in U'}|\phi_n(z)-\phi_n(w)|\leq 2 C_\ell |\phi|_\infty.
    \end{equation*}
        Now let $a\in\mathbb{C}$ and $R>0$ be such that the circle $\partial B(a,R)$ is contained in $U'$. The discussion preceding the statement of this theorem implies that 
    $$
    \int \phi_n(z)d\mu_{a,R}\longrightarrow m_\phi,
    $$
    as $n\to+\infty$. Hence, as $\mu_{a,R}$ is a probability measure, we have that
    \begin{eqnarray*}
     \notag   \limsup_{n\to +\infty}|\phi_n(z)-m_\phi|\ &\ \leq\ &\ \limsup_{n\to +\infty}\left( \Big|\phi_n(z)-\int \phi_ndm_{a,R}\Big|+ \Big|\int \phi_nd\mu_{a,R}- m_\phi\Big|\right)   \\
        &\ \leq &\ 2\|\phi\|_\infty C_{\ell}
    \end{eqnarray*}
\end{proof}

We proceed to prove the convergence in~\eqref{vague_equidist_eqn} for $z\notin\mathcal{E}$. To this end, define $\displaystyle\phi^{\ast}(z)\coloneqq\limsup_{n\to +\infty}\phi_n(z)$. Since $\|\phi\|_\infty<\infty$, 
    \begin{equation}\label{eq:bound}
        M\coloneqq \sup_{z \in \C\, \setminus\, \mathcal{E}}\{\phi^{\ast}(z)-m_\phi\}
    \end{equation} is bounded. We shall prove that $M=0$. By way of contradiction, let us assume that $M>0$. Choose $\ell$ large enough so that 
    $$
    2C_\ell \|\phi\|_\infty <M.
    $$
    By the previous claim, the definition of $M$, and our choice of $\ell$, we have that $\phi^{\ast}(z)<M+m_\phi$ whenever $z\notin Z_{\ell}$. Thus, the supremum in \eqref{eq:bound} must be realized by some point in $Z_{\ell}$, and 
    $$
    A\coloneqq\{z\in \C\, \setminus\, \mathcal 
    E: \phi^{\ast}(z)=M+m_\phi\}\ \subset\ Z_\ell
    $$
    is non-empty and finite (since $Z_\ell$ is finite). 
    \smallskip
    
\noindent{\textbf{Claim:} $A$ is backward invariant.}
    \begin{proof}[Proof of claim]
      Take $\zeta\in A$. As $\zeta\notin\mathcal{E}$, it follows from the forward invariance of $\mathcal{E}$ that $F^{-1}(\zeta)\cap \mathcal{E}=\emptyset$.
    By construction, 
    $$
    \phi_{n+1}(\zeta)=\frac{1}{d_1}\sum_{x\in F^{-1}(\zeta)}\phi_{n}(x).
    $$
    Taking limsup (as $n\to+\infty$) on both sides gives 
    $$
    \phi^{\ast}(\zeta)\leq \frac{1}{d_1}\sum_{x\in F^{-1}(\zeta)}\phi^{\ast}(x)\leq \frac{1}{d_1} d_1 (m_\phi+M)=m_\phi+M,
    $$
    forcing equalities throughout. Thus, $\phi^\ast(x)=m_\phi+M$ for each $x\in F^{-1}(\zeta)$, and hence $F^{-1}(A)\subset A$.  
    \end{proof}
    The backward invariance of the finite set $A$ implies that $A\cup E$ is a finite, backward invariant set strictly containing $E$ (since $A$ is disjoint from $E$). This contradicts the maximality of $E$, proving that $M\leq 0$; i.e., 
    $$
    \displaystyle\limsup_{n\to +\infty}\phi_n(z)\leq m_\phi\quad \forall\ z\in\C\, \setminus\, \mathcal{E}.
    $$
    Exactly the same analysis applied to $-\phi$ shows that 
    $$
    \displaystyle\limsup_{n\to +\infty}-\phi_n(z)\leq -m_\phi\ \implies\ \displaystyle\liminf_{n\to +\infty}\phi_n(z)\geq m_\phi\quad \forall\ z\in\C\, \setminus\, \mathcal{E}.
    $$
    Consequently, $\displaystyle\lim_{n\to+\infty}\phi_n(z)=m_\phi$ for $z\notin \mathcal E$. This proves the first part of the theorem.
\medskip

(2)    Let us turn to \eqref{eq:equi2}. Take $\phi\in \mathcal{C}_c(\mathcal{O}_+)$ a cylinder function, say
    $$\phi(z_0,z_1,\dots)=\phi_0(z_0,z_1,z_2,\dots, z_M).$$ Recall $\frac{1}{d_1}F^{\ast}\delta_w=\mu_w$.
    We have that for $n>M$,
    \begin{align*}
   & \int \phi\  d\left(\frac{1}{d_1^{n}}(\sigma_{+}^n)^{\ast}\delta_{\widehat{z}_+}\right)\\
    =&\ \frac{1}{d_1^{n-M}}\int_{\C}\cdots\int_{\C}\phi_{0}(x_{0},\cdots x_M)
 d\mu_{x_{1}}(x_0)d\mu_{x_{2}}(x_{1})\cdots  d\mu_{x_{M}}(x_{M-1}) d\left((F^{n-M})^{\ast}\delta_{z_0}(x_M)\right)\\
=&\ \frac{1}{d_1^{n-M}}\int_{\C}\Phi(x_M)\,d\left((F^{n-M})^{\ast}\delta_{z_0}(x_M)\right),
\end{align*}
where 
$$
\Phi(x_M)\coloneqq \int_{\C}\cdots\int_{\C}\phi_{0}(x_{0},\cdots x_M)
 d\mu_{x_{1}}(x_0)d\mu_{x_{2}}(x_{1})\cdots d\mu_{x_{M}}(x_{M-1})
 $$   
 is continuous and has compact support (see \S \ref{green_laplacian_dinh_meas_subsubsec} for the definition of $\mu_w$). By the first part of the theorem,
 $$
 \frac{1}{d_1^{n-M}}\int_{\C}\Phi(x_M)\,d\left((F^{n-M})^{\ast}\delta_{z_0}\right)(x_M) \longrightarrow \int_{\C}\Phi(x_M)d\mu,
 $$ 
 and hence
 \begin{align*}
 \int \phi\  d\left(\frac{1}{d_1^n}(\sigma_+^n)^{\ast}\delta_{\widehat{z}_+}\right)\longrightarrow & \int_{\C}\cdots\int_{\C}\phi_{0}(x_{0},\cdots x_M)
 d\mu_{x_{1}}(x_0)d\mu_{x_{2}}(x_{1})\cdots 
 d\mu_{x_{M}}(x_{M-1}) d\mu\\
 =&\ \int \phi\ d\muplus.
 \end{align*}
Since compactly supported cylinder functions are dense in $\mathcal{C}_c(\mathcal{O}_+)$ by Lemma~\ref{le:compactcylinderaredense}, and $\frac{1}{d_1^n}(\sigma_{+}^n)^{\ast}(\delta_{\widehat{z}_+})$ and $\muplus$ are probability measures, we conclude that 
$$
\frac{1}{d_1^n}(\sigma^n_+)^{\ast}(\delta_{\widehat{z}_+})\longrightarrow \muplus
$$ 
when tested against compactly supported continuous functions. Once again, by the discussion of \S \ref{basin_of_infty_subsec}, the sequence of measures $(\frac{1}{d_1^n}(\sigma^n)^{\ast}\delta_z)_{n\geq 0}$ is uniformly tight, so the convergence is also weak.
\end{proof}

The following corollary is standard; we prove it for completeness.
\begin{cor}\label{cite:mixingandergodic}
    The measure $\muplus$ and therefore $\mu_{\mathcal{O}}$ are strongly mixing and ergodic.
\end{cor}

\begin{proof}
By \ref{lem:subharmint}, $\mu$ is non-atomic. The set $\mathcal{E}=\bigcup_{n=0}^\infty F^n(E)$ is countable, hence has $\mu$-measure 0. Thus, $\muplus(p^{-1}_0(\mathcal{E}))=\mu(\mathcal{E})=0$.  Consequently, Proposition~\ref{equidistribution_thm} gives that for $\muplus$-a.e. $\widehat{z}_+$, 
$$
\frac{1}{d_1^n}L^n_{\sigma_+}f(\widehat{z}_+)\longrightarrow \int fd\muplus,\quad  f\in \mathcal{C}_c(\mathcal{O}_{+}).
$$ 
Moreover, $\Big|\frac{1}{d_1^n}L^n_{\sigma_+}f(\widehat{z}_+)\Big|\leq \|f\|_\infty$, so by the Dominated Convergence Theorem, 
$$
\frac{1}{d_1^n}L^n_{\sigma_+}f\longrightarrow \int f d\muplus,\quad  f\in \mathcal{C}_c(\mathcal{O}_{+}).
$$ 
in $L^1(\muplus)$. Further, it is easily checked that 
$$
|L_{\sigma_+}f|\leq L_{\sigma_+}|f|,
$$ 
and hence
$$
\Big|\Big|\frac{1}{d_1^n}L^n_{\sigma_+}f\Big|\Big|_{L^1(\muplus)}\leq  \frac{1}{d_1^n}\int L_{\sigma_+}^n|f|d\muplus =\int |f|d\muplus =\|f\|_{L^1(\muplus)}.
$$(In the middle equality above, we have used the fact that $(\sigma_+)^\ast(\muplus)=d_1\muplus$; cf. \S \ref{transfer_op_subsec}).
Therefore, $\frac{1}{d_1}L_{\sigma_+}$ is a contraction on $L^1(\muplus)$. By density of the compactly supported continuous functions in $L^1(\muplus)$, we have that
\begin{equation}\label{eq:exactness}
    \frac{1}{d_1^n}L^n_{\sigma_+}f\longrightarrow \int f d\muplus,
\end{equation} for all $f\in L^1(\muplus)$, as $n\longrightarrow\infty$.

It is standard that the exactness statement \eqref{eq:exactness} implies strong mixing. Indeed, let $A$ and $B$ be measurable. 
Since $\sigma^{*}_+\muplus=d_1\muplus$,  $d_1^{-1}L_{\sigma_+}$ is adjoint to composition with $\sigma_+$ with respect to $\muplus$ and so
$$
\muplus(A\cap \sigma_+^{-n}(B))=\int 1_A(1_B\circ \sigma_+^n)d\muplus=\int \frac{1}{d_1^n}L_{\sigma_+}^n(1_A) 1_B d\muplus.
$$
Thus,
\begin{eqnarray*}
\big|\muplus(A\cap \sigma_+^{-n}(B))-\muplus(A)\muplus(B)\big|&=&\ \Bigg|\int \left(\frac{1}{d_1^n}L_{\sigma_+}^n(1_A)-\muplus(A)\right)(1_B)d\muplus\Bigg|\\&\leq& \left\|\frac{1}{d_1^n}L_{\sigma_+}^n1_A-\muplus(A)\right\|_{L^1(\muplus)},
\end{eqnarray*}
which converges to $0$, as $n\to+\infty$. This gives that $(\sigma_+, \muplus)$ is strongly mixing, and therefore its natural extension $(\sigma, \mu_{\mathcal{O}})$ is strongly mixing too. It follows that they are both ergodic as well.
\end{proof}

\begin{example}
For the correspondence $w^2=z^3+c$, consider the case $c\neq 0$. Then
\begin{equation}\label{eq:equi_ingram}
    \frac{1}{3^n}(F^{n})^{\ast}(\delta_z)\to \mu
\end{equation} 
for every $z\in \C$, and 
\begin{equation}\label{eq:equi_ingram2}
    \frac{1}{3^n}(\sigma^n_+)^{\ast}(\delta_z)\to \muplus
\end{equation}  
for every $z=(z_0,z_1,\dots)$. If $c=0$, then Relation~\eqref{eq:equi_ingram} holds for every $z\neq 0$ and Relation~\eqref{eq:equi_ingram2} holds for every $z=(z_0,z_1\dots)\neq (0,0,\dots)$. This follows from Lemma~\ref{le:nofinitebackward} and Proposition~\ref{equidistribution_thm}, see also Example~\ref{ex:runningexfiniteback}.
\end{example}

\section{A formula for the characteristic exponent, and some applications}\label{char_exp_sec}

In this final section, we shall restrict ourselves to the subclass of $\mathscr{P}$ consisting of variable-separated correspondences; i.e., correspondences $F\in\mathscr{P}$ given by $\mathtt{P}(w)=\mathtt{Q}(z)$ where $d_1=\deg \mathtt{Q}>\deg \mathtt{P}=d_2$ (see \S \ref{planar_family_sec}).
We shall introduce a notion of characteristic exponent for the action of such a correspondence on its orbit space. We shall then establish a formula for the characteristic exponent in terms of the `potential' of the critical points. Analogous statements are well-known for polynomials on $\C$ (e.g. \cite{Przytycki1985}), rational maps on $\widehat{\C}$ (e.g. \cite{DeMarco2003}), polynomial automorphisms of $\C^k$ (e.g. \cite{BedfordSmillie1998,BedfordJonsson2000}), and holomorphic endomorphisms of $\mathbb{C}P^k$ (e.g. \cite{BassanelliBerteloot2007}).

We note that as $d_1\neq d_2$, after possibly conjugating the correspondence $F$ by an affine map $M(\zeta)=\alpha\zeta$ (which amounts to precomposing both the polynomials $\mathtt{P}$ and $\mathtt{Q}$ with $M$), we may assume that $\mathtt{P}$ and $\mathtt{Q}$ are monic.

\subsection{The Green function and potential of the Dinh measure}\label{green_dinh_potential_subsec}

Recall from \S \ref{section:dynamicalgreens} that the dynamical Green function $G:\mathcal{O}\to\mathbb{R}$ is defined by
$$
G(\widehat{z})\coloneqq\lim\limits_{n\to+\infty}\left(\frac{d_2}{d_1}\right)^n\log^+|z_n|,
$$
and its projection to the $0$-th coordinate is given by the average of $G$ along the fiber $p_0^{-1}(z)$; i.e.,
$$
G_0(z)\coloneqq\int\limits_{p_0^{-1}(z)} G(\widehat{z})d\nu^z.
$$

(See \S \ref{fibered_meas_proj_subsec} for the definition of the fiberwise measure $\nu^z$.)
\begin{remark}\label{green_proj_rem}
Since $G(\widehat{z})$ depends only on $\widehat{z}_+=p_+(\widehat{z})\in\cO_+$ (where $p_+:\cO\to\cO_+$ is the projection map), it descends to a function $G_+:\cO_+\to\R$; i.e., $G\equiv G_+\circ p_+$ on $\cO$. We set $\nu_+^z:=(p_+)_\ast(\nu^z)$, and note that $\nu_+^z$ is supported on $p_+(p_0^{-1}(z))\subset\cO_+$ (i.e., the set of forward orbits starting at $z$). By construction, we have that
$$
G_0(z)= \int_{p_+(p_0^{-1}(z))} G_+(\widehat{z}_+) d\nu_+^z.
$$ 
\end{remark}

The following asymptotic formula for $G_0$ will be useful.
\begin{lem}\label{lemma:expansionforgeneralPQ}
    $G_0(z)=\log|z|+O(|z|^{-1})$, as $z\to \infty$.
\end{lem}
\begin{proof}
    Since $\mathtt{P}(w)=w^{d_2}(1+O(|w|^{-1}))$ and $\mathtt{Q}(z)=z^{d_1}(1+O(|z|^{-1}))$, there exists $R$ and $C$ such that if $|z|,|w|>R$, then
    $$
    \left|d_2\log|w|-\log|\mathtt{P}(w)|\right|\leq C/|w|, \quad \left|d_1\log|z|-\log|\mathtt{Q}(z)|\right|\leq C/|z|,
    $$ 
    and if $w\in F(z)$, then $|w|>|z|$.
    Let an arbitrary orbit $\widehat z=(z_k)_{k\in\mathbb{Z}}$ be given. Observe that, for all $n\in\mathbb{N}$, we have $\mathtt{P}(z_{n+1})=\mathtt{Q}(z_n)$. If $|z_0|\geq R$, then 
    \begin{align}\label{eq:expansionbla}
    \notag d_2\log|z_{n+1}|& - d_1\log|z_n|= d_2\log|z_{n+1}|-\log|\mathtt{P}(z_{n+1})|+\log|\mathtt{Q}(z_{n})|-d_1\log|z_{n}|,\\
     \implies &\   \left|\frac{d_2}{d_1}\log|z_{n+1}|-\log|z_n|\right|\leq \frac{1}{d_1}\left(\frac{C}{|z_{n+1}|}+\frac{C}{|z_{n}|}\right).
    \end{align} 
    Recall that, assuming $|z_0|>R>1$, $g_n(\widehat z)=\left(\frac{d_2}{d_1}\right)^n\log|z_n|$. Then, by Inequality~\eqref{eq:expansionbla},
    $$
    |g_{n+1}(\widehat z)-g_n(\widehat z)|\leq \left(\frac{d_2}{d_1}\right)^n\frac{1}{d_1}\left(\frac{C}{|z_{n+1}|}+\frac{C}{|z_{n}|}\right)\leq\left(\frac{d_2}{d_1}\right)^n \frac{C'}{|z_0|}.
    $$ 
    Thus, the definition of $G=\lim g_n$ and $g_0=\log|z_0|$ (assuming $|z_0|>R$), and a telescoping argument show that
    $$
    |G(\widehat z)-\log|z_0||\leq \frac{C}{|z_0|}\sum_{n=0}^\infty\left(\frac{d_2}{d_1}\right)^n \leq \frac{C''}{|z_0|},
    $$
    where the constant $C''$ is independent of $\widehat z$. The desired asymptotic now follows from the definition of the projection $G_0$.
\end{proof}

Recall from the end of \S \ref{section:dynamicalgreens} that $dd^c G_0=\mu$, where $\mu$ is the Dinh measure for the correspondence $F$. We now use this fact and the above asymptotic of $G_0$ near $\infty$ to interpret $G_0$ as the potential for the measure $\mu$ (cf. \cite{Ing17}). This will play an important role in the proof of our characteristic exponent formula.
\begin{lem}\label{green_dinh_potential_meas}
We have
\begin{equation*}
\int \log|x-z|d\mu(z)=G_0(x)  
\end{equation*}
for each $x\in \C$.
\end{lem}
\begin{proof}
Define the \emph{potential} of the measure $\mu$ as
$$
U_\mu(x)=\int \log|x-z|d\mu(z).
$$
As $\mu$ is a compactly supported probability measure, its potential $U_\mu$ is subharmonic on $\C$,  $U(z)=\log|z|+O(|z|^{-1})$ and $dd^cU=\mu$ with our normalization of the $dd^c$ (cf. \cite[Theorem~2.5.1,Theorem~3.1.2,~3.7.4]{Ran95}). Thus, we have $dd^c(U-G_0)=0$. The Weyl's lemma now gives a harmonic function $H$ such that $H=U-G_0$ a.e. Since $U$ and $G_0$ are subharmonic, it follows that $U=G_0+H$ everywhere. Finally, as $U(z)=\log|z|+O(|z|^{-1})$ and $G_0(z)=\log|z|+O(|z|^{-1})$ (by Lemma~\ref{lemma:expansionforgeneralPQ}), the harmonic function $H$ tends to $0$ as $z\to \infty$, and hence must be identically zero. Therefore, $U=G_0$.     
\end{proof}

\subsection{The notion of characteristic exponent on the orbit space}\label{char_exp_orbit_space_subsec}
We shall now introduce the characteristic exponent of $(\sigma,\mu_\cO,\mathcal{O})$. As $\mathcal{O}$ does not come with a canonical tangent norm, we instead define two alternative notions of the derivative of $\sigma$. 
\subsubsection{Characteristic exponent using complex derivative in the correspondence plane} At $\widehat z\in \mathcal{O}$, one can define the derivative of $\sigma$ as the derivative of the branch $f_{z_0\to z_1}$ going from the $0$-th coordinate to the first coordinate.
Taking the differential on both sides of $\mathtt{P}(z_1)=\mathtt{Q}(z_0)$ gives
$$
\mathtt{P}'(z_1)dz_1=\mathtt{Q}'(z_0)dz_0;
$$
hence, for any locally defined branch $f_{z_0\to z_1}$ from the $0$-th to the first coordinate,
$$
\frac{df_{z_0\to z_1}}{dz_0}=\frac{\mathtt{Q}'(z_0)}{\mathtt{P}'(z_1)}.
$$
This is defined outside of the measure zero set $\{\widehat z\in \mathcal O:\mathtt{P}'(z_1)=0\}$. We define the \emph{characteristic exponent} of $(\sigma,\mu_\cO,\cO)$ to be the quantity:
$$
\lambda(F)\coloneqq \int \log\left|\frac{\mathtt{Q}'(z_0)}{\mathtt{P}'(z_1)}\right|d\mu_{\mathcal{O}}.
$$

\begin{remark}
Since the function $\widehat{z}\mapsto \frac{\mathtt{Q}'(z_0)}{\mathtt{P}'(z_1)}$ depends only on the $0$-th and $1$-st coordinates, it can be regarded as a function on $\cO_+$. Combining this with the fact that $(p_+)_*(\mu_\cO)=\muplus$, we have $\lambda(F)=\int \log\left|\frac{\mathtt{Q}'(z_0)}{\mathtt{P}'(z_1)}\right|d\muplus$.    
\end{remark}

\subsubsection{Characteristic exponent using derivative of the induced action between finite-length algebraic curves} Alternatively, one can define a derivative of $\sigma$ by investigating how the shift map transforms tangent vectors on the finite-length orbit space $\mathcal{O}_{-N,N}$ along an orbit in $\mathcal{O}$, for varying $N$.
More precisely, define 
$$
Y_j\coloneqq \{\widehat{x}\in \cO:\mathtt{P}'({x_j})\mathtt{Q}'(x_j)\neq 0\},\ j\in \Z,\ \quad \mathrm{and}\quad Y\coloneqq\bigcap_{j\in \Z} Y_j.
$$ 
Note that 
$$
\mu_{\mathcal{O}}(\mathcal O\setminus Y)\leq\sum_{j\in \Z}\mu_{\mathcal{O
}}(\mathcal{O}\setminus Y_j)=  \sum_{j\in \Z}\mu_{\mathcal{O}}(\{\widehat{x}\in \mathcal{O}:\mathtt{P}'({x_j})\mathtt{Q}'(x_j)=0\})=0.
$$
For each $M\geq N$, we have $P_{N,M}(Y)\subset \mathcal{O}_{N,M}\subset \C^{M-N+1}$ and the algebraic curve $\mathcal{O}_{N,M}$ is smooth at each point in $P_{N,M}(Y)$. The tangent vector $(v_N,\cdots,v_M)$ to $\mathcal{O}_{N,M}$ at $P_{N,M}(\widehat{x})=(x_N,\cdots,x_M)$ is 
determined by 
\begin{equation}\label{eq:transferofvecs}
    v_{j+1}=v_j\frac{\mathtt{Q}'(x_{j})}{\mathtt{P}'(x_{j+1})}.
\end{equation}
Thus, for each $\widehat{x}\in Y$ and and $N\geq 0$, if 
$$
(v_{-N},\cdots ,v_{N+1})\in T_{P_{-N,N+1}(\widehat{x})}\mathcal{O}_{-N,N+1},
$$
then 
$$(v_{-N},\cdots ,v_N) \in T_{P_{-N,N}(\widehat{x})}\mathcal{O}_{-N,N}\quad \mathrm{and}\quad (v_{-N+1},\cdots ,v_{N+1})\in T_{P_{-N,N}(\sigma \widehat{x})}\mathcal{O}_{-N,N}.
$$
Consequently, we can define 
\begin{align*}
&\ D(\sigma_N)(\widehat{x}):T_{P_{-N,N}(\widehat{x})}\mathcal{O}_{-N,N}\to T_{P_{-N,N}(\sigma x)}\mathcal{O}_{-N,N}\\   
&\quad D(\sigma_N)(\widehat{x})(v_{-N},\cdots v_{N})\coloneqq (v_{-N+1},\cdots v_{N+1}),
\end{align*}
 where 
$v_{j+1}=v_j\frac{\mathtt{Q}'(x_{j})}{\mathtt{P}'(x_{j+1})}$. 

In order to have a notion of characteristic exponent of $(\sigma,\mu_\cO,\cO)$ using the derivative $D(\sigma_N)$ between tangent spaces of finite-length orbit spaces, we define the function $$|\sigma_N'|: Y\to \R$$ by
$$
|\sigma_N'(\widehat{x})|\coloneqq \frac{\|D(\sigma_N)(\widehat{x})((v_{-N},\cdots v_{N}))\|}{\|(v_{-N},\cdots v_{N})\|},
$$
where $\|\cdot\|$ is the Euclidean norm on $\C^{2N+1}$. This is well-defined since replacing $v$ with $av$ multiplies the numerator and the denominator with $|a|$, by Relation~\eqref{eq:transferofvecs}. Observe that
$$
|\sigma'_N(x)|^2=1+\frac{|v_{N+1}|^2-|v_{-N}|^2}{\sum_{j=-N}^N|v_j|^2}.
$$

In light of the above discussion, another candidate for the characteristic exponent of $(\sigma,\mu_\cO,\cO)$ is the quantity:
$$
\int \log|\sigma_N'|d\mu_{\mathcal{O}},
$$ 
which a priori depends on $N\geq 0$. However, we shall see shortly that this number is independent of $N$, and that the two notions of characteristic exponent agree.

\begin{remark}
    Suppose that $(x_{0},\cdots, x_k)$ is a repelling or attracting cycle of $F$, with $f_j$ denoting the branch of $F$ taking $x_j$ to $x_{j+1}$, $j\in\{0,\cdots, k-1\}$, and $f_k$ being the branch of $F$ taking $x_k$ to $x_0$. Then, for the periodic point $\widehat{x}=(\cdots, x_{k-1}, x_k,x_{0},\cdots, x_k,x_0,\cdots)$ of $\sigma$, the limit 
$$
\lim_{N\to +\infty}|\sigma_N'(\widehat{x})|
$$ 
does not exist unless $|f_j'(x_j)|$ is constant for $j\in\{0,\cdots, k\}$. In particular if $(x_0,x_1)$ is a 2-cycle with $|f_0'(x_0)|\neq |f_1'(x_1)|$, $|f_0'(x_0)| |f_1'(x_1)|\neq 1$, and $\widehat{x}=(\cdots, x_{0}, x_1,x_{0}, x_1,\cdots)$, then $\displaystyle\lim_{N\to +\infty}|\sigma_N'(\widehat{x})|$ does not exist. 
\end{remark}

\subsubsection{Equivalence of the two notions of characteristic exponent}

We now show that the two notions of characteristic exponent introduced above coincide.

\begin{lem}\label{char_exp_equiv_lem}
We have that 
$$
\int \log|\sigma_N'|d\mu_{\mathcal{O}}=\int \log\left|\frac{df_{z_0\to z_1}}{dz_0}\right|d\mu_\cO=\int \log\left|\frac{\mathtt{Q}'(z_0)}{\mathtt{P}'(z_1)}\right|d\mu_{\mathcal{O}},\quad \forall\ N\geq 0.
$$   
\end{lem}
\begin{proof}
Let us define 
\begin{align*}
&\ H_N: Y\to \R\\
H_N(\widehat{x})\coloneqq &\ \log\|(v_{-N},\cdots v_N)\|=\frac{1}{2}\log \left(\sum_{k=-N}^N|v_k|^2\right),
\end{align*}
where $(v_{-N},\cdots v_N)$ is unique tangent vector in $T_{P_{-N,N}(\widehat{x})}(\cO_{-N,N})$ such that $v_0=1$. For that vector $(v_{-N},\cdots v_N)$, note that 
$$
(u_{-N},\cdots u_N)\coloneqq D(\sigma_N)(\widehat{x})(v_{-N},\cdots v_N)
$$ 
has $u_0=v_1=v_0\frac{\mathtt{Q}'(x_{0})}{\mathtt{P}'(x_{1})}$, so $(u_{-N}/v_1,\cdots u_N/v_1)$ is the unique tangent vector to $\cO_{-N,N}$ at $P_{-N,N}(\sigma (\widehat{x}))$ with $0$-th component equal to 1. Thus, 
\begin{eqnarray*}
    \log|\sigma_N'|&=&\log\|(v_{-N+1},\cdots, v_{N+1})\|-\log\|(v_{-N},\cdots, v_N)\|\\
&=&\log \big||v_1|\|(u_{-N}/v_1,\cdots u_N/v_1)\|\big|-H_N(\widehat{x})\\&=&\log |v_1||+\log\|(u_{-N}/v_1,\cdots u_N/v_1)\|-H_N(\widehat{x})\\&=&\log\left|\frac{\mathtt{Q}'(x_{0})}{\mathtt{P}'(x_{1})}\right|+H_N(\sigma(\widehat{x}))-H_N(\widehat{x}).
\end{eqnarray*}
(Here, we have used the normalization that $v_0=1$.)
By $\sigma$-invariance of $\mu_{\mathcal{O}}$, we would have the equality
\begin{equation}\label{eq:lyapunovstart}
    \int \log|\sigma_N'|d\mu_\mathcal{O}=\int\log\left|\frac{\mathtt{Q}'(x_{0})}{\mathtt{P}'(x_{1})}\right|d\mu_{\mathcal{O}},
\end{equation}
provided that $H_N$ is integrable. We note that $\log\left|\frac{\mathtt{Q}'(x_{0})}{\mathtt{P}'(x_{1})}\right|$ is integrable by Lemma~\ref{lem:subharmint}, and proceed to prove integrability of $H_N$.

As $v_0=1$, we have $H_N(\widehat{x})\geq 0$. So it suffices to show that
$$
\int H_Nd\mu_\mathcal{O}<\infty.
$$ 
Now, 
\begin{align}\label{eq:HNbound}
 &\   H_N(\widehat{x})=\frac{1}{2}\log\left|\sum_{k=-N}^N|v_k|^2\right|\leq \frac{1}{2}\log\left|(2N+1)\cdot\max_{-N\leq k\leq N}|v_k|^2\right|\\
\notag &\ = \frac{1}{2}\log(2N+1)+\max_{-N\leq k\leq N}\log|v_k|\ \leq\ \frac{1}{2}\log(2N+1)+\sum_{k=-N}^N\log^+|v_k|,
\end{align}
where we have used the fact that $\max\lbrace|v_k|:-N\leq k\leq N\rbrace\geq 1$. 

We now estimate each of the terms $\log^+|v_k|$. By Relation~\eqref{eq:transferofvecs} and the normalization $v_0=1$, we have for $1\leq k\leq N$,
\begin{align*}
&\ v_k=\prod_{j=1}^k\frac{\mathtt{Q}'(x_{j-1})}{\mathtt{P}'(x_{j})}\\
\implies  \log|v_k|= &\ \sum_{j=1}^k\log\big|\mathtt{Q}'(x_{j-1})\big|-\sum_{j=1}^k\log\big|\mathtt{P}'(x_{j})\big|\\
\implies \log^+|v_k|\leq &\ \big|\log |v_k|\big| \leq \sum_{j=1}^k\Big|\log\big|\mathtt{Q}'(x_{j-1})\big|\Big|+\sum_{j=1}^k\Big|\log\big|\mathtt{P}'(x_{j})\big|\Big|.
\end{align*}
Similarly, for $-N\leq k\leq -1$,
\begin{align*}
&\ v_k=\prod_{j=k+1}^0\frac{\mathtt{P}'(x_{j})}{\mathtt{Q}'(x_{j-1})},\\ 
\implies \log|v_k|=&\ -\sum_{j=k+1}^0\log\big|\mathtt{Q}'(x_{j-1})\big|+\sum_{j=k+1}^0\log\big|\mathtt{P}'(x_{j})\big|\\
\implies \log^+|v_k|\leq &\ \sum_{j=k+1}^0\Big|\log\big|\mathtt{Q}'(x_{j-1})\big|\Big|+\sum_{j=k+1}^0\Big|\log\big|\mathtt{P}'(x_{j})\big|\Big|.
\end{align*}
Consequently,
\begin{equation}\label{eq:sumoflog}
    \sum_{k=-N}^N\log^+|v_k|\leq C_N\left(\sum_{j=-N}^N\Big|\log\big|\mathtt{Q}'(x_{j-1})\big|\Big|+\sum_{j=-N}^N\Big|\log\big|\mathtt{P}'(x_{j})\big|\Big|\right),
\end{equation}
for some positive constant $C_N$. Combining Inequalities~\eqref{eq:HNbound} and~\eqref{eq:sumoflog} gives 
$$
H_N(\widehat{x})\leq \frac{1}{2}\log(2N+1) +C_N\left(\sum_{j=-N}^N\Big|\log\big|\mathtt{Q}'(x_{j-1})\big|\Big|+\sum_{j=-N}^N\Big|\log\big|\mathtt{P}'(x_{j})\big|\Big|\right)
$$ 
for some positive constant $C_N$. By Lemma~\ref{lem:subharmint}, $\log|\mathtt{Q}'(x_{j-1})|,\log|\mathtt{P}'(x_{j})|\in L^1(\mu_{\mathcal{O}})$. It follows that $H_N$ is integrable, completing the proof of Relation~\eqref{eq:lyapunovstart}.
\end{proof}

\subsection{Proof of Theorem~\ref{lyapunov-formula}: characteristic exponent in terms of the Green function}

Define $B=\{z:\mathtt{P}'(z)=0\}$ and $C=\{z:\mathtt{Q}'(z)=0\}$. If $z\in B$  (respectively, $z\in C$), we denote by $m_z$ its multiplicity as a zero of $\mathtt{P}'(z)$ (respectively, of $\mathtt{Q}'(z)$). We shall now prove one of the main theorems of this paper.

\begin{theorem}\label{char_exp_formula_thm}
Let $F$ be a variable-separated correspondence in class $\mathscr{P}$. Then, for each $N\geq 0$,
\begin{align*}
&\ \lambda(F)\coloneqq \int \log\left|\frac{\mathtt{Q}'(z_0)}{\mathtt{P}'(z_1)}\right|d\mu_{\mathcal{O}}=\int \log|\sigma_N'|d\mu_{\mathcal{O}}\\
=&\ \log(d_1/d_2)+\sum_{z_c\in C}m_{z_c}G_0(z_c)-\sum_{z_b\in B}m_{z_b}G_0(z_b).
\end{align*}
\end{theorem}
\begin{proof}
  By Lemma~\ref{char_exp_equiv_lem}, we only need to prove the equality 
  $$
  \lambda(F)=\log(d_1/d_2)+\sum_{z_c\in C}m_{z_c}G_0(z_c)-\sum_{z_b\in B}m_{z_b}G_0(z_b).
  $$  
  Note that 
    $$
    \mathtt{P}'(z)=d_2\prod_{z_b\in B}(z-z_b)^{m_{z_b}}\quad \mathrm{and}\quad \mathtt{Q}'(z)=d_1\prod_{z_c\in C}(z-z_c)^{m_{z_c}},
    $$ 
    and hence,
    \begin{align*}
    \lambda(F)= &\ \int \log\left|\frac{\mathtt{Q}'(z_0)}{\mathtt{P}'(z_1)}\right|d\mu_{\mathcal{O}}\\
    =&\ \log\left|\frac{d_1}{d_2}\right|+\sum_{z_c\in C}m_{z_c}\int \log|z_0-z_c|d\mu_{\mathcal{O}}-\sum_{z_b\in B}m_{z_b}\int\log|z_1-z_b|d\mu_{\mathcal{O}}.
    \end{align*}
    By Lemma~\ref{lem:subharmint}, the above integrals exist.
    Since $(p_m)_*\mu_{\mathcal{O}}=\mu$, we have
    $$
    \lambda(F)=\log\left|\frac{d_1}{d_2}\right|+\sum_{z_c\in C}m_{z_c}\int \log|z-z_c|d\mu-\sum_{z_b\in B}m_{z_b}\int\log|z-z_b|d\mu.
    $$
    The theorem now follows from the above relation and Lemma~\ref{green_dinh_potential_meas}. 
\end{proof}

\begin{example}
    For the correspondence $F_c$ defined by $w^2=z^3+c$, we have
    $\lambda(F_c)=\log(3/2)+G_0(0)$. Indeed, $z=0$ is a zero of order $2$ for $\mathtt{Q}'(z)$ and a zero of order $1$ for $\mathtt{P}'(z)$, and these are the only zeros.
\end{example}

\begin{example}
 Let us consider the correspondence $F_c$ given by $(w-c)^2=z^4$, for $c\neq 0$ (cf. \cite[Example~2.1]{Siq25a}). The correspondence $F_c$ has two globally defined branches; namely, $\pm z^2+c$; and hence its dynamics is equivalent to the action of the polynomial semi-group $\langle z^2+c,-z^2+c\rangle$. For the correspondence $F_c$, Theorem~\ref{char_exp_formula_thm} gives that 
 $$
 \lambda(F_c)=\log 2+ 3 G_0(0)- G_0(c).
 $$ 
 Further, $\left(p_+(p_0^{-1}(c)),\nu_+^c\right)$ (see Remark~\ref{green_proj_rem}) is a factor of $\left(\{+,-\}^\N, \left(\mathrm{Bernoulli}\left(\frac{1}{2}\right)\right)^{\otimes\N}\right)$. (In fact, for generic $c$, these spaces are isomorphic.)
 As $F(0)=\{c\}$ and
 $$
 2\cdot G_+(0,c,\zeta_2,\cdots,\zeta_n,\cdots)= G_+(c,\zeta_2,\cdots,\zeta_n,\cdots),\ \forall\ (0,c,\zeta_2,\cdots,\zeta_n,\cdots)\in \cO_+,
 $$
 it now follows from the formula of $G_0$ given in Remark~\ref{green_proj_rem}  that $G_0(c)=2G_0(0)$. Hence, $\lambda(F)=\log 2+G_0(0)$.
\end{example}

\begin{remark}\label{rmk:leafwise-entropy}
In the case when $\deg{\mathtt{P}}=1$, the formula for the characteristic exponent obtained in Theorem~\ref{char_exp_formula_thm} reduces to the classical formula for the characteristic exponent of a polynomial (cf. \cite{Przytycki1985}). However, in contrast to the setting of polynomials or H\'enon maps, the term $\log(d_1/d_2)$ does not equal the topological entropy of the shift map $\sigma$, despite the fact that $\mu_{\cO}$ maximizes entropy (cf. Proposition~\ref{prop:entropy}). This is nonetheless to be expected; having more than one forward branch should on average decrease the forward expansion, but not decrease the complexity (entropy) of the map. Example \ref{ex:leaf-entropy} gives an intuitive way to understand this quantity as a leafwise entropy. 
\end{remark}

 The following statement gives a Ruelle-type inequality between the leafwise 
entropy and the corresponding  characteristic exponents. 
The argument below partly follows \cite[§ 3]{Din05}.

\begin{prop}\label{prop:positivelyapunovexponent}
For a variable-separated correspondence $F\in\mathscr{P}$, we have
 $$
 \lambda(F)\geq \frac{1}{2}\log(d_1/d_2).
 $$
\end{prop}
\begin{proof}
    We shall use the notation from Lemma~\ref{counting_inverse_branches_lem}. Take $\ell$ large enough so that if $U$ is a simply connected domain with $U\cap Z_{\ell}=\emptyset$, then $\chi_n(U)\geq \frac{1}{2}d_1^n$ for all $n\geq 0$. Note that such an $\ell$ (independent of $U$) exists by Lemma~\ref{counting_inverse_branches_lem}. Since $\mu$ is non-atomic and $Z_{\ell}$ is finite, we can find open simply connected sets $U'\Subset U\subset \C\setminus Z_{\ell}$ such that $\mu(U')>0$. Let $r$ be such that for each $z\in U',$ $B(z,r)\subset U$. We recall the notation $f_{n,j}=\Pi^{-n,0}_{-n}\circ s_{n,j}$ for each inverse branch $s_{n,j}$ of $F^n$. Set 
    $$
    U_{n,j}=\Big\{\widehat z\in \mathcal{O}: z_0\in U',\quad \mathrm{and}\quad P_{-n,0}(\widehat z)=\nu_{-n,0}(s_{n,j}(z_0))\Big\},
    $$ 
    where $\nu_{-n,0}:\widetilde{\cO}_{-n,o}\to\cO_{-n,0}$ is the normalization.
    By definition of $\widehat \mu_{\mathcal{O}}$, which equals $\mu_{\mathcal{O}}$ (see \S \ref{green_laplacian_dinh_meas_subsubsec}), we have 
    \begin{equation}\label{eq:measureoncylinder}
        \mu_{\mathcal{O}}(U_{n,j})=\frac{\mu(U')}{d_1^n}.
    \end{equation} 
    Since $\mu_{\cO}$ is ergodic (by Corollary~\ref{cite:mixingandergodic}), an application of Birkhoff ergodic theorem gives that there exists a full-measure set $B$ such that for $\widehat z\in B$, \begin{equation}\label{eq:lambdanderiv}
        \xi_n(\widehat z)\coloneqq \frac{1}{n}\log\left|\prod_{j=-n+1}^0\frac{\mathtt{P}'(z_{j})}{\mathtt{Q}'(z_{j-1})}\right|\to -\lambda(F).
    \end{equation} 
    Take arbitrary $\varepsilon>0$ and let 
    $$
    A_n=\{\widehat z\in B: \xi_n(\widehat z)\geq -\lambda(F)-\varepsilon\}.
    $$
    By Relation~\eqref{eq:lambdanderiv}, we have $\mu_{\mathcal{O}}(A_n)\to$ 1. 

    Next, the branches $s_{n,j}$ and $s_{n,k}$ are disjoint for $j\neq k$ (see the proof of Lemma~\ref{counting_inverse_branches_lem}), and the set $Y_n$ of points $x$ for which $\nu_{-n,0}^{-1}(x)$ contains more than one point is finite. Consequently, letting $N_n=P_{-n,0}^{-1}(Y_n)$, we have $\mu_{\mathcal{O}}(N_n)=((P_{-n,0})_*\mu_{\mathcal{O}})(Y_n)=0$, by Lemma~\ref{lem:subharmint}. Thus, setting $\mathcal{U}_n=\displaystyle\bigcup_{j=1}^{\chi_n(U)}U_{n,j}$, we have
$$
\mu_\mathcal{O}\left(\mathcal{U}_n\right)=\sum_{j=1}^{\chi_n(U)}\mu_{\mathcal{O}}(U_{n,j})\geq \frac{
\mu(U')}{2}
$$
for each $n$. Taking $n$ sufficiently large we can assume that  \begin{equation}\label{eq:labelintersection}
    \mu_{\mathcal{O}}((\mathcal{U}_n\cap A_n)\setminus N_n)\geq\frac{1}{4}\mu(U').
\end{equation} Let $J$ be the set of indices $j$ for which $\mu_\mathcal{O}((U_{n,j}\cap A_n)\setminus N_n)>0$. Relation~\eqref{eq:measureoncylinder} and Inequality~\eqref{eq:labelintersection} give $ |J|>d_1^n/4$. 

For each $j\in J$, pick some $\widehat z^{(j)}\in (U_{n,j}\cap A_{n})\setminus N_n$, and write $w_{j}=\widehat z^{(j)}_0$. Then $|f'_{n,j}(w_j)|\geq \exp{\left(-n(\lambda(F)+\varepsilon)\right)}.$ For each such $j$, we find
\begin{eqnarray*}
    \mathrm{Area}(f_{n,j}(U))&=& \int_{U}|f_{n,j}'(z)|^2dA(z)\geq  \int_{B(w_j,r)}|f_{n,j}'(z)|^2dA(z)\geq \pi r^2 |f_{n,j}'(w_j)|^2\\&\geq&\pi r^2 \exp{\left(-2n(\lambda(F)+\varepsilon)\right)},
\end{eqnarray*}
using the submean inequality and that $|f_{n,j}'(z)|^2$ is subharmonic. Thus, 
$$
\sum_{j=1}^{\chi_n(U)} \mathrm{Area}(f_{n,j}(U))\geq \frac{d_{1}^n}{4}\pi r^2 \exp{\left(-2n(\lambda(F)+\varepsilon)\right)}.
$$ 
By Inequality~\eqref{eq:sumarea},
\begin{align*}
&\ \frac{d_{1}^n}{4}\pi r^2 \exp{\left(-2n(\lambda(F)+\varepsilon)\right)}\leq Cd_2^n\\
\implies&\ \log d_1-2(\lambda(F)+\varepsilon)- \log d_2\leq \frac{1}{n}\log \frac{4C}{\pi r^2}.
\end{align*}
Letting $n\to+\infty$, we have
\begin{align*}
 &\ \log d_1-2(\lambda(F)+\varepsilon)- \log d_2\leq 0\\
 \implies&\ \frac{1}{2}\log\left(\frac{d_1}{d_2}\right)\leq \lambda(F)+\varepsilon.
\end{align*}
As $\varepsilon$ was arbitrary, the statement follows.
\end{proof}

\begin{cor}For a variable-separated correspondence $F\in\mathscr{P}$, we have
$$
\sum_{z_c\in C}m_{z_c}G_0(z_c)-\sum_{z_b\in B}m_{z_b}G_0(z_b)\geq -\frac{1}{2}\log(d_1/d_2).
$$
\end{cor}

\begin{remark}
    Essentially the same proof would work to show that the inequality $\lambda(F)\geq 1/2\log(d_1/d_2)$ also holds in the case where $F$ is defined by $\displaystyle\prod_{j=1}^k(\mathtt{P}_j(w)-\mathtt{Q}_j(z))=0$, $\frac{\deg \mathtt{Q}_j}{\deg \mathtt{P}_j}=\frac{d_1}{d_2}$.
\end{remark}

\appendix

\section{Holomorphic functions, Riemann surface laminations, and B{\"o}ttcher coordinates}\label{bottcher_sec}

In this appendix, we develop a basic theory of holomorphic functions on the orbit space of an unbalanced variable-separated planar correspondence $F$ of bi-degree $(d_1,d_2)$ (which belongs to our class $\mathscr{P}$, see \S \ref{planar_family_sec}). As an application, we construct B{\"o}ttcher coordinates for such correspondences that holomorphically conjugate the dynamics of the shift map on the basin of infinity (see \S \ref{basin_of_infty_subsec}) to the corresponding shift map for the model correspondence $\pmb{F}$ given by $\{w^{d_2}=z^{d_1}\}$ (where the model correspondence $\pmb{F}$ plays the role of the power map $z^d$). We also establish a suitable analog of the classical relationship between the B{\"o}ttcher coordinate and the Green function of a polynomial.

\subsection{Holomorphic functions}
 Let $F$ be an unbalanced variable-separated planar correspondence, and $\cO, \cO_+$ be the associated orbit spaces (see Formulas~\eqref{eq:shiftO} and~\eqref{eq:shiftOplus}). In what follows, a constant function is always assumed to be holomorphic. Hence, we will only work with non-constant functions below. Recall that a map $f:S_1\to S_2$ between algebraic curves is holomorphic if and only if, for any open subset $\widehat{V}\subset S_2$, and any holomorphic function $g: \widehat{V}\to \C$, $g\circ f$ is holomorphic on $f^{-1}(\widehat{V})$.

Similar to §\ref{proj_via_average_subsubsec}, we can project a function $f:\cO_+\to\mathbb{C}$ onto the space $\mathcal{O}_{0,N}$, see also Remark \ref{green_proj_rem}. We shall in this section denote that function by $f_N$. We shall further denote the projection from $\cO_+$ to $\mathcal{O}_{0,N}$ by $P_{N}$. We remark that the functions $f$ considered on (forward) orbit spaces may be defined just on some open set $\widehat U$. In this case, $f_{M,N}$ (resp. $f_N$) is only considered at points which have their pre-image under $P_{M,N}$ (resp. $P_N$) contained in $\widehat U$. We recall that the projection maps are open maps (See Lemma~\ref{le:projopen}). We give the following definition of holomorphicity.

\begin{definition}\label{def:holomorphicfunctions} Let $\widehat{U}\subset\cO$ be open and non-empty. We say that a continuous function $f:\widehat{U}\to\C$ is \emph{holomorphic near} $\widehat{x}\in\widehat{U}$ if there exists a neighborhood $\widehat{V}\subset\widehat{U}$ of $\widehat{x}$ and $N_0=N_0(\widehat{V})$ such that, for all $N,M$ for which $-N\geq N_0$ and $M\geq N_0$, we have that $P_{N,M}^{-1}\circ P_{N,M}(\widehat{V})\subset\widehat{U}$ and $f_{N,M}$ is holomorphic in $P_{N,M}(\widehat V)$. Similarly, if $\widehat U\subset \cO_+$, we say that $f:\widehat U\to \C$ is \emph{holomorphic near} $\widehat x_+\in \widehat U$ if there exist a neighborhood $\widehat V$ of $\widehat x_+$ and $N_0=N_0(\widehat{V})$ such that, for all $N$ for which $N\geq N_0$, we have that $P_{N}^{-1}\circ P_{N}(\widehat{V})\subset\widehat{U}$ and $f_{N}$ is holomorphic in $P_{N}(\widehat V)$.
The function $f$ in both situations above is \emph{holomorphic} (on $\widehat U$) if it is holomorphic near every point in~$\widehat U$.

Let $\cO^j$ (and $\cO^j_+$), $j\in\{1,2\}$, denote the (forward) orbit spaces for two unbalanced variable-separated correspondences. Let $\widehat U$ be an open subset of $\cO^1$ or $\cO^1_+$, and let $S$ be an algebraic curve, $\cO^2$, or $\cO^2_+$. A continuous map $f:\widehat U\to S$, is said to be \emph{holomorphic} if for any open subset $\widehat{V}\subset S$ and any holomorphic function $g:\widehat{V}\to \C$, the function $g\circ f$ is holomorphic on $f^{-1}(\widehat{V})$.
\end{definition}
Note that if $\widehat U\subset \cO^1$ (or $\cO^1_+$), all $x\in \widehat U$ has a neighborhood such for sufficiently small $N$ and large $M$, $P_{N,M}^{-1}(P_{N,M}(\widehat V))\subset \widehat U$ so the main condition above is that of holomorphicity. 

We remark that the Definition~\ref{orbit_space_subharmonic_def} of subharmonic functions could also have been made locally as above, but for this paper the global definition is sufficient. Moreover, defining subharmonic functions asymmetrically (as above with $[N,M]$) and not simply in terms of $[-N,N]$ is equivalent to Definition~\ref{orbit_space_subharmonic_def}. Lastly, one could also have defined the holomorphic functions as the projections being holomorphic on the symmetric orbit space $\mathcal{O}_{-N,N}$, and this notion is equivalent to the one used.

First there is the following natural statement.
\begin{lem}
    $\sigma:\mathcal{O}\to \mathcal{O}$ and $\sigma_+:\mathcal{O}_+\to \mathcal{O}_+$ are holomorphic. 
\end{lem}
\begin{proof}
    Throughout this proof, we always assume that $N$ and $M$ are sufficiently small and large respectively so that the projected functions are well defined at the concerned points.
    Let $f:\widehat U\to \C$, with $\widehat U\subset \mathcal{O}$ be holomorphic and $x\in \sigma^{-1}(\widehat U)$. Holomorphicity of $f$ supplies a neighborhood $\widehat V\subset \widehat U$ of $\sigma(x)$ such that $f_{N,M}$ is holomorphic in $P_{N,M}(\widehat V)$ for large $M$ and small $N$. Note that $\widehat V$ can be chosen to be a cylinder set so that $P_{N,M}^{-1}(P_{N,M}(\widehat V))=V$ and $P_{N,M}^{-1}(P_{N,M}(\sigma^{-1}(\widehat V)))=\sigma^{-1}(\widehat V)$ for small $N$ and large $M$. Next, observe that for all $z\in \sigma^{-1}(\widehat V)$, the restriction of $\sigma$ on $P_{N,M}^{-1}(z_N,\dots, z_M)$ is a bijection onto $P_{N-1,M-1}^{-1}(z_{N},\dots,z_M)$ and $\sigma_*\nu_{N,M}(z_N,\dots z_M)=\nu_{N-1,M-1}(z_N,\dots z_M)$. Consequently, $$(f\circ\sigma)_{N,M}=f_{N-1,M-1},$$ which is holomorphic in $P_{N,M}(\sigma^{-1}(\widehat V))$ for small $N$ and large $M$. Here, $f_{N-1,M-1}$ is viewed as a function on $\mathcal{O}_{N,M}$, under the canonical identification~$\mathcal{O}_{N-1,M-1}\cong \mathcal{O}_{N,M}$.
    
    Next, let $f:\widehat U\to \C$, with $\widehat U\subset \mathcal{O}_+$ be holomorphic and $x\in \sigma^{-1}(\widehat U)$. Find a neighborhood $\widehat V$ of $\sigma_+ (\widehat x_+)$ on which $f_{L}$ is holomorphic for large $L$. Again, the set $\widehat V$ can be taken cylinder so that $P_{N}^{-1}(P_{N}(\widehat V))=\widehat V$ and $P_{N}^{-1}(P_{N}(\sigma_+^{-1}(\widehat V)))=\sigma_+^{-1}(\widehat V)$ for large $N$. Similarly as before, for $\widehat z_+\in \sigma_+^{-1}(\widehat V)$ we have that $\sigma_+$ restricted to $P_{N}^{-1}(z_0,\dots, z_N)$ is a bijection onto $P_{N-1}^{-1}(z_{1},\dots,z_N)$, and the pushforward under $\sigma_+$ of the fibered measure on $P_{N}^{-1}(z_0,\dots, z_N)$ equals the fibered measure on $P_{N-1}^{-1}(z_1,\dots, z_N)$. Consequently, 
    $$(f\circ \sigma_+)_{N}(z_0,\dots ,z_N)=f_{N-1}\circ \pi_{0,N-1}^{0,N}(z_0,\dots, z_N)=f_{N-1}(z_1,\dots,z_N),$$ which is holomorphic in $P_{N}(\sigma_+^{-1}(\widehat V))$ for large $N$. Here we also use that the projection $\pi_{0,N-1}^{0,N}$ forgetting the first coordinate from $\mathcal{O}_{0,N}\to \mathcal{O}_{1,N}\cong \mathcal{O}_{0,N-1}$ is holomorphic.
\end{proof}

\subsection{Riemann surface laminations}
In this subsection and the next, we fix some correspondence $F$ defined by $\{\mathtt{P}(w)=\mathtt{Q}(z)\}$, with $\deg\mathtt{Q}=d_1> \deg\mathtt{P}=d_2$ and $\mathtt{P},\mathtt{Q}$ monic. We denote its shift on the space of forward orbits $\mathcal{O}_+$ by $\sigma_+$. For the correspondence $\pmb{F}$ defined by $\{w^{d_2}=z^{d_1}\}$, we denote its space of forward orbits by $\pmb{\mathcal{O}}_{+}$ and its shift by $\pmb{\sigma}_{+}$. The function $G$, $\pmb{G}$ denote the Green functions for $F$, $\pmb{F}$, respectively. Recall from Remark~\ref{green_proj_rem} that the Green functions $G,\pmb{G}$ only depend on the non-negative coordinates of a bi-infinite orbit $\widehat{z}$, and hence they naturally descend to functions on the one-sided orbit spaces $\cO_+,\pmb{\cO}_+$, respectively. Abusing notation slightly, we use the same letters $G,\pmb{G}$ to denote the induced Green functions on the one-sided orbit spaces. Let us also mention that $\pmb{G}$ depends only on the $0$-th coordinate with
$$
\pmb{G}(\widehat{\zeta}_+)=\log^+|\zeta_0|.
$$
For $r>0$, define 
$$
A_r:=\{\widehat z_+\in \mathcal{O}_+:\ G(\widehat z_+)> r\}
$$ 
and let $\pmb{A}_{r}$ be the associated set for the correspondence $\pmb{F}$. Define $r_0$ to be the infimum of all $r>0$ for which $\sigma$ is a $d_1:1$ covering from $A_{r}$ to $A_{rd_1/d_2}$.
We then also have 
\begin{equation}\label{eq:r_0}
    r_0=\sup\left\lbrace G(\widehat{z}_+):\ \widehat{z}_+\in A_0\quad \textrm{and}\quad \left.\frac{d\mathtt{Q}(z)}{dz}\right|_{\displaystyle z=z_0}=0\right\rbrace,
\end{equation}
with the convention $\sup \emptyset=0$. 

\begin{remark}Suppose that $\gcd(d_1,d_2)=1$. In the one-sided orbit space $\pmb{\cO}_+$ of the correspondence $\pmb{F}$, each \emph{equipotential} 
$$
\{\widehat{\zeta}_+\in\pmb{\cO}_+:\pmb{G}(\widehat{\zeta}_+)=r\}=\{\widehat{\zeta}_+\in\pmb{\cO}_+:|\zeta_0|=e^r\},
$$ 
where $r>0$, is a fiber bundle over the circle $\{|\zeta|=e^r\}$ having the shift space $\{0,1,\dots, d_2-1\}^\N$ as fibers. More precisely, it is a $d_2$-adic solenoid. The set $\pmb{A}_r$, which can be thought of as the `exterior' of an equipotential in the basin of infinity, is topologically a product of a $d_2$-adic solenoid with an open interval.

For the correspondence $F$, equipotentials are topologically $d_2$-adic solenoids for large enough levels. More generally, if a positive equipotential of $F$ is \emph{non-singular} (in the sense that no coordinate of any point on the equipotential is a critical point of $F$), then it maps (under some iterate of $\sigma_+$) as a finite degree covering map onto a large level equipotential, and hence is a disjoint finite union of $d_2$-adic solenoids.
\end{remark}

We say that a Hausdorff topological space $S$ is a \emph{lamination} if there exists an open covering $\{W_i\}$ of $S$ and charts $\phi_i:W_i\to T_i\times D_i$ where $D_i\subset \R^n$ is a domain and $T_i$ is a topological space, and $\phi_{ij}:\phi_{i}\circ \phi_j^{-1}$ are homeomorphism that takes local leaves to local leaves. Here, a \emph{local leaf} is a set of the form $\phi_i^{-1}\left(\{t\}\times D_i\right)$. If $D_i\subset \C$ and $\phi_{ij}$ restricted to a local leaf is holomorphic, then $S$ is called a \emph{Riemann surface lamination}. The local leaves patch together to form global leaves. We refer to  \cite{LyuMin97} for a general treatment of Riemann surface laminations for holomorphic maps, see also \cite{MR1732868,MR1994394}.

\begin{lem}\label{lem:laminationsexists}
    The set $A_{R}$ for $R\geq r_0$ is a Riemann surface lamination.
\end{lem}
\begin{proof}
    Define $T_i=T$ to be $\{1,2,\dots, d_2\}^{\N}$. Let $\widehat{z}\in A_{R}$ be given, take $N$ large and a small simply connected neighborhood $ U$ of $z_N$ such that all sets $F^{n}( U)$ for $n\geq 0$ escape to infinity and contain no critical points of $P$ (by definition of $r_0$ they automatically contain no critical points of $Q$). The holomorphic branches $f_{j}$ of $F^j$ on $ U$ sending $z_N$ to $z_{N+j}$ for $j\geq -N$ are then all well-defined (the branches for $j<0$ may have critical points in $U$). We cover $A_{R}$ by open sets of the form $W\coloneqq P_{N}^{-1}\{(f_{-N}(x),\dots x):x\in  U\}$ where $N$ is as above. We can suppose that $ U$ is small enough so that $W\subset A_R$. We map such a set to $T\times \C$ as follows. The set $P_{N}^{-1}(f_{-N}(z_N),\dots z_N)$ can be identified with $T=\{1,2,\dots, d_2\}^{\N}$, as there are $d_2$ forward choices at each forward step. 
    As mentioned above, all of these forward choices extend uniquely to branches on $U$. Thus, we map $\widehat x=(x_0,x_1,\dots)\in W$ to $(x_N,t)$, where $t\in T$ is the sequence of forward choices uniquely determined by $\widehat x$. It is clear that this is a homeomorphism. Let $W_i$ and $W_j$ be sets of the form $W$ as above that have non-empty intersection, and the $N_i$-th and $N_j$-th are the local leafwise holomorphic coordinates respectively.
    Then on this intersection, each branch from the $N_{i}$-th coordinate to the $N_j$-th coordinate is conformal, and this is the required transition map (restricted to a leaf). Consequently, $A_{R}$ is a Riemann surface lamination. This concludes the proof. 
\end{proof}

For later reference, let us mention that the restriction of $\sigma_+$ to each leaf (as above) is a local biholomorphism.

A function $f$ defined on an open set $\widehat U$ of a Riemann surface lamination (in particular, $A_{r_0}$) is said to be \emph{leafwise holomorphic} near $x\in \widehat U$ if $f$ restricted to $L_x\cap \widehat U$ is holomorphic on a leafwise neighborhood of $x$, where $L_x$ is the leaf through $x$. Here, it is understood that the image of $f$ restricted to each component of $\widehat U\cap L_x$ is contained in a Riemann surface. The function $f$ is leafwise holomorphic if it is leafwise holomorphic near each point $x\in \widehat U$. We end this subsection with the following lemma that will be useful in our study of B{\"o}ttcher coordinates.

\begin{lem}\label{lem:holoifleafwiseholo}
    For $R\geq r_0$ and $\widehat U\subset A_R$ open, a continuous function $f:\widehat{U}\to \C$ is holomorphic if and only if it is leafwise holomorphic.
\end{lem}
\begin{proof}
    If $f$ is holomorphic near $\widehat{x}_+\in\widehat{U}$, choose an open neighborhood $\widehat V$ so that $f_N$ is holomorphic in $P_N(\widehat V)$ for sufficiently large $N$. We can take $\widehat V$ to be a lamination box so that for large $N$, $P_{N}$ is leafwise holomorphic. Then $f_N\circ P_N$ is leafwise holomorphic in $\widehat V$ and converges locally uniformly to $f$, which then is leafwise holomorphic. 

    Conversely, let $f$ be leafwise holomorphic. For each $\widehat{x}_+\in \widehat{U}$ we need to find open $\widehat V$ containing $\widehat{x}_+$ such that for all large $N$, $f_{N}$ is holomorphic in $P_{N}(\widehat V)$. Find a lamination box $W\subset \widehat U$, $W \cong T\times D$ containing $\widehat x_+$, so that $x_{N_0}$ is the local coordinate, constructed as in Lemma~\ref{lem:laminationsexists}. We let $W=\widehat V$. For any $\widehat x_+\in \widehat V$ and $N\geq N_0$, $x_{N_0}$ is still a local chart on a smaller lamination box $W_N$, also parametrized by $T\times D$ and determined by the associated $d_2^{N-N_0}$ forward choices from $x_{N_0}$ to $x_N$. Then, for each $\tau=(z_0,\dots z_N)\in P_{N}(W_N)$, with $z_{N_0}=w\in D$,
    $$
    f_N(\tau)=\int_{P_N^{-1}(\tau)} f(\widehat z)d\nu^{(\tau)}=\int_{T} f(\psi_{N}^{-1}(w,t))d\mu_{T}(t),
    $$
    where $\mu_T$ is the $1/d_2$-Bernoulli measure on $T$, $t\in T$, and $\psi_N$ is the local coordinate on the smaller lamination box $W_N$. Then $f_N$ is holomorphic as a consequence of being an average of leafwise holomorphic functions. Indeed, let $C$ be a piecewise $C^1$ closed curve in $P_N(W_N)$, parametrized by $w$. Since $f$ is continuous and $T\times C$ is compact, Fubini's theorem yields
\begin{eqnarray*}\int_C f_N(w) dw &=&\int_C  \int_{T} f(\psi_{N}^{-1}(w,t))d\mu_{T}(t) dw\\
&=&\int_T \int_C  f(\psi_{N}^{-1}(w,t))dw d\mu_{T}(t) =0,\end{eqnarray*}
since $ f(\psi_{N}^{-1}(w,t))$ is holomorphic in $w$.
By Morera's theorem $f_{N}$ (which is continuous) is holomorphic in $P_N(W_N)$, consequently in $P_{N}(\widehat V)$ and so $f$ is holomorphic on~$\widehat U$.
\end{proof}

\subsection{B{\"o}ttcher coordinates}
We continue to work with a correspondence $F$ defined by $\{\mathtt{P}(w)=\mathtt{Q}(z)\}$, where $\mathtt{P},\mathtt{Q}$ are monic polynomials satisfying $\deg\mathtt{Q}=d_1> \deg\mathtt{P}=d_2$. Further, $\pmb{F}$ is the correspondence given by $\{w^{d_2}=z^{d_1}\}$.
We say that a map $B:A_R\to \pmb{A}_{R}$ is a \emph{B{\"o}ttcher coordinate} for $F$ if the following conditions hold:
\begin{enumerate}
    \item $B$ is a topological conjugacy between the shift maps $\sigma_+,\pmb{\sigma}_+$ on its domain, and
    \item $B$ and $B^{-1}$ are holomorphic on $A_{R}$ and $\pmb{A}_{R}$. respectively.
\end{enumerate}
Recall the definition of $r_0$ from \S \eqref{eq:r_0}.

\begin{prop}\label{bottcher_prop}

Let $F,\pmb{F}$ be as above. Then there exists a B{\"o}ttcher coordinate $B:A_{r_0}\to \pmb{A}_{r_0}$. Further, we have 
$$
G=\pmb{G}\circ B;\quad \textrm{i.e.},\quad G(\widehat{z}_+)=\log^+\big|\left(B(\widehat{z}_+)\right)_0\big|\ \forall\ \widehat{z}_+\in A_{r_0}.
$$
\end{prop}
\begin{proof}
    Write $\mathtt{Q}(z)=z^{d_1}f(z),$ with $f(z)=1+O(|z|^{-1})$ and $\mathtt{P}(w)=w^{d_2}g(w)$, with $g(w)=1+O(|w|^{-1})$. 
    \smallskip
    
    \noindent\textbf{Defining the B{\"o}ttcher coordinate near infinity.}   There are several ways to arrive at the formula of the B{\"o}ttcher coordinate $B$. Since we already have the Green function at our disposal, it is natural to construct the B{\"o}ttcher coordinate using the desired identity 
    \begin{equation}
      G(\widehat{z}_+)=\log^+\big|\left(B(\widehat{z}_+)\right)_0\big|,
    \label{green_bottcher_eqn}
    \end{equation} 
    which is the analog, in our setting, of the classical relation between the Green function and the B{\"o}ttcher coordinate in polynomial dynamics.
    Specifically, Relation~\ref{green_bottcher_eqn} will dictate the first coordinate $(B(\widehat{z}_+))_0$ on $A_R$, for $R$ large enough.
    Once this is achieved, the required conjugacy relation $ B\circ\sigma_+=\pmb{\sigma}_+\circ B$ would uniquely determine the other coordinates of $B$ on $A_R$.

    We choose $R$ sufficiently large so that if $\widehat z_+\in A_R$, then $\Re(f(z_n))>0$, $\Re(g(z_n))>0$, and $|z_n|\geq1$ for all $n$. 

    To determine the first coordinate of $B$, note that if $\widehat{z}_+=(z_0,z_1,\cdots)$, then 
    \begin{align}
 \notag   &\ z_{j+1}^{d_2}g(z_{j+1})=z_j^{d_1}f(z_j)\\
    \implies &\ \left(\frac{d_2}{d_1}\right)^{j+1}\log|z_{j+1}|-\left(\frac{d_2}{d_1}\right)^{j}\log|z_j|=\frac{1}{d_1}\left(\frac{d_2}{d_1}\right)^{j}
\log\left|\frac{f(z_j)}{g(z_{j+1})}\right|.
\label{to_be_summed_eqn}
    \end{align}
    Summing Relation~\eqref{to_be_summed_eqn} from $j=0$ to $j=n-1$, we get
    \begin{align}
    \left(\frac{d_2}{d_1}\right)^{n}\log|z_n|=\log|z_0|+\frac{1}{d_1}\sum_{j=0}^{n-1}\left(\frac{d_2}{d_1}\right)^{j}\log\left|\frac{f(z_j)}{g(z_{j+1})}\right|.
    \label{green_on_left_eqn}
    \end{align}
    Letting $n\to+\infty$ in Relation~\ref{green_on_left_eqn}, we conclude that
    \begin{equation}
    G(\widehat{z}_+)=\log|z_0|+\frac{1}{d_1}\sum_{j=0}^{\infty}\left(\frac{d_2}{d_1}\right)^{j}\log\left|\frac{f(z_j)}{g(z_{j+1})}\right|.
    \label{green_pre_bottcher_eqn}
    \end{equation}
    Now let $\Log(z)$ be the principal branch of the logarithm in $\C\setminus (\R_{-}\cup\{0\})$. Extend it to $\R_{-}$ by allowing the argument to attain the value $\pi$. Guided by Relation~\eqref{green_pre_bottcher_eqn}, we define
    $$
    b(\widehat z_+)=\Log z_0+\frac{1}{d_1}\sum_{j=0}^\infty\left(\frac{d_2}{d_1}\right)^j\big( \Log(f({z_j}))-\Log(g(z_{j+1}))\big),
    $$ 
    which ensures the relation $G(\widehat{z}_+)=\Re(b(\widehat z_+))$. Therefore, setting
    $$
    (B(\widehat z_+))_0=\exp\big(b\left(\widehat z_+\right)\big),
    $$
    we have that $G(\widehat{z}_+)=\log^+\big|\left(B(\widehat{z}_+)\right)_0\big|$. 

    We now turn to the other coordinates of $B(\widehat{z}_+)$. As $B$ is required to conjugate $\sigma_+$ to $\pmb{\sigma}_+$, we must have
    $$
    (B(\widehat z_+))_n=(B(\sigma_+(\widehat{z}_+)))_{n-1}=\exp\big(b\left(\sigma_+^n(\widehat z_+)\right)\big),\quad \forall\ n\geq 1,\ \widehat{z}_+\in A_R.
    $$

    Write $(B(\widehat{z}_+))_n=\zeta_n$ and denote the sum in the defining equation of $b$ by $\Sigma(\widehat z_+)$. Then $B$ is continuous by the uniform convergence of $\Sigma(\widehat z_+)$ (provided $R$ is large). 
    Note that 
    $$
    d_1\Sigma(\sigma^n_+\widehat z_+)-d_2\Sigma(\sigma^{n+1}_+\widehat z_+)=\Log(f(z_{n}))-\Log(g(z_{n+1})).
    $$ 
    Thus, 
    \begin{align*}
    \zeta_n^{d_1}=&\ z_{n}^{d_1}\exp\big(d_1\Sigma\left(\sigma_+^n(\widehat z_+)\right)\big)=z_{n}^{d_1}\frac{f(z_{n})}{g(z_{n+1}))}\exp\big(d_2\Sigma\left(\sigma_+^{n+1}(\widehat z_+)\right)\big)\\
    =&\ \mathtt{Q}(z_n)g(z_{n+1})\exp\big(d_2\Sigma\left(\sigma_+^{n+1}(\widehat z_+)\right)\big)= \mathtt{P}(z_{n+1})g(z_{n+1})\exp\big(d_2\Sigma\left(\sigma_+^{n+1}(\widehat z_+)\right)\big)\\
    =&\ z_{n+1}^{d_2}\exp\big(d_2\Sigma\left(\sigma_+^{n+1}(\widehat z_+)\right)\big)=\zeta_{n+1}^{d_2}.
    \end{align*} 
    It follows that if $\widehat{z}_+\in A_R$, then $B(\widehat{z}_+)\in\pmb{A}_R$. Further, the relations $B\circ\sigma_+=\pmb{\sigma}_+\circ B$ and $\log^+|(B(\widehat z_+))_0|=G(\widehat{z}_+)$ hold on $A_R$ by construction.
    \smallskip

    \noindent\textbf{$B:A_R\to\pmb{A}_R$ is a homeomorphism.}
    We now proceed to show that the map $B$ defined above is a homeomorphism. We start by finding its inverse. Fix $\varepsilon>0$ small and pick $\widehat{\zeta}_+\in\pmb{A}_R$ (where the constant $R$ will be adjusted later). Consider the closed ball $\overline B_\varepsilon\subset \ell^\infty\equiv\ell^\infty(\N,\C)$ centered at $0$. We shall first find $\nu=(\nu_0,\nu_1,\dots)\in \overline B_\varepsilon$ such that 
    $$
    \mathtt{Q}(\zeta_ne^{\nu_n})=(\zeta_ne^{\nu_n})^{d_1}f(\zeta_ne^{\nu_n})=(\zeta_{n+1}e^{\nu_{n+1}})^{d_2}g(\zeta_{n+1}e^{\nu_{n+1}})= \mathtt{P}(\zeta_{n+1}e^{\nu_{n+1}}),
    $$
    for all $n\in\N$; i.e. 
    \begin{equation}\label{eq:contraction}
        \nu_n=\frac{d_2}{d_1}\nu_{n+1}+\frac{1}{d_1}\big(\Log(g(\zeta_{n+1}e^{\nu_{n+1}}))-\Log(f(\zeta_ne^{\nu_n}))\big).
    \end{equation} 
    We would then argue that $\widehat z_+\in\cO_+$ defined by $z_n=\zeta_ne^{\nu_n}$ is a preimage of $\widehat{\zeta}_+$ under~$B$.
    
    To this end, note that for large enough $R$, the map
    \begin{align*}
    T_{\widehat{\zeta}_+}: B_\varepsilon &\ \to\ell^\infty,\quad 
    \eta=(\eta_0,\eta_1,\dots) \mapsto \kappa=(\kappa_0,\kappa_1,\dots),\\ 
   \textrm{where}\quad \kappa_n=&\ \frac{d_2}{d_1}\eta_{n+1}+ \frac{1}{d_1} \big(\Log(g(\zeta_{n+1}e^{\eta_{n+1}})) -\Log(f(\zeta_ne^{\eta_n}))\big),
    \end{align*}
    has image contained in $B_\varepsilon$ and is a uniform contraction. 
    Consequently, it has a unique fixed point, denoted by $\nu$, which depends continuously on the product topology on $\pmb{A}_R$. Indeed, the contraction constant can be chosen uniformly for all $\widehat{\zeta}_+\in \pmb{A}_R$. Further, $\kappa_n$ depends only on the two coordinates of $\zeta_n$ and $\zeta_{n+1}$ and does so continuously. Hence, the $n$-th coordinate of the image of any point under $T_{\widehat \zeta_+}^{\circ k}$  depends only on $k+1$ coordinates of $\widehat \zeta_+$ (and does so continuously). It follows that the $n$-th coordinate $\nu_n$ as a function of $\widehat \zeta_+$ is a uniform limit of continuous functions in $\widehat \zeta_+$. 
    As a result, the function 
    \begin{equation}
    \Psi:\pmb{A}_{R}\to \mathcal{O}_+,\quad \big(\Psi(\widehat{\zeta}_+)\big)_n=\zeta_ne^{\nu_n},
    \label{bottcher_inverse_formula}
    \end{equation}
    is continuous. By boundedness of $\nu_n$, 
    $$
    G(\Psi(\widehat{\zeta}_+))=\log^+|\zeta_0|=\pmb{G}(\widehat{\zeta}_+),
    $$ 
    and hence $\Psi(\widehat \zeta_+)\in A_R$. We shall show that $\Psi$ is an inverse of $B$. Note that since $|\nu_k|<\varepsilon$, recursive application of Relation~\eqref{eq:contraction} gives
    $$
    \nu_n=\frac{1}{d_1}\sum_{j=0}^\infty\left(\frac{d_2}{d_1}\right)^j\big(\Log\left(g(z_{n+j+1})\right)-\Log\left(f(z_{n+j})\right)\big)=-\Sigma(\sigma_+^n(\widehat z_+)).
    $$
    Thus, if $\widehat z_+ =\Psi(\widehat \zeta_+)$ then 
    $$
    (B(\widehat z_+))_n=z_ne^{\Sigma(\sigma^n(\widehat z_+))}=\zeta_ne^{-\Sigma(\sigma^n(\widehat z_+))}e^{\Sigma(\sigma^n(\widehat z_+))}=\zeta_n.
    $$ 
    Next, suppose that $\widehat{\zeta}_+=B(\widehat z_+)$. This implies that $\mu=(\mu_0,\mu_1\dots)\in B_\varepsilon$ defined by $\mu_n=-\Sigma(\sigma_+^n(\widehat z_+))$ is a fixed point of $T_{\widehat{\zeta}_+}$ and by uniqueness (of the fixed point) it equals $\nu$ as above. Consequently, 
    \begin{align*}
    \Big(\Psi\left(\widehat{\zeta}_+\right)\Big)_n=&\ \zeta_n\exp\big(-\Sigma\left(\sigma^n(\widehat{z}_+)\right)\big)\\
    =&\ z_n\exp\big(\Sigma\left(\sigma^n(\widehat{z}_+)\right)\big)\exp\big(-\Sigma\left(\sigma^n(\widehat z_+)\right)\big)=z_n.
    \end{align*}
     Thus, $B$ and $\Psi$ are inverses of each other, and so $B:A_R\to\pmb{A}_R$ is a homeomorphism, as desired.
\smallskip

\noindent\textbf{Extending $B$ as a topological conjugacy on $A_{r_0}$.}
We shall now pull back the map $B:A_R\to\pmb{A}_R$ to a larger domain, as in the polynomial setting. For large $R$, the map $\sigma_+$ is a $d_1$-to-1 covering from $A_{d_2R/d_1}$ to $A_{R}$, and so $\sigma_+$ is an unbranched covering map defined on $A_{d_2R/d_1}$. 
For each $\widehat\zeta_+\in \pmb{A}_{R}$, consider the \emph{dynamical ray} $\{\widehat{\zeta}_+(s):s> 1/|\zeta_0|\}\subset\pmb{\cO}_+$ defined by
$$
(\widehat{\zeta}_+(s))_n=s^{(d_1/d_2)^n}\zeta_n.
$$ 
For $s\geq 1$, we can use the map $B$ constructed above to transport the above dynamical rays to define corresponding dynamical rays in $A_{R}$. We denote these rays by $\widehat{z}_+(s)$. 
For each $\widehat z_+\in A_{d_2R/d_1}$, $\{\left(\sigma_+(\widehat z_+)\right)(s): s\geq 1\}$, is contained in a dynamical ray in $A_R$, such that $\left(\sigma_+(\widehat z_+)\right)(1)=\sigma_+(\widehat z)$. Note that such dynamical rays are paths in $A_R$ (where we adopt the convention that a path is a continuous function on $[0,\infty))$). Consider the unique lift of this path under $\sigma_+$ satisfying $\widehat z_+(1)=\widehat z_+$, and denote the lifted path by $\widehat{z}_+(s)$. By definition, this lifted path $\{\widehat{z}_+(s):s\geq 1\}$ is the dynamical ray in $A_{d_2R/d_1}$ starting at $\widehat{z}_+$. For some $s_0>1$, we have that $\widehat{z}_+(s_0)\in A_{R}$, so $B(\widehat{z}_+(s_0))$ is well-defined. 

Now consider the dynamical ray $B(\widehat{z}_+(s_0))(t)\subset\pmb{\cO}_+$ through the point $B(\widehat{z}_+(s_0))$. We travel inwards along this ray (i.e., in the direction of the point $(0,0,\cdots)$) until we reach a point $B(\widehat{z}_+(s_0))(t_0)$ satisfying 
$$
\pmb{G}\big(B(\widehat{z}_+(s_0))(t_0)\big)=G(\widehat{z}_+),
$$ 
and define 
$$
B(\widehat {z}_+):=B(\widehat{z}_+(s_0))(t_0).
$$ 
Then the topological conjugacy property and the relation $G=\pmb{G}\circ B$ hold on the extended domain.
It is clear that $B(\widehat z_+)$ is independent of the particular choice of $s_0$. Further, the extended map $B$ also preserves dynamical rays. The inverse of $B$ on the extended domain $A_{Rd_2/d_1}$ is constructed simply by the inverse procedure. Continuity of $B$ and $B^{-1}$ on the extended domain follows from the global continuity of $G$, continuity of $B$ and $B^{-1}$ on the initial domain, and the continuity of lifted paths under the covering map $\sigma_+$ in terms of the starting point $\widehat z_+$.

There are now two situations to consider:
\begin{enumerate}
    \item[(a)] $\sigma_+$ is a $d_1:1$ self-covering of $A_0$, or
    \item[(b)] $\sigma_+$ is ramified over some point in $A_0$.
\end{enumerate}
In the first situation, we can keep extending $B$ to the whole set $A_0$. In the second, $r_0$ is by definition the infimum of all $r$ for which $\sigma$ is a $d_1:1$ covering from $A_{r}$ to $A_{rd_1/d_2}$. Then we can keep pulling back as above (potentially changing the starting radius $R$) and obtain a map $B$ from $A_{r_0}$ to $\pmb{A}_{r_0}$. By construction, the extended map $B$ is a topological conjugacy between the shift maps $\sigma_+, \pmb{\sigma}_+$.
\smallskip

\noindent\textbf{Holomorphicity of $B$ and $B^{-1}$.}
We first note that $B$ is leafwise holomorphic. Indeed, take as our local coordinate on $A_{r_0}$ the coordinate $z_N$, where $N$ is large enough so that $\sigma_+^N(\widehat z_+)\in A_R$ (the domain on which the B{\"o}ttcher coordinate $B$ was initially defined). As our local coordinate on $\pmb{A}_{r_0}$ we use $\zeta_N$ where $N$ is as above. We have 
$$
\zeta_N=z_Ne^{\Sigma(\sigma_+^N(\widehat z_+))}.
$$
All terms in the definition of $\Sigma(\sigma_+^N(\widehat z_+))$ are holomorphic in $z_N$ and the sum $\Sigma(\sigma_+^N(\widehat z_+))$ converges uniformly. Thus $B$ is leafwise holomorphic.

Let a holomorphic function $f:\widehat U\to \C$, where $\widehat U\subset \pmb{A}_{r_0}$, be given. By Lemma~\ref{lem:holoifleafwiseholo}, it is leafwise holomorphic. Consequently, $f\circ B$ is leafwise holomorphic, thus holomorphic on $\widehat{U}$ by the same lemma. Since $B$ is a leafwise holomorphic homeomorphism, so is $B^{-1}$, and therefore, the latter is holomorphic by the same reasoning as above.
\end{proof}

\begin{remark}
1) The proof of Proposition~\ref{bottcher_prop} (specifically, the step where we extended the B{\"o}ttcher coordinate from $A_R$ to $A_{r_0}$) gives a recipe to construct external dynamical rays for unbalanced variable-separated planar correspondences. These external rays and equipotentials can be used to study external models of Julia sets and phase-parameter relations.

2) As in the case for polynomials, the B{\"o}ttcher coordinate $B$ is close to the identity map near infinity (i.e., outside $A_R$, for $R$ large enough). Indeed, the term $\Sigma$ in the definition of $b$ can be made arbitrarily small by choosing $R$ sufficiently large, thereby forcing $(B(\widehat{z}_+))_n$ to be close to $z_n$.
\end{remark}

\section{Pesin unstable manifolds and applications}\label{pesin_sec}

\subsection{Existence of Pesin unstable manifolds}
For the reader's convenience, we now supply a proof of the existence of \emph{Pesin unstable manifolds} for our correspondences (cf. \cite[§4]{Din05}).
We follow the general construction of \cite{Led81}. We continue to work under the assumption that $F$ is defined by $\mathtt{P}(w)=\mathtt{Q}(z)$, but remark that a similar proof strategy can be adapted to the case where $F$ is defined by $\prod_{j=1}^k(\mathtt{P}_j(w)-\mathtt{Q}_j(z))=0$, $\frac{\deg \mathtt{Q}_j}{\deg \mathtt{P}_j}=\frac{d_1}{d_2}$.

\begin{prop}\label{prop:pesin}
    For every $\varepsilon\in(0,\lambda(F))$ and $\mu_{\mathcal{O}}$-a.e. $\widehat x=(x_n)_{\Z}\in \mathcal{O}$, there exist constants $C(\widehat x,\varepsilon),r(\widehat x,\varepsilon)>0$ and injective local inverse branches 
    $$
    \phi_j:B(x_j,\rho_j)\to \C,\quad j\leq 0
    $$ 
    of $F$, such that for each $n\geq 1$, 
    $$
    f_n=\phi_{-n+1}\circ \phi_{-n+2}\circ\cdots \circ  \phi_{0}
    $$ 
    is well-defined on $B(x_0,r(\widehat{x},\varepsilon))$,  
    $f_n(x_0)=x_{-n},$ and 
    $$
    |f_n'(z)|\leq C(\widehat{x},\varepsilon)\exp{\left(-n(\lambda(F)-\varepsilon)\right)},
    $$ for all $z\in B(x_0,r(x,\varepsilon))$. In particular, for each $n\geq 1$,
    $$
    \diam f_n(B(x_0,r(\widehat{x},\varepsilon)))\leq 2r(\widehat{x},\varepsilon)C(\widehat{x},\varepsilon)\exp{\left(-n(\lambda(F)-\varepsilon)\right)}.
    $$
\end{prop}
Note that the injectivity of $\phi_j$ implies injectivity of $f_n$
\begin{proof}
    First, we shall show that there exist injective inverse branches $\phi_n$ of $F$ defined on neighborhoods $D(x_{-n},\rho_n)$ such that $\phi_{n}(x_{-n})=x_{-n-1}$ and such that $\rho_n$ does not decrease too quickly. Consider the coordinates $x_{j}$ and $x_{j-1}$, $j\leq 0$. The holomorphic inverse branch $\phi_j$ with $\phi_j(x_{j})=x_{j-1}$ is well-defined on any disk $B(x_{j},\rho_j)$ disjoint from $A\coloneqq \mathtt{P}^{-1}(\operatorname{CritVal}(\mathtt{Q}))$ and locally injective when the disk does not intersect $B=\operatorname{Crit}(\mathtt{P})$. Also let $\mathcal{B}=A\cup B$. First take $\rho_j^{(1)}=\min\{1,d(x_j,\mathcal{B})/2\}.$ This is our choice of $\rho_j$ if $\deg P=1$. 
    If $\deg \mathtt{P}>1$, Choose compact $K$ containing $$
    \bigcup_{z\in \supp(\mu)}B(z,1)
    $$ 
    and $M$ such that 
    $$
    M= \sup_{z\in K}|\mathtt{P}''(z)|.
    $$ 
    Let now $\rho_j\coloneqq \min\left\lbrace\rho_j^{(1)}, \frac{|\mathtt{P}'(x_j)|}{2M}\right\rbrace$. Then for $z\in B(x_j,\rho_j),$
    $$|\mathtt{P}'(z)-\mathtt{P}'(x_j)|\leq \frac{1}{2}|\mathtt{P}'(x_j)|,
    $$ 
    so $\mathtt{P}$ is injective on $B(x_j,\rho_j)$.
    Indeed, let $\gamma(t)=w_1+t(w_2-w_1)$ be the line-segment from $w_1$ to $w_2$. Then 
    $$
    \mathtt{P}(w_2)-\mathtt{P}(w_1)=\int_0^1 \mathtt{P}'(\gamma(t))(w_2-w_1)dt, 
    $$
    so
    \begin{eqnarray*}
       |\mathtt{P}(w_2)-\mathtt{P}(w_1)|&\geq& |w_2-w_1|\left(|\mathtt{P}'(x_j)|- \int_0^1|\mathtt{P}'(\gamma(t))-\mathtt{P}'(x_j)|dt\right)\\&\geq& \frac{1}{2}|w_2-w_1||\mathtt{P}'(x_j)|.
    \end{eqnarray*}
    Then, if $\phi_j(w_1)=\phi_j(w_2)$, then 
    $$
    \mathtt{P}(w_1)=\mathtt{Q}(\phi_j(w_1))=\mathtt{Q}(\phi_j(w_2))=\mathtt{P}(w_2),
    $$ so $\phi_j$ is globally injective on $B(x_j,\rho_j)$. Now, $\mathtt{P}$ has degree $d_2$, so whenever $d(x,B)<1$,
    $$
    |P'(x)|\geq d_2d(x,B)^{d_2-1}\geq d_2d(x,\mathcal{B})^{d_2-1}
    $$ 
    and otherwise $|P'(x)|\geq 1$. Thus, regardless of the degree $d_2$, $\rho_{j}\geq D\min\lbrace 1,d(x,\mathcal{B})^{N}\rbrace$ for $N=\max\{d_2-1,1\}$ and for some $D> 0$.

    The radii $\rho_j$ decrease subexponentially; we shall show that there exists for every $\delta>0$ a constant $C_\rho$ (depending on $\widehat{x}$) such that $\rho_j\geq C_\rho e^{\delta j}$ for all $j\leq 0$. We have 
    $$-\log|\rho_j|\leq -\log D+N\log^- d(x_j,\mathcal{B})\leq -\log D+N\sum_{b\in \mathcal{B}}\log^-|x_j-b|,$$
    where $\log^-t=\max(0,-\log t)$. The function $\sum_{b\in \mathcal{B}}\log^-|x_j-b|$ is $\mu_\mathcal{O}$ integrable  by Lemma~\ref{lem:subharmint}. Now, let $\psi$ be non-negative and $\mu_{\mathcal{O}}$-integrable. Let $E_m=\{ \widehat{x}:\psi(\widehat{x})\geq \delta m\}$ for $m\geq 1$. Then by integrability of $\psi$, $\sum_{m=1}^\infty  \mu_{\mathcal{O}}(E_m)<\infty$. 
     Take $\psi=N\sum_{b\in \mathcal{B}}\log^-|x_0-b|$. Then 
     $$
     \sum_{m=1}^\infty \mu_{\mathcal{O}}(\{\widehat x:\psi(\widehat x)\geq \delta m\})<\infty. 
     $$ 
     By $\sigma$-invariance of $\mu_{\mathcal{O}}$, $$\mu_{\mathcal{O}}(\{\widehat x:\psi(\widehat x)\geq \delta m\})=\mu_{\mathcal{O}}(\{\widehat x:\psi(\sigma^k(\widehat x))\geq \delta m\})$$ for each $k$, in particular for $k=-m$. Thus 
     $$\sum_{m=1}^\infty \mu_{\mathcal{O}}\left(\left\lbrace\widehat x:N\sum_{b\in \mathcal{B}}\log^-|x_{-m}-b|\geq \delta m\right\rbrace\right)<\infty. $$ 
    By Borel-Cantelli, for $\mu_{\mathcal{O}}$-a.e. $x$ and all but finitely many $m\geq 1$, 
    $$
    N\sum_{b\in \mathcal{B}}\log^-|x_{-m}-b|\leq \delta m,
    $$ 
    so there exists some $C_0(x,\delta)$ such that for a.e. $\widehat x$ and all $m\geq 0$, 
    $$
    N\sum_{b\in \mathcal{B}}\log^-|x_{-m}-b|\leq \delta m+ C_0(x,\delta).
    $$
    Thus, 
    $$-\log|\rho_{-m}|\leq \delta m+ C_1(x,\delta).$$ Letting $m=-j$ gives
    $$\rho_j\geq C_\rho(x,\delta) e^{\delta j} $$ for all $j\leq 0$.
    Since $\sigma$ is invertible and $\mu_{\mathcal{O}}$ is $\sigma$-invariant, by ergodicity of $\mu_{\mathcal{O}}$ and the Birkhoff ergodic theorem, we have that for almost every $x$, and every $\varepsilon>0$, 
    $$
    \left|\prod_{j=-n+1}^0\phi_j'(x_j)\right|\leq \exp{\left(-n(\lambda(F)-\varepsilon)\right)} 
    $$ 
    for sufficiently large $n$. Hence, there exists $C_2(x,\varepsilon)$ such that 
    $$
    \left|\prod_{j=-n+1}^0\phi_j'(x_j)\right|\leq C_2(x,\varepsilon) \exp{\left(-n(\lambda(F)-\varepsilon)\right)} 
    $$ 
    for all $n$. Take $0<\delta <\lambda(F)-\varepsilon$ and $\theta_j=1/(|j|+2)^2<1$ for $j\leq 0$. We now use that $\phi_j$ are univalent on $B(x_j,\rho_j)$. By Koebe distortion theorem, we have
    $$\frac{\sup_{z\in B(x_j,\theta_j\rho_j)}|\phi_j'(z)|}{|\phi_j'(x_j)|}\leq K(\theta_j) \coloneqq  \frac{(1+\theta_j)^4}{(1-\theta_j)^4}=1+O(\theta_j).$$
    Note that since $\sum_{j\leq 0} \theta_j<\infty, $ $K_0\coloneqq \prod_{j\leq 0} K(\theta_j)<\infty.$

    Let $f_n=\phi_{-n+1}\circ \phi_{-n+2}\cdots \circ \phi_0$. If $f_m(B(x_0,r))\subset B(x_{-m},\theta_{-m}\rho_{-m})$, for $m=0,1,\cdots n-1$, then
    $$
    |f_n'(z)|\leq K_0C_2(x,\varepsilon)\exp{\left(-n(\lambda(F)-\varepsilon)\right)},
    $$ 
    for all $z\in B(x_0,r)$ and  
    $$
    \diam f_n(B(x_0,r))\leq 2rK_0C_2(x,\varepsilon)\exp{\left(-n(\lambda(F)-\varepsilon)\right)}.
    $$
    Thus, picking $r=r(x,\varepsilon)\leq \rho_0\theta_0$ such that 
    $$
    2rK_0C_2(x,\varepsilon)\exp{\left(-n(\lambda(F)-\varepsilon)\right)} \leq \theta_{-n} C_\rho(x,\delta) e^{-\delta n} \leq \theta_{-n}\rho_{-n}
    $$ 
    for all $n\geq 1$ and so by induction $f_m(B(x_0,r))\subset B(x_{-m},\theta_{-m}\rho_{-m})$ for all $m\geq 0$. Thus each $f_n$ is well-defined and injective on $B(x_0,r)$, 
    $$
    |f_n'(z)|\leq C(x,\varepsilon)\exp{\left(-n(\lambda(F)-\varepsilon)\right)} 
    $$ 
    where $C(x,\varepsilon)=K_0C_2(x,\varepsilon)$ for all $n\geq 1$ and 
    $$
    \diam f_n(B(x_0,r))\leq 2rC(x,\varepsilon)\exp{\left(-n(\lambda(F)-\varepsilon)\right)} 
    $$ for all $n\geq 1$.
\end{proof}

 A fixed point $\widehat x$ of $\sigma^k$ is called \emph{repelling} if there exist local holomorphic branches $g_j:B(x_j,\varepsilon)\to B(x_{j+1},\varepsilon')$ of $F$ such that $g_j(x_j)=x_{j+1}$, $g\coloneqq g_{k-1}\circ \dots g_{0}$ satisfies $g(x_0)=x_0$ and $\left| g'(x_0)\right|>1$. A (repelling) fixed point of $\sigma^n$ is a (repelling) periodic point of $\sigma$.
Let $\operatorname{Rep}_n(\sigma)$ denote the set of repelling fixed points of $\sigma^n$ and put 
$$\nu_n\coloneqq\frac{1}{d_1^n}\sum_{\hat{x}\in \operatorname{Rep}_n(\sigma)}\delta_{\hat{x}}.$$

The following theorem was essentially obtained by Dinh \cite[Theorem 4.2]{Din05}, who proved the corresponding statement for the projected measure $\mu=(p_0)_*(\mu_{\cO})$, extending \cite[Corollary of Theorem 3]{Lyubich1983}. For the convenience of the reader, we provide a sketch of the proof, which closely follows Dinh's approach.
\begin{theorem}
    Repelling cycles in $\cO$ are equidistributed with respect to the measure $\mu_{\cO}$; i.e., the measures $\nu_n$ converge weakly to $\mu_\cO$, as $n\to \infty$.
\end{theorem}
\begin{proof}[Sketch of Proof]
Denote by $X$ the full measure subset of $\cO$, which have Pesin unstable manifolds, supplied by Proposition \ref{prop:pesin}. 
Let $C$ be a cylinder set. Up to shifting finitely many times, we can assume $C=P_{-M,0}^{-1}(U_{-M}\times\cdots\times U_0)$. Let $C'\coloneqq P_{-M,0}^{-1}(U'_{-M}\times\cdots\times U'_0)$, where each $U'_j$ is compactly contained in $U_j$ with distance at least $\eta>0$ from $\partial U_j$.
Fix $\epsilon>0$ and denote by $E_\delta$ the collection of all $\hat{x}\in X$ with inverse branches $f_n$ defined on $B(x_0,\delta)$, along $\hat x$, such that 
$$
\diam (f_n(B(x_0,\delta)))\leq e^{-n(\lambda/2)}\quad \forall n\geq 1,
$$
and 
$$
\diam (f_n(B(x_0,\delta)))<\eta\quad \forall n\in\{0,\dots M\}.
$$
Find a finite number of disjoint open disks $V_i$ of diameter less than $\delta$ contained in $U_0$ and $V_i'\Subset V_i$ contained in $U_0'$, such that 
$$
\sum_i \mu_{\mathcal{O}}(p_{0}^{-1}(V_i'))>\mu_{\mathcal{O}}(p_{0}^{-1}(U_0'))-\epsilon.
$$ 
For every $\hat{y}\in p_0^{-1}(V_i')\cap E_\delta,$ the inverse branches $f_n$ along $\hat{y}$ are defined on $V_i$ and shrink uniformly with $n$. Since $\mu_{\cO}$ is mixing, given $\alpha>0$ we have that for all $n$ sufficiently large, 
\begin{align*}
&\mu_{\cO}\big(\sigma^{n}(p_0^{-1}(V_i'))\cap(p_0^{-1}(V_i')\cap C'\cap E_\delta)\big)\\
\geq&\ (1-\alpha)\mu_{\cO}\big(C'\cap E_\delta\cap p_0^{-1}(V_i')\big)\,\mu_{\cO}\big(p_0^{-1}(V_i')\big).
\end{align*}
Disintegrating $\mu_{\cO}$ along the $0$-th coordinate yields a point $z_0 \in V'_i$ admitting at least $d_1^n(1 - \alpha)\,\mu_{\cO}(C' \cap E_\delta \cap p_0^{-1}(V_i'))$ distinct good length-$n$ inverse branches coming from $\hat{y} \in (C' \cap E_\delta\cap p_0^{-1}(V_i') ) \cap \sigma^n(p_0^{-1}(V_i'))$.

For large $n$ each such branch sends $V_i$ compactly inside itself and therefore has a unique attracting fixed point which, by assumption on $E_\delta$, can be followed using the inverse branches one step at a time to find a unique periodic cycle $\hat{x}\in C\cap\operatorname{Rep}_n\cap p_0^{-1}(V_i)$. Since each good branch gives a distinct such $\hat{x}$, we have after summing over the sets $V_i'$ that for sufficiently large $n$,
$$\nu_n(C)\geq\frac{1}{d_1^n}\#(C\cap\operatorname{Rep}_n)\geq (1-\alpha)(\mu_{\cO}(C'\cap E_\delta)-\epsilon).$$ From this it follows that  any weak limit of the $\nu_n$ dominates $\mu_{\mathcal{O}}$ and since $\nu_n$ has mass no greater than 1, the statement follows.
\end{proof}

\subsection*{AI Use Disclosure.} The first author used ChatGPT in August 2026 to check injectivity of the Böttcher coordinate in the proof of Proposition~\ref{bottcher_prop}

\bibliographystyle{alpha} 
\bibliography{references}

@article{BhaSri16,
	author = {Gautam Bharali and Shrihari Sridharan},
	doi = {10.1080/17476933.2016.1185419},
	journal = {Complex Variables and Elliptic Equations},
	language = {en},
	number = {12},
	pages = {1587-1613},
	publisher = {Taylor & Francis},
	title = {The dynamics of holomorphic correspondences of {$P^1$}: invariant measures and the normality set},
	url = {https://doi.org/10.1080/17476933.2016.1185419},
	volume = {61},
	year = {2016}}

@article{Bro65,
	author = {Brolin, Hans},
	journal = {Arkiv f{\"o}r matematik},
	number = {2},
	pages = {103--144},
	publisher = {Kluwer Academic Publishers},
	title = {Invariant sets under iteration of rational functions},
	volume = {6},
	year = {1965}}

@article {Bow73,
    AUTHOR = {Bowen, Rufus},
     TITLE = {Topological entropy for noncompact sets},
   JOURNAL = {Trans. Amer. Math. Soc.},
  FJOURNAL = {Transactions of the American Mathematical Society},
    VOLUME = {184},
      YEAR = {1973},
     PAGES = {125--136},
}

@article{CloOhUll01,
	author = {Clozel, Laurent and Oh, Hee and Ullmo, Emmanuel},
	journal = {Inventiones mathematicae},
	number = {2},
	pages = {327--351},
	publisher = {Springer},
	title = {Hecke operators and equidistribution of {H}ecke points},
	volume = {144},
	year = {2001}}

@article {DeMarco2003,
    AUTHOR = {DeMarco, Laura},
     TITLE = {Dynamics of rational maps: {L}yapunov exponents, bifurcations,
              and capacity},
   JOURNAL = {Math. Ann.},
  FJOURNAL = {Mathematische Annalen},
    VOLUME = {326},
      YEAR = {2003},
    NUMBER = {1},
     PAGES = {43--73},
      ISSN = {0025-5831,1432-1807},
   MRCLASS = {32U20 (32H50 32U40 37F45)},
  MRNUMBER = {1981611},
MRREVIEWER = {Mattias\ Jonsson},
       DOI = {10.1007/s00208-002-0404-7},
       URL = {https://doi.org/10.1007/s00208-002-0404-7},
}

@article{DinKauWu20,
	author = {Dinh, Tien-Cuong and Kaufmann, Lucas and Wu, Hao},
	journal = {International Journal of Mathematics},
	number = {05},
	pages = {2050036},
	publisher = {World Scientific},
	title = {{Dynamics of holomorphic correspondences on Riemann surfaces}},
	volume = {31},
	year = {2020}}

@article{DinhSibonyEntropy,
  author  = {Dinh, Tien-Cuong and Sibony, Nessim},
  title   = {Upper bound for the topological entropy of a meromorphic correspondence},
  journal = {Israel Journal of Mathematics},
  volume  = {163},
  pages   = {29--44},
  year    = {2008},
  doi     = {10.1007/s11856-008-0002-9}
}

@article{DinhSibony2007,
  author  = {Dinh, Tien-Cuong and Sibony, Nessim},
  title   = {Pull-back of currents by holomorphic maps},
  journal = {Manuscripta Mathematica},
  volume  = {123},
  number  = {3},
  pages   = {357--371},
  year    = {2007},
  doi     = {10.1007/s00229-007-0103-5},
  eprint  = {math/0606248},
  archivePrefix = {arXiv}
}

@book{Shafarevich2013,
  author    = {Shafarevich, Igor R.},
  title     = {Basic Algebraic Geometry 1:
               Varieties in Projective Space},
  edition   = {3},
  publisher = {Springer},
  address   = {Berlin, Heidelberg},
  year      = {2013},
  isbn      = {978-3-642-37956-7},
  doi       = {10.1007/978-3-642-37956-7}
}

@article{DinhSibony2006,
  author  = {Dinh, Tien-Cuong and Sibony, Nessim},
  title   = {Distribution des valeurs de transformations
             m{\'e}romorphes et applications},
  journal = {Commentarii Mathematici Helvetici},
  volume  = {81},
  number  = {1},
  pages   = {221--258},
  year    = {2006},
  doi     = {10.4171/CMH/50},
  eprint  = {math/0306095},
  archivePrefix = {arXiv}
}

@book {MR1732868,
    AUTHOR = {Candel, Alberto and Conlon, Lawrence},
     TITLE = {Foliations. {I}},
    SERIES = {Graduate Studies in Mathematics},
    VOLUME = {23},
 PUBLISHER = {American Mathematical Society, Providence, RI},
      YEAR = {2000},
     PAGES = {xiv+402},
      ISBN = {0-8218-0809-5},
   MRCLASS = {57R30 (37C85)},
  MRNUMBER = {1732868},
MRREVIEWER = {P.\ G.\ Walczak},
       DOI = {10.1090/gsm/023},
       URL = {https://doi.org/10.1090/gsm/023},
}

@book {MR1994394,
    AUTHOR = {Candel, Alberto and Conlon, Lawrence},
     TITLE = {Foliations. {II}},
    SERIES = {Graduate Studies in Mathematics},
    VOLUME = {60},
 PUBLISHER = {American Mathematical Society, Providence, RI},
      YEAR = {2003},
     PAGES = {xiv+545},
      ISBN = {0-8218-0881-8},
   MRCLASS = {57R30 (37C85 58J35)},
  MRNUMBER = {1994394},
MRREVIEWER = {P.\ G.\ Walczak},
       DOI = {10.1090/gsm/060},
       URL = {https://doi.org/10.1090/gsm/060},
}

@article{Manning1984,
  author  = {Manning, Anthony},
  title   = {The dimension of the maximal measure for a polynomial map},
  journal = {Annals of Mathematics},
  volume  = {119},
  number  = {2},
  pages   = {425--430},
  year    = {1984},
  doi     = {10.2307/2007044}
}

@article{Przytycki1985,
  author  = {Przytycki, Felix},
  title   = {Hausdorff dimension of harmonic measure on the boundary of an attractive basin for a holomorphic map},
  journal = {Inventiones Mathematicae},
  volume  = {80},
  number  = {1},
  pages   = {161--179},
  year    = {1985},
  doi     = {10.1007/BF01388554}
}

@article{BedfordJonsson2000,
  author  = {Bedford, Eric and Jonsson, Mattias},
  title   = {Dynamics of regular polynomial endomorphisms of $\mathbf{C}^k$},
  journal = {American Journal of Mathematics},
  volume  = {122},
  number  = {1},
  pages   = {153--212},
  year    = {2000},
  doi     = {10.1353/AJM.2000.0001}
}

@article {BassanelliBerteloot2007,
    AUTHOR = {Bassanelli, Giovanni and Berteloot, Fran{\c c}ois},
     TITLE = {Bifurcation currents in holomorphic dynamics on {$\mathbb{P}^k$}},
   JOURNAL = {J. Reine Angew. Math.},
  FJOURNAL = {Journal f\"ur die Reine und Angewandte Mathematik. [Crelle's
              Journal]},
    VOLUME = {608},
      YEAR = {2007},
     PAGES = {201--235},
}

@article{BedfordSmillie1998,
  author  = {Bedford, Eric and Smillie, John},
  title   = {Polynomial diffeomorphisms of $\mathbf{C}^2$: V. Critical points and {L}yapunov exponents},
  journal = {The Journal of Geometric Analysis},
  volume  = {8},
  number  = {3},
  pages   = {349--383},
  year    = {1998}
}

@article{Varouchas1984,
author = {Varouchas, Jean},
journal = {Inventiones mathematicae},
pages = {117-128},
title = {Stabilité de la classe des variétés {K}ählériennes par certains morphismes propres.},
url = {http://eudml.org/doc/143141},
volume = {77},
year = {1984},
}

@article{BriendDuval2001,
  author    = {Briend, Jean-Yves and Duval, Julien},
  title     = {Deux caract{\'e}risations de la mesure d'{\'e}quilibre d'un endomorphisme de ${P}^k(\mathbb{C})$},
  journal   = {Publications Math{\'e}matiques de l'IH{\'E}S},
  volume    = {93},
  pages     = {145--159},
  year      = {2001},
  publisher = {Institut des Hautes {\'E}tudes Scientifiques},
  doi       = {10.1007/s10240-001-8190-4}
}

@article{Lyubich1983,
  author  = {Lyubich, Mikhail Yu.},
  title   = {Entropy properties of rational endomorphisms of the {R}iemann sphere},
  journal = {Ergodic Theory and Dynamical Systems},
  volume  = {3},
  number  = {3},
  pages   = {351--385},
  year    = {1983},
  doi     = {10.1017/S0143385700002030}
}

@article{BharaliSridharan2021,
  author  = {Bharali, Gautam and Sridharan, Shrihari},
  title   = {The entropy of holomorphic correspondences: exact computations and rational semigroups},
  journal = {Annales Fennici Mathematici},
  volume  = {46},
  number  = {2},
  year    = {2021},
  pages   = {1135--1154},
  doi     = {10.5186/aasfm.2021.4667}
}

@book{Ran95,
  author    = {Ransford, Thomas},
  title     = {Potential Theory in the Complex Plane},
  series    = {London Mathematical Society Student Texts},
  volume    = {28},
  publisher = {Cambridge University Press},
  year      = {1995}
}

@article {Dil11,
    AUTHOR = {Diller, Jeffrey},
     TITLE = {Mass and trace measure for positive currents},
   JOURNAL = {Lecture Notes, University of Notre Dame},
      YEAR = {2011},
      LINK = {https://academicweb.nd.edu/~jdiller/teaching/archive/spring11_80380/notes.pdf}
}

@article {Din05,
    AUTHOR = {Dinh, Tien-Cuong},
     TITLE = {Distribution des pr\'eimages et des points p\'eriodiques d'une
              correspondance polynomiale},
   JOURNAL = {Bull. Soc. Math. France},
  FJOURNAL = {Bulletin de la Soci\'et\'e{} Math\'ematique de France},
    VOLUME = {133},
      YEAR = {2005},
    NUMBER = {3},
     PAGES = {363--394},
}

@article{FreLopMan83,
	author = {Freire, Alexandre and Lopes, Artur and Man{\'e}, Ricardo},
	journal = {Boletim da Sociedade Brasileira de Matem{\'a}tica-Bulletin/Brazilian Mathematical Society},
	number = {1},
	pages = {45--62},
	publisher = {Springer},
	title = {An invariant measure for rational maps},
	volume = {14},
	year = {1983}}

@book {GraRem84,
    AUTHOR = {Grauert, Hans and Remmert, Reinhold},
     TITLE = {Coherent analytic sheaves},
    SERIES = {Grundlehren der mathematischen Wissenschaften [Fundamental
              Principles of Mathematical Sciences]},
    VOLUME = {265},
 PUBLISHER = {Springer-Verlag, Berlin},
      YEAR = {1984},
     PAGES = {xviii+249},
}

@book{Gun90,
    AUTHOR = {Gunning, Robert C.},
     TITLE = {Introduction to holomorphic functions of several variables.},
    SERIES = {The Wadsworth \& Brooks/Cole Mathematics Series},
      NOTE = {Function theory},
 PUBLISHER = {Wadsworth \& Brooks/Cole Advanced Books \& Software, Pacific Grove, CA},
      YEAR = {1990},
}

@article {Ing17,
    AUTHOR = {Ingram, Patrick},
     TITLE = {Critical dynamics of variable-separated affine
              correspondences},
   JOURNAL = {J. Lond. Math. Soc. (2)},
    VOLUME = {95},
      YEAR = {2017},
    NUMBER = {3},
     PAGES = {1011--1034},
}

@article {Jon98,
    AUTHOR = {Jonsson, Mattias},
     TITLE = {Sums of {L}yapunov exponents for some polynomial maps of
              {${\bf C}^2$}},
   JOURNAL = {Ergodic Theory Dynam. Systems},
  FJOURNAL = {Ergodic Theory and Dynamical Systems},
    VOLUME = {18},
      YEAR = {1998},
    NUMBER = {3},
     PAGES = {613--630},
      ISSN = {0143-3857,1469-4417},
   MRCLASS = {32H50},
  MRNUMBER = {1631728},
MRREVIEWER = {Jean-Yves\ Briend},
       DOI = {10.1017/S0143385798108209},
       URL = {https://doi.org/10.1017/S0143385798108209},
}

@article {Led81,
    AUTHOR = {Ledrappier, Fran{\c c}ois},
     TITLE = {Some properties of absolutely continuous invariant measures on
              an interval},
   JOURNAL = {Ergodic Theory Dynam. Systems},
    VOLUME = {1},
      YEAR = {1981},
    NUMBER = {1},
     PAGES = {77--93},
}

@article {Lon22,
    AUTHOR = {Londhe, Mayuresh},
     TITLE = {Dynamics of polynomial semigroups: measures, potentials, and
              external fields},
   JOURNAL = {J. Anal. Math.},
    VOLUME = {147},
      YEAR = {2022},
    NUMBER = {1},
     PAGES = {165--200},
}

@article {Lyu82,
    AUTHOR = {Lyubich, M. Yu.},
     TITLE = {The measure of maximal entropy of a rational endomorphism of a
              {R}iemann sphere},
   JOURNAL = {Funktsional. Anal. i Prilozhen.},
  FJOURNAL = {Akademiya Nauk SSSR. Funktsional\cprime ny\u i\ Analiz i ego
              Prilozheniya},
    VOLUME = {16},
      YEAR = {1982},
    NUMBER = {4},
     PAGES = {78--79},
      ISSN = {0374-1990},
   MRCLASS = {58F11 (28D20)},
  MRNUMBER = {684138},
MRREVIEWER = {D.\ Newton},
}

@article {LyuMin97,
    AUTHOR = {Lyubich, Mikhail and Minsky, Yair},
     TITLE = {Laminations in holomorphic dynamics},
   JOURNAL = {J. Differential Geom.},
    VOLUME = {47},
      YEAR = {1997},
    NUMBER = {1},
     PAGES = {17--94},
}

@article {Siq23,
    AUTHOR = {Siqueira, Carlos},
     TITLE = {Hausdorff dimension of {J}ulia sets of unicritical
              correspondences},
   JOURNAL = {Proc. Amer. Math. Soc.},
    VOLUME = {151},
      YEAR = {2023},
    NUMBER = {2},
     PAGES = {633--645},
}

@unpublished{Siq25a,
    AUTHOR = {Siqueira, Carlos},
     TITLE = {Misiurewicz points and subhyperbolicity in unicritical algebraic correspondences},
     NOTE  = {arXiv:2509.05682},
      YEAR = {2025},
}

@article {SiqSma17,
    AUTHOR = {Siqueira, Carlos and Smania, Daniel},
     TITLE = {Holomorphic motions for unicritical correspondences},
   JOURNAL = {Nonlinearity},
    VOLUME = {30},
      YEAR = {2017},
    NUMBER = {8},
     PAGES = {3104--3125},
}

@incollection {Sul93,
    AUTHOR = {Sullivan, Dennis},
     TITLE = {Linking the universalities of {M}ilnor-{T}hurston,
              {F}eigenbaum and {A}hlfors-{B}ers},
 BOOKTITLE = {Topological methods in modern mathematics ({S}tony {B}rook,
              {NY}, 1991)},
     PAGES = {543--564},
 PUBLISHER = {Publish or Perish, Houston, TX},
      YEAR = {1993},
}

@book {Tao11,
    AUTHOR = {Tao, Terence},
     TITLE = {An introduction to measure theory},
    SERIES = {Graduate Studies in Mathematics},
    VOLUME = {126},
 PUBLISHER = {American Mathematical Society, Providence, RI},
      YEAR = {2011},
     PAGES = {xvi+206},
}

@book {Mil06,
    AUTHOR = {Milnor, John},
     TITLE = {Dynamics in one complex variable},
    SERIES = {Annals of Mathematics Studies},
    VOLUME = {160},
   EDITION = {Third},
 PUBLISHER = {Princeton University Press, Princeton, NJ},
      YEAR = {2006},
     PAGES = {viii+304},
      ISBN = {978-0-691-12488-9; 0-691-12488-4},
   MRCLASS = {37Fxx (30-01 30D05 37-01)},
  MRNUMBER = {2193309},
}

@book {Bil99,
    AUTHOR = {Billingsley, Patrick},
     TITLE = {Convergence of probability measures},
    SERIES = {Wiley Series in Probability and Statistics: Probability and
              Statistics},
   EDITION = {Second},
      NOTE = {A Wiley-Interscience Publication},
 PUBLISHER = {John Wiley \& Sons, Inc., New York},
      YEAR = {1999},
     PAGES = {x+277},
}

@incollection {LM26a,
    AUTHOR = {Lyubich, Mikhail and Mukherjee, Sabyasachi},
     TITLE = {Mirrors of conformal dynamics: interplay between anti-rational
              maps, reflection groups, {S}chwarz reflections, and
              correspondences},
 BOOKTITLE = {Algebraic, complex, and arithmetic dynamics},
    SERIES = {Simons Symp.},
     PAGES = {341--476},
 PUBLISHER = {Springer, Cham},
      YEAR = {2026},
}

@incollection {LM26b,
    AUTHOR = {Lomonaco, Luna and Mukherjee, Sabyasachi},
     TITLE = {Algebraic correspondences and {S}chwarz reflections: {W}here rational dynamics meets {K}leinian groups },
 BOOKTITLE = {Proceedings of the {I}nternational {C}ongress of {M}athematicians 2026},
 VOL = {5},
     PAGES = {168--190},
 PUBLISHER = {Siam},
      YEAR = {2026},
}

@article {Ing19,
    AUTHOR = {Ingram, Patrick},
     TITLE = {Canonical heights for correspondences},
   JOURNAL = {Trans. Amer. Math. Soc.},
  FJOURNAL = {Transactions of the American Mathematical Society},
    VOLUME = {371},
      YEAR = {2019},
    NUMBER = {2},
     PAGES = {1003--1027},
}

@article {CU03,
    AUTHOR = {Clozel, Laurent and Ullmo, Emmanuel},
     TITLE = {Correspondances modulaires et mesures invariantes},
   JOURNAL = {J. Reine Angew. Math.},
  FJOURNAL = {Journal f\"ur die Reine und Angewandte Mathematik. [Crelle's
              Journal]},
    VOLUME = {558},
      YEAR = {2003},
     PAGES = {47--83},
}

@article {LLMM21,
    AUTHOR = {Lee, Seung-Yeop and Lyubich, Mikhail and Makarov, Nikolai G.
              and Mukherjee, Sabyasachi},
     TITLE = {Schwarz reflections and anti-holomorphic correspondences},
   JOURNAL = {Adv. Math.},
  FJOURNAL = {Advances in Mathematics},
    VOLUME = {385},
      YEAR = {2021},
     PAGES = {Paper No. 107766, 88},
}

@article {BLLM26,
    AUTHOR = {Bullett, Shaun and Lomonaco, Luna and Lyubich, Mikhail and
              Mukherjee, Sabyasachi},
     TITLE = {Mating parabolic rational maps with {H}ecke groups},
   JOURNAL = {Proc. Lond. Math. Soc. (3)},
  FJOURNAL = {Proceedings of the London Mathematical Society. Third Series},
    VOLUME = {132},
      YEAR = {2026},
    NUMBER = {3},
     PAGES = {Paper No. e70132, 43},
}

@unpublished{LLM24,
    author = {Luo, Yusheng and Lyubich, Mikhail and Mukherjee, Sabyasachi},
    title = {A general dynamical theory of {S}chwarz reflections, {B}-involutions, and algebraic correspondences},
    note = {arXiv:2408.00204},
    year = {2024},
}

@article {BP94,
    AUTHOR = {Bullett, Shaun and Penrose, Christopher},
     TITLE = {Mating quadratic maps with the modular group},
   JOURNAL = {Invent. Math.},
  FJOURNAL = {Inventiones Mathematicae},
    VOLUME = {115},
      YEAR = {1994},
    NUMBER = {3},
     PAGES = {483--511},
}

@article {BL24,
    AUTHOR = {Bullett, Shaun and Lomonaco, Luna},
     TITLE = {Mating quadratic maps with the modular group {III}: {T}he
              modular {M}andelbrot set},
   JOURNAL = {Adv. Math.},
  FJOURNAL = {Advances in Mathematics},
    VOLUME = {458},
      YEAR = {2024},
     PAGES = {Paper No. 109956, 48},
}

@misc{Fat29,
    author = {Fatou, Pierre},
    title = {Notice sur les travaux scientifiques de M. P. Fatou}, 
    key = {Astronome titulaire de l'observatoire de Paris, \url{https://www.math.purdue.edu/~eremenko/dvi/fatou-b.pdf}},
    pages = {5--29},
    year = {1929}, 
}

@article {HubPap,
    AUTHOR = {Hubbard, John H. and Papadopol, Peter},
     TITLE = {Superattractive fixed points in {${\bf C}^n$}},
   JOURNAL = {Indiana Univ. Math. J.},
  FJOURNAL = {Indiana University Mathematics Journal},
    VOLUME = {43},
      YEAR = {1994},
    NUMBER = {1},
     PAGES = {321--365},
}

\end{document}